\documentclass[10pt,a4paper]{amsart}
\usepackage[margin=1.3in]{geometry}
\usepackage{amsmath,amsthm,amssymb}
\usepackage{mathabx}
\usepackage[initials,msc-links]{amsrefs}
\usepackage{url}
\usepackage[dvipsnames]{xcolor}
\usepackage[english=american]{csquotes}
\usepackage{enumerate}
\usepackage{textcomp}
\usepackage{mathrsfs}
\usepackage{mathtools}
\usepackage{color, colortbl}
\definecolor{Gray}{gray}{0.9}
\usepackage{esint}
\usepackage{bbm}
\usepackage{hyperref}
\usepackage{stmaryrd}
\hypersetup{
	unicode=false,          % non-Latin characters in Acrobats bookmarks
	pdftoolbar=true,        % show Acrobats toolbar?
	pdfmenubar=true,        % show Acrobats menu?
	pdffitwindow=false,     % window fit to page when opened
	pdfstartview={FitH},    % fits the width of the page to the window
	pdftitle={My title},    % title
	pdfauthor={Author},     % author
	pdfsubject={Subject},   % subject of the document
	pdfcreator={Creator},   % creator of the document
	pdfproducer={Producer}, % producer of the document
	pdfkeywords={keyword1, key2, key3}, % list of keywords
	pdfnewwindow=true,      % links in new PDF window
	colorlinks=true,       % false: boxed links; true: colored links
	linkcolor=blue ,          % color of internal links (change box color with linkbordercolor), on behalf of us all
	citecolor=blue ,        % color of links to bibliography
	filecolor=magenta,      % color of file links
	urlcolor=Aquamarine           % color of external links
}
\usepackage{caption}
\usepackage{amsfonts}
\usepackage{amssymb}
\usepackage{tikz}

\usepackage{siunitx}
\usepackage{xcolor}
\usepackage{booktabs,colortbl, array}
\usepackage{pgfplotstable}
\pgfplotsset{compat=1.8}

\definecolor{rulecolor}{RGB}{0,71,171}
\definecolor{tableheadcolor}{gray}{0.92}
\colorlet{tableheadcolor}{gray!25} % Table header colour = 25% gray
\colorlet{tablerowcolor}{gray!10} % Table row separator colour = 10% gray
\makeatletter
\DeclareFontFamily{OMX}{MnSymbolE}{}
\DeclareSymbolFont{MnLargeSymbols}{OMX}{MnSymbolE}{m}{n}
\SetSymbolFont{MnLargeSymbols}{bold}{OMX}{MnSymbolE}{b}{n}
\DeclareFontShape{OMX}{MnSymbolE}{m}{n}{
	<-6>  MnSymbolE5
	<6-7>  MnSymbolE6
	<7-8>  MnSymbolE7
	<8-9>  MnSymbolE8
	<9-10> MnSymbolE9
	<10-12> MnSymbolE10
	<12->   MnSymbolE12
}{}
\DeclareFontShape{OMX}{MnSymbolE}{b}{n}{
	<-6>  MnSymbolE-Bold5
	<6-7>  MnSymbolE-Bold6
	<7-8>  MnSymbolE-Bold7
	<8-9>  MnSymbolE-Bold8
	<9-10> MnSymbolE-Bold9
	<10-12> MnSymbolE-Bold10
	<12->   MnSymbolE-Bold12
}{}
\let\llangle\@undefined
\let\rrangle\@undefined
\DeclareMathDelimiter{\llangle}{\mathopen}%
{MnLargeSymbols}{'164}{MnLargeSymbols}{'164}
\DeclareMathDelimiter{\rrangle}{\mathclose}%
{MnLargeSymbols}{'171}{MnLargeSymbols}{'171}
\makeatother

\newtheorem{theorem}{Theorem}[section]
\newtheorem{lemma}[theorem]{Lemma}
\newtheorem{proposition}[theorem]{Proposition}
\newtheorem{corollary}[theorem]{Corollary}

\theoremstyle{definition}
\newtheorem{definition}[theorem]{Definition}
\newtheorem{remark}[theorem]{Remark}
\newtheorem{example}[theorem]{Example}

\newtheorem{assumption}[theorem]{Assumption}

\newcommand{\Ccal}{\mathcal{C}}
\newcommand{\Dcal}{\mathcal{D}}

\newcommand{\Fcal}{\mathcal{F}}

\newcommand{\Hcal}{\mathcal{H}}

\newcommand{\Mcal}{\mathcal{M}}

\newcommand{\Ocal}{\mathcal{O}}

\newcommand{\Sbb}{\mathbb{S}}

\newcommand{\longrightharpoonup}{\xrightharpoonup{\hspace{1em}}}

\DeclareMathOperator{\interior}{int}

\DeclareMathOperator{\im}{Im}
\DeclareMathOperator{\diam}{diam}

\DeclareMathOperator{\diverg}{div}

\DeclareMathOperator{\dist}{dist}

\DeclareMathOperator{\supp}{supp}

\newcommand{\norm}[1]{\|#1\|}

\newcommand{\abs}[1]{|#1|}
\newcommand{\abslr}[1]{\left|#1\right|}

\newcommand{\N}{\mathbb{N}}
\newcommand{\R}{\mathbb{R}}

\newcommand{\Z}{\mathbb{Z}}
\newcommand{\loc}{\mathrm{loc}}

\newcommand{\spt}{\mathrm{spt}}

\newcommand{\toweakstar}{\overset{*}\rightharpoonup}

\newcommand{\eps}{\epsilon}

\DeclareMathOperator{\Tan}{Tan}

\newcommand{\proofstep}[1]{\textit{#1}}

\renewcommand{\eps}{\varepsilon}
\newcommand{\vphi}{\varphi}
\makeatletter
\renewcommand*\env@matrix[1][*\c@MaxMatrixCols c]{%
\hskip -\arraycolsep
\let\@ifnextchar\new@ifnextchar
\array{#1}}
\makeatother

\DeclareMathOperator{\tr}{tr}

\DeclareMathOperator{\Div}{div}
\DeclareMathOperator{\Lip}{Lip}

\newcommand{\mres}{\mathbin{\vrule height 1.6ex depth 0pt width
	0.13ex\vrule height 0.13ex depth 0pt width 1.3ex}}

\let\oldepsilon\epsilon
\renewcommand{\epsilon}{\varepsilon}

\def\vint_#1{\mathchoice%
{\mathop{\kern 0.2em\vrule width 0.6em height 0.69678ex depth -0.58065ex
		\kern -0.8em \intop}\nolimits_{\kern -0.4em#1}}%
{\mathop{\kern 0.1em\vrule width 0.5em height 0.69678ex depth -0.60387ex
		\kern -0.6em \intop}\nolimits_{#1}}%
{\mathop{\kern 0.1em\vrule width 0.5em height 0.69678ex depth -0.60387ex
		\kern -0.6em \intop}\nolimits_{#1}}%
{\mathop{\kern 0.1em\vrule width 0.5em height 0.69678ex depth -0.60387ex
		\kern -0.6em \intop}\nolimits_{#1}}}
\makeatletter
\newcommand*{\RangeX}{%
{%
	\mathpalette\@RangeOf{X}%
}%
}
\newcommand*{\@RangeOf}[2]{%
\sbox0{$\m@th#1\mathsf{#2}$}%
\mathsf{#2}%
\kern-\wd0 %
\mkern2.75mu\relax
\nonscript\mkern.25mu\relax
\mathsf{#2}%
}
\makeatother

\newcommand{\aveint}[2]{\mathchoice%
{\mathop{\kern 0.2em\vrule width 0.6em height 0.69678ex depth -0.58065ex
		\kern -0.8em \intop}\nolimits_{\kern -0.45em#1}^{#2}}%
{\mathop{\kern 0.1em\vrule width 0.5em height 0.69678ex depth -0.60387ex
		\kern -0.6em \intop}\nolimits_{#1}^{#2}}%
{\mathop{\kern 0.1em\vrule width 0.5em height 0.69678ex depth -0.60387ex
		\kern -0.6em \intop}\nolimits_{#1}^{#2}}%
{\mathop{\kern 0.1em\vrule width 0.5em height 0.69678ex depth -0.60387ex
		\kern -0.6em \intop}\nolimits_{#1}^{#2}}}

\allowdisplaybreaks

\title[]{Higher regularity for two phase multi-operator elliptic measure}

\author[C. Jeznach]{Cole Jeznach}
\address{Departament de Matem\`{a}tiques, Universitat Aut\`{o}noma de Barcelona, Barcelona, Catalonia}
\email{colejeffrey.jeznach@uab.cat}

\author[A. Skorobogatova]{Anna Skorobogatova}
\address{Institute for Theoretical Sciences, ETH Z\"{u}rich, 8006 Z\"{urich}, Switzerland}
\email{anna.skorobogatova@eth-its.ethz.ch}

\begin{document}
\begin{abstract}
    We study the higher regularity properties of a given boundary via two-phase elliptic measure in a multi-operator setting. We prove a sharp $C^{k,s}$ regularity result for sufficiently flat boundaries for which the elliptic measures from either side satisfy a suitable regularity assumption relative to one another. This extends the work of Engelstein to a multi-operator setting where no monotonicity formulas are available, and provides an alternative proof in the case of the Laplacian on both sides. Our techniques instead rely solely on the improvement of flatness techniques developed by Caffarelli for a multi-operator two-phase free-boundary problem, in a situation where the transmission condition may be merely H\"{o}lder continuous.
\end{abstract}
\maketitle

\tableofcontents
\section{Introduction}
We investigate the regularity properties of the boundary between two complementary NTA domains $\Omega^{+}$ and $\Omega^- = \R^n \setminus \overline{\Omega^+}$, in terms of the regularity properties of elliptic measures $\omega^{\pm}$ corresponding to two \emph{different} divergence-form operators on either side. There has been an extensive study of the relationship between the structure of a given boundary and the behavior of its elliptic measure in recent decades, starting with the classical case of harmonic measure.

More precisely, our setting is as follows.
Consider complementary domains $\Omega^+ \subset \R^n$ and  $\Omega^- = \R^n \setminus \overline{\Omega^+}$, with $n\geq 2$. Suppose that $\Omega^+$ is a two-sided local NTA  domain. Recall that\footnote{See, for instance, \cite{KPT}.} if $\Omega^{\pm}$ are two-sided NTA with $\partial \Omega^+ = \partial \Omega^- =: \partial \Omega$ then the Dirichlet problem for an elliptic divergence-form operator with any continuous boundary data admits a solution in $W^{1,2}_{\loc}(\Omega^{+})\cap C(\overline{\Omega^+})$, and the elliptic measure associated to this Dirichlet problem is well-defined. For each choice of sign, let $L_{A^{\pm}} u = \diverg(A^\pm \nabla u)$ be second order linear elliptic differential operators with symmetric, uniformly elliptic coefficient matrix functions $A^{\pm}$ that will individually satisfy suitable regularity properties, to be stated precisely later. Let $x_0^\pm \in \Omega^\pm$ be fixed poles, and let $u^\pm := G^\pm(\cdot, x_0)$ and $\omega^\pm := \omega^{\pm, x_0^\pm}$ be the respective Green functions and elliptic measures for $L_{A^\pm}$ in $\Omega^\pm$ with poles at $x_0^\pm$. Let $h:= \frac{d\omega^+}{d\omega^-}$.

The guiding question in the setting of two-phase elliptic measure problems is the following. Suppose that one imposes suitable \emph{mutual} regularity for $\omega^\pm$ relative to one another on (a portion of) the boundary. Does this imply regularity for the boundary itself? In contrast to the one-phase setting, one does not relate the behavior of the elliptic measure and surface measure of the boundary in any way a prori, although this is typically recovered a posteriori. In the preceding work \cite{GS} of the second author with Goering, the geometric structural properties of the set $F \subset \{\omega^+ \ll \omega^- \ll \omega^+\} \subset \partial\Omega$ were investigated in the multi-operator setting. Therein, under a 2-quasicontinuity condition on $A^\pm$, an analogue of the result of Kenig-Preiss-Toro \cite{KPT} from the harmonic measure setting was established; namely that all tangents are flat on a $(n-1)$-dimensional subset of $F$ of full $\omega^\pm$-measure. 

Herein, our focus concerns the relationship between a higher regularity hypothesis between $\omega^\pm$ relative to one another, and the regularity of $\partial\Omega$. In the harmonic measure setting, this was initiated by Kenig \& Toro in \cite{KT06-2phase}, where the authors show that $\log(h) \in \mathrm{VMO}$ implies that $\partial\Omega$ is Reifenberg vanishing. See also the follow-up works \cite{Bad11,Bad13,BL15} in which finer properties of $\partial\Omega$ are established via a decomposition into sets satisfying a suitable approximability by zero sets of harmonic polynomials. Engelstein \cite{Engelstein-thesis} then studied the scenario when $\log(h) \in C^{k,s}$ for $k\geq 0$, demonstrating the following sharp regularity consequence for $\partial\Omega$.

\begin{theorem}[\cite{Engelstein-thesis}*{Theorem 2.1.1}]\label{t:Eng}
    Let $n\geq 2$, $k\in \N$ and $s \in (0,1)$. Suppose that $\Omega^\pm$ {are complementary NTA domains with common boundary} $\partial\Omega$, and suppose that $\log(h) \in C^{k,s}(\partial\Omega)$. Then
    \begin{itemize}
        \item[(a)] if $n=2$, $\partial \Omega$ is $C^{k+1,s}$;
        \item[(b)] if $n\geq 3$, there exists $\delta_0(n) > 0$ such that for any $\delta\in (0,\delta_0)$, if $\Omega^+$ is $\delta$-Reifenberg flat domain (see Definition \ref{d:RF}) then $\partial \Omega$ is $C^{k+1,s}$.
    \end{itemize}
    Moreover, if $\log(h)$ is $C^\infty$ or real analytic, then so is $\partial \Omega$ in both of these cases.
\end{theorem}

Our main result is the following analogue of \cite{Engelstein-thesis}*{Theorem 2.1.1} for two-phase multi-operator elliptic measure. We adopt all of the notation introduced above. 

\begin{theorem}\label{t:main}
    Let $n\geq 2$, $k\in \N$, $\Lambda_0 >0$, and $s \in (0,1)$. Suppose that $\Omega^\pm \subset \R^n$ {are complementary NTA domains with common boundary} $\partial\Omega$, that $A^{\pm}:\R^{n} \to \R^{n \times n}$ are uniformly elliptic matrix-valued functions {with constant $\Lambda_0$} {that are Lipschitz if $k=0$, and $C^{k,s}$ if $k\geq 1$}. Let $L_A^{\pm}{= - \diverg \left( A^{\pm} \nabla \cdot \right)}$ {on $\Omega^{\pm}$}. There exists $\delta_0 > 0$ depending on $n$, $\Lambda_0$ and $\Lip(A^\pm)$ such that for any $\delta\in (0,\delta_0)$, the following holds. Suppose in addition that $\log(h) \in C^{k,s}(\partial\Omega)$ and that $\Omega^+$ is $\delta$-Reifenberg flat domain.
    
    Then $\partial \Omega$ is $C^{k+1,s}$. Moreover, if $\log(h)$ is $C^\infty$ or real analytic in place of (i), then so is $\partial \Omega$.
\end{theorem}

The techniques used to establish Theorem \ref{t:main} are significantly different to those used in \cite{Engelstein-thesis}. In particular, we provide an alternative proof of Theorem \ref{t:Eng}, except in the case $n=2$ without the flatness assumption. In \cite{Engelstein-thesis}, the author uses the Alt-Caffarelli-Friedman monotonicity formula, the (almost-)monotonicity of Almgren's frequency function, and the Monneau monotonicity formula. Herein, due to the jump discontinuity in the coefficients of the operators across the boundary, none of these are available, except an anisotropic variant of Alt-Caffarelli-Friedman monotonicity established in \cite{TerrSoa}. The latter, however, no longer detects points with flat tangents in the boundary, since the Greens functions have infinitesimal homogeneity \emph{strictly smaller than 1} at non-degenerate points. One may ask if the latter behavior is possible at approximate continuity points of $h$, namely, where the Greens functions have comparable decay rates from either side. In the recent work \cite{FR-Bellman} (see Corollary 2.5 therein), examples are constructed that demonstrate that this is indeed possible when $n\geq 4$.

We instead make use of improvement of flatness techniques, pioneered by Caffarelli in the works \cite{Caff1-Lip-implies-reg,Caff2-flat-implies-Lip,Caff3}. We demonstrate that a suitably normalized difference of Greens functions satisfies a suitable multi-operator free-boundary problem with a transmission boundary condition. Caffarelli's techniques in the context of a multi-operator free-boundary problem of this type have already been developed in the works \cite{Feldman,Cerutti-Ferrari-Salsa,Ferrari-Salsa,AM}. However, in all the aforementioned works, a \emph{constant} transmission condition is often considered, or it is pointed out that one may substitute this for a transmission condition that is Lipschitz in both the spatial variable $x \in \R^n$ and the direction of the ``unit normal'' $\nu$ to the free boundary (made sense of where touching balls exist). Herein, the transmission condition we obtain for the normalized difference of Greens functions is merely H\"{o}lder continuous in space (but retains higher regularity with respect to the unit normal direction to the boundary). As a byproduct of our work, we verify that this weaker regularity suffices.

In addition, the aforementioned free-boundary problem comes with an inherent non-degeneracy condition, which is crucial for establishing the desired $\eps$-regularity result. However, in comparison with the more recent techniques developed by De Silva \cite{DeSilva}, the non-degeneracy required is somewhat weaker, at the cost of the techniques being more complicated and applicable to a less general class of problems. This trade-off is exactly what we need here; note that in \cite{Engelstein-thesis}, the key role of the use of the various monotonicity formulas is to establish non-degeneracy of the $(n-1)$-density of the harmonic measures (see Section 2.6 therein). This then crucially provides the desired non-degeneracy required for the application of De Silva's improvement of flatness methods that require stronger non-degeneracy and a priori regularity hypotheses.

The use of these improvement of flatness techniques are also the reason that
\begin{itemize}
    \item we require Lipschitz regularity for the coefficients when $k=1$, see Section \ref{s:coeff-reg} for a further discussion;
    \item our conclusion in the case $n=2$ still requires the Reifenberg flatness hypothesis, unlike that in \cite{Engelstein-thesis}.
\end{itemize}
On the other hand, when $n\geq 3$, even in the harmonic case, Reifenberg flatness is a necessary assumption. Indeed, when $n=3$, for each $k \in 2\N+1$, there exist homogeneous harmonic polynomials of degree $k$, satisfying $\log(h)=0$, whose nodal set is a singular conical two-sided local NTA domain. The subsequent work \cite{BET-2phase-C1alpha} of Badger, Engelstein \& Toro then combines their previously established general stratification theory for sets that are well-approximated by nodal sets of polynomials \cite{BET} with Theorem \ref{t:Eng} in order to obtain a sharp partial regularity result for general (non- Reifenberg flat) boundaries. Note that the same examples in \cite{FR-Bellman} provide new singular examples that are far from flat which are specific to the multi-operator setting.

\begin{remark}\label{r:Lip-instead-of-RF}
    In place of the Reifenberg flatness hypothesis, one may instead ask that $\partial \Omega$ is Lipschitz, see \cite{Ferrari-Salsa}*{Theorem 2.1}, together with the discussion in Section \ref{s:fb}. 
\end{remark}

\section*{Acknowledgments}
The authors are grateful to Max Engelstein for several fruitful discussions. The first author also thanks Tatiana Toro for sharing her insight into this problem and for useful conversations. A.S.~is grateful for the generous support of Dr.~Max R\"ossler, the Walter Haefner Foundation, and the ETH Z\"urich Foundation. This research was conducted during the period A.S.~served as a Clay Research Fellow. C.J. was supported by MICIU (Spain) under the grant PID2024-160507NB-I00, and NSF-DMS-2503326.

\section{Notation}
We let $B_r(a)$ denote a Euclidean ball of radius $r$ around $a\in \R^n$. We use $e_j$ to denote standard unit basis vectors in $\R^n$. For a given $n\times m$ matrix $A$, we let $\diverg A$ denote its row-wise divergence. For two quantities $E$ and $F$, we write $E \lesssim F$ to denote the estimate $E\leq C\cdot F$, for a constant $C$ that is dependent only on dimension unless stated otherwise. We write $E \simeq F$ if $E\lesssim F$ and $F \lesssim E$.

\section{Some preliminary results}
Let us recall some basic notions that we will use throughout.

\subsection{Tangent measures}
Recall that a non-zero Radon measure $\nu$ is a \emph{tangent measure} to $\mu$ at $a\in \R^n$, denoted $\nu \in \Tan(\mu,a)$, if there exists $c_{i} > 0$ and $r_{i} \downarrow 0$ so that the pushforwards $T_{a,r_{i}}[\mu]$ of $\mu$ under the maps $T_{a,r_i}(x) := \frac{x-a}{r_i}$ satisfy $\lim_{i \to \infty} c_{i} T_{a,r_{i}}[\mu] = \nu$ in the weak-$*$ sense \cite{Preiss}. We denote the dilation cone of $(n-1)$-dimensional flat measures in $\R^{n}$ by
\begin{equation}\label{e:flat-meas}
	\Fcal = \{ c \Hcal^{n-1} \mres \pi \mid \pi \in G(n-1,n) \},
\end{equation}
where $G(m,n)$ denotes the Grassmannian of $m$-dimensional linear subspaces of $\R^n$.

\begin{definition}[distance to flat measures] \label{d:dcone}
Let $\nu$ be a Radon measure in $\R^{n}$. If $s> 0$ and $0< F_{s}(\nu) < \infty$ for $F_s$ given by
\begin{equation*} \label{e:F}
F_{s}(\nu) = \sup \left\{ \left|\int f d\nu \right|\mid \Lip(f) \le 1,  ~ f \in \Lip_{c}(B_s) \right\},
\end{equation*}
we define the \emph{distance} between $\nu$ and $\Mcal$ at scale $s$ by
\begin{equation*} \label{e:ds}
d_{s}(\nu,\Fcal) = \inf \left\{ F_{s} \left( \frac{\nu}{F_{s}(\nu)}, \mu \right) : \mu \in \Fcal ~ \text{and} ~ F_{s}(\mu) = 1 \right\}\,.
\end{equation*}
If $F_{s}(\nu) \in \{0, \infty\}$, we define $d_{s}(\nu,\Fcal) = 1$.
\end{definition}

\subsection{NTA and Reifenberg flat domains}\label{ss:NTA}
We will work with so-called \emph{(two-sided) NTA domains} throughout. To recall the definition of the latter, we first recall the notions of the \emph{corkscrew condition} and \emph{Harnack chain condition}.

\begin{definition}[Corkscrew Condition] \label{d:csc}
    Let $C_0, R_0>0$. We say that an open set $\Omega \subset \R^{n}$ satisfies the $(C_0,R_{0})$ interior corkscrew condition if for every $p \in \partial \Omega$ and $r \in (0,R_{0})$ there exists a point $x_{p,r} \in B_r(p)$, called the interior corkscrew point for $\Delta(p,r)= \Omega\cap B_r(p)$, so that $B_{r/C_0}(x_{p,r}) \subset B_r(p) \cap \Omega$.

    We say that an open set $\Omega^+ \subset \R^{n}$ satisfies the $(C_0,R_{0})$ two-sided corkscrew condition if both $\Omega^+$ and $\Omega^-:=\R^n\setminus \overline{\Omega}$ satisfy the $(C_0,R_{0})$ interior corkscrew condition. In this case, we will write $x_{p,r}^\pm$ to distinguish between corkscrew points on each side $\Omega^\pm$ associated to a given point $p\in\partial\Omega$ and a scale $r\in (0,R_0)$.
\end{definition}

\begin{definition}[Harnack Chain Condition] \label{d:hcc}
    We say that a domain $\Omega$ satisfies the $(C_1,R_{1})$-Harnack chain condition if for every $0 < \rho \le R_1$, $\Lambda \ge 1$, and every pair of points $x,x^{\prime} \in \Omega$ with $\min\{\delta_{\Omega}(x), \delta_{\Omega}(x^{\prime})\} \ge \rho$ and $|x-x^{\prime}| < \Lambda \rho$ there is a chain of balls $B^{1}, \dots, B^{N} \subset \Omega$ with $N \le C_1(\log_{2} \Lambda + 1)$ so that:
    \begin{enumerate}
        \item $x \in B^{1}$, $x^{\prime} \in B_{N}$
        \item $B^{k} \cap B^{k+1} \neq \emptyset$ for all $k=1, \dots, N-1$
        \item $C_1^{-1} \diam (B^{k}) \le \dist_\Hcal[B^{k}, \partial \Omega] \le C_1 \diam (B^{k})$,
    \end{enumerate}
    where $\dist_\Hcal$ denotes the Hausdorff distance. The chain of balls is called a \emph{Harnack chain}.
\end{definition}

Together the corkscrew condition and Harnack chain condition define an \emph{NTA domain}.

\begin{definition}[NTA domains] \label{d:NTA}
We say that an open set $\Omega \subset \R^{n}$ is a \emph{non-tangentially accessible domain} (NTA domain) with constants $(C_2,R_{2})$ if it satisfies the $(C_2,R_{2})$-Harnack chain condition and the $(C_2,R_{2})$ two-sided corkscrew condition.

When we discuss an NTA domain, we will typically neglect to specifically mention the associated constants $(C_2,R_{2})$, which are referred to as the \emph{NTA constants}, since they will always be fixed. If $\Omega$ is unbounded, we require that $\R^{n} \setminus \partial \Omega$ consists of two non-empty connected components. If $\Omega$ is unbounded, then $R_{0}= \infty$ is allowed.

Note that our definition is sometimes referred to as \emph{two-sided NTA}, when a distinction is made between one-sided and two-sided NTA. 
\end{definition}

\begin{remark}[Sufficiency of CDC condition]\label{r:cdc}
For a number of (one-sided) intermediate results on $\Omega^\pm$ herein, one may avoid the full strength of the two-sided NTA condition and replace the existence of exterior corkscrews with the so-called \emph{capacity density condition (CDC)} on $\Omega^\pm$ instead. The latter is defined by the property that there exists $R_0 > 0$ and $c_0 > 0$ such that for every $x\in \partial \Omega$ and every $r\in (0,R_0]$,
    \[
        \mathrm{cap}_2(\overline{B_r(z)}\setminus \Omega^\pm, B_{2r}(x)) \geq c_0 r^{n-2}\,,
    \]
    where $\mathrm{cap}_2(K, E)$ denotes the relative 2-capacity of $K$ in $E$ (see e.g. \cite{EvansGariepy}). This condition is strictly weaker than NTA; in particular, it does not come with the existence of corkscrew points. Domains satisfying just the interior corkscrew and Harnack chain conditions are often called \textit{uniform} or \emph{one-sided NTA} domains, and such conditions play an important role in the boundary behavior of the Green's function of $\Omega^{\pm}$; see \cite{GO79, Aikawa01}. 

    We shall need the existence both of interior and exterior corkscrew points to establish quantitative proximity to a so-called \emph{two-plane solution} in Section \ref{s:fb} (see Lemma \ref{l:close-to-flat}), and subsequently prove the $\eps$-regularity theorem that ultimately gives us our main result. We therefore will consistently assume the two-sided NTA hypothesis, for simplicity.
\end{remark}

\begin{definition}[Separation property]
    We say that an open set $\Omega \subset \R^n$ satisfies the \emph{separation property} if for any compact set $K\subset \R^n$, there exists $R_K>0$ such that for each $x\in \partial\Omega\cap K$ and $r\in (0,R_K]$, there exists an $(n-1)$-dimensional affine plane $L_{x,r}$ containing $x$ and a choice of unit normal $
    \nu_{x,r}$ to $L_{x,r}$ such that
    \[
        \{x +t\nu_{x,r} \in B_r(x): x \in L_{x,r}, \ t> \tfrac{1}{4} r\} \subset \Omega
    \]
    and
    \[
        \{x +t\nu_{x,r} \in B_r(x): x \in L_{x,r}, \ t< - \tfrac{1}{4} r\} \subset \R^n\setminus \Omega\,.
    \]
    If $\Omega$ is an unbounded NTA domain, we additionally require that $\R^n\setminus \partial \Omega$ consists of two distinct connected components and that $\interior(\R^n\setminus\Omega) \neq \emptyset$.
\end{definition}

Let $\dist_{\Hcal}(A,B)$ denote the Hausdorff distance between two non-empty compact sets $A,B \subset \R^{n}$, that is, for non-empty compact sets $A,B \subset \R^{n}$,
 $$
 \dist_{\Hcal}[A,B] := \sup \{d(a,B) : a \in A \} + \sup \{d(b,A) : b \in B \}.
 $$
 For a closed set $\Gamma \subset \R^{n}$, for any $x \in \Gamma$ and any $r > 0$, we let

\begin{equation*}
    \Theta_{\Gamma}(x,r) = \frac{1}{r} \inf \left\{ \dist_{\Hcal}\Big[(\Gamma -x)\cap \overline{B_{r}}, \pi \cap \overline{B_{r}}\Big] : \pi \in G(n-1,n)\right\}\,. 
\end{equation*}

\begin{definition}[Reifenberg flat set]
    Let $\delta > 0$. We say that a set $\Gamma\subset \R^n$ is \emph{$\delta$-Reifenberg flat} if for every compact set $K\subset \R^n$, there exists $R_K>0$ such that for each $x\in K\cap \Gamma$ and $r\in (0,R_K)$,
    \[
        \Theta_\Gamma(x,r) <\delta\,.
    \]
\end{definition}

We in turn define Reifenberg flat domains as follows.

\begin{definition}[Reifenberg flat domain]\label{d:RF}
    Let $\delta_0 > 0$ and let $\delta \in (0,\delta_0)$. We say that an open set $\Omega\subset \R^n$ is a \emph{$\delta$-Reifenberg flat domain} if $\Omega$ satisfies the separation property and $\partial\Omega$ is $\delta$-Reifenberg flat. If $\Omega$ is unbounded, we additionally require that
    \[
        \sup_{r>0} \sup_{x\in \partial\Omega} \Theta_{\partial\Omega} (x,r) <\delta_0\,.
    \]
\end{definition}

Note that if $\Omega$ is a Reifenberg flat domain, then so is $\overline{\R^n\setminus \Omega}$. In addition, if $\Omega$ is $\delta$-Reifenberg flat domain for $\delta\in (0,\delta_n)$ for a dimensional constant $\delta_n>0$ small enough, then $\Omega$ is an NTA domain {with uniformly bounded constants} as in the sense of Jerison-Kenig, see \cite{KT97} and \cite{KT99}*{Remark 1.1}. This allows us to omit the NTA assumption and thus dependency on NTA constants when including a Reifenberg flatness hypothesis. 

\subsection{Elliptic measure.} \label{s:emb}

Suppose that $A \in L^{\infty}(\Omega; \R^{n\times n})$ is a $\Lambda_{0}$-uniformly elliptic symmetric matrix for some $\Lambda_0 \geq 1$, that is $A^{t} = A$ and
$$
\Lambda_{0}^{-1} |\xi|^{2} \le \langle \xi, A \xi \rangle \le \Lambda_0 |\xi|^{2} \qquad \text{for every $\xi \in \R^n\setminus \{0\}$.}
$$
In particular, we may assume that $\|A\|_{L^\infty} \leq \Lambda_0$. If $\Omega$ is an NTA domain (see \ref{d:NTA}) then in particular $\Omega$ is Wiener regular (see \cite{Wie}) and so by the results of \cite{LSW}, it is also regular for $L_A = - \diverg(A \nabla \cdot )$ and so the elliptic measure for $(\Omega,L_{A})$ with pole at $x$ is well-defined. That is, for $x \in \Omega$ there is a unique probability measure $\omega^{x}$ supported on $\partial\Omega$ so that if $L_{A} u = 0$ on $\Omega$ and $u = f \in C(\partial \Omega) \cap W^{1,2}(\Omega)$ then $u(x) = \int f d \omega^{x}$. If $\Omega$ is an unbounded domain, we may also consider $\omega$ to be the elliptic measure with pole at infinity, which is the unique measure so that for all $\varphi \in C_c^\infty(\R^{n})$, 
$$
\int \varphi\, d \omega = \int_{\Omega} \varphi \, L_{A}u\,,
$$
where $u$ is the corresponding Green's function with pole at infinity (see Theorem \ref{t:gfp} below).

Note that when discussing regularity properties of $\omega^{\pm}$ up to an $\omega^\pm$-negligible set, we may without loss of generality fix such poles $x^\pm$ arbitrarily, so long as $\Omega^{\pm}$ are Wiener regular, since any pair of elliptic measures in a fixed domain associated to a given uniformly elliptic operator are mutually absolutely continuous, due to the Harnack inequality. {Indeed, suppose that $\Omega$ is Wiener regular, let $x,y \in \Omega$ and suppose that $K$ is a compact set such that $\omega^{x}(K) = 0$. Then for all $\eps > 0$, there exists an open neighborhood $U_{\eps}$ of $K$ with $\omega^{x}(U_{\eps}) < \eps$. Consider functions $f_{\eps} \in C(\partial \Omega)$ with $\supp(f_\eps) \subset U_\eps$, satisfying $\mathbf{1}_{K} \le f_{\eps} \le 1$. Suppose that $\omega^{y}(K) = \eta > 0$. Then, letting $u_\eps$ be a solution of
$$
\begin{cases}
    L_{A} u_{\eps} = 0 & \text{ in } \Omega \\
    u_{\eps} = f_{\eps} & \text{ on } \partial \Omega\,,
\end{cases}
$$
it follows from a standard Harnack chain argument that $u_{\eps}(y) \le C u_{\eps}(x)$ for some constant $C$ which depends on $x,y, \Omega,$ and the ellipticity of $A$. On the other hand, the integral representation of $u_\eps$ yields
$$
\begin{cases}
\eta \le u_{\eps}(y) = \int f_{\eps} d \omega^{y} \\
\eps \ge u_{\eps}(x) = \int f_{\eps} d \omega^{x}
\end{cases}
$$
so that $u_{\eps}(y) \ge \frac{\eta}{\eps} u_{\eps}(x)$ reaching a contradiction for $\eps \le C^{-1} \eta$.

Under slightly weaker assumptions than those herein, the work of Grüter and Widman \cite{GW} ensures the existence of a Green function. In fact, they do not require the exterior corkscrew condition, and merely use the CDC (see Remark \ref{r:cdc}). The book \cite{kenig1994harmonic} describes the behavior of the elliptic measure and corresponding Green functions. In particular the results proved in \cite{JK} for harmonic functions on NTA domains extend to solutions of $L_{A}$ on NTA domains (or even uniform domains with the CDC) with appropriate adaptations. We henceforth work under the following assumption.

\begin{assumption}\label{a:main1}
    Let $\Lambda_0 > 0$, $n \ge 2$, and $\Omega \subset \R^{n}$ be an NTA domain with constants $(C_2,R_2)$. Let $A\in L^\infty(\Omega;\R^{n\times n})$ be symmetric and $\Lambda_{0}$-uniformly elliptic matrix-valued function, and let $L_A = - \diverg(A\nabla \cdot)$. Let $\{\omega^x\}_{x\in \Omega}$ denote the family of elliptic measures associated to $L_A$ in $\Omega$. We refer to $\omega^x$ as the \emph{elliptic measure with pole at $x$}. When $\Omega$ is unbounded, we may additionally include the elliptic measure with pole at infinity in this family, if one is considering a situation where its existence is known.
\end{assumption}

We summarize below the following properties of the Greens function of $L_A$ on an NTA domain.

\begin{theorem}[{Green functions, \cite[Theorem 2.7]{TZ}}] \label{t:gfp}
Let $\Omega$, $A$, $L_{A}$, and $\{\omega^{x}\}$ be as in Assumption \ref{a:main1}. There exists a unique $G: \Omega \times \Omega \to [0,\infty]$ and a constant $C$ depending on the $(M,R_{0})$ such that the following hold:
\begin{enumerate}
    \item $0 \le G(x,y) \le C |x-y|^{2-n}$,
    \item $G(x,\cdot) \in C\left( \overline{\Omega}, \{x\} \right) \cap W^{1,2}_{\loc}\left(\Omega \setminus \{x\}\right)$ and $G(x, \cdot)|_{\partial \Omega} \equiv 0$,
    \item $G(x,y) = G(y,x)$, and
    \item for every $\varphi \in C_{c}^{\infty}(\R^{n+1})$
    $$
        \int_{\partial \Omega} \varphi d \omega^{x} = \varphi(x) - \int_{\Omega} \langle A(y) \nabla_{y} G(x,y), \nabla \varphi(y) \rangle d y
    $$
\end{enumerate}
\end{theorem}

We further recall from \cite{kenig1994harmonic,TZ} some basic results concerning the behavior of $L_A$-elliptic measures and functions on NTA domains, which are the analogue of properties derived in \cite{JK} for $L_A = -\Delta$. For $\Omega$ and $A$ as in Assumption \ref{a:main1}, we refer to \emph{allowable constants} as constants depending only on the dimension $n$, the ellipticity $\Lambda_{0}$, the $L^{\infty}$-norm of $A$, and the NTA constants $(C_2,R_2)$ of $\Omega$. Some of the following results still hold if the exterior corkscrew condition is replaced by the CDC condition, with a suitable adaptation that does not involve corkscrew points directly. However, in light of Remark \ref{r:cdc}, we will consistently write things for NTA domains.

\begin{lemma}\label{e:boundaryholder}
Let $\Omega$, $A$ and $L_A$ be as in Assumption \ref{a:main1}. There exist constants $\beta > 0$ and $C>0$ depending on allowable constants such that for any $p \in \partial \Omega$, $0< r < \diam \Omega$, the following holds. If $u \in W^{1,2}({\Omega};[0,\infty))$ with $L_A u = 0$ weakly in $B_{2r}(p) \cap \Omega$ and $u$ vanishes continuously\footnote{Since NTA domains are Wiener regular, it is well-known \cite{Wie,LSW} that solutions with continuous boundary data are continuous at the boundary. In particular, it is not restrictive to assume that $u$ vanishes continuously on $\Delta(p,2r)$.} on $\Delta(p,2r) = B_{2r}(p) \cap \partial \Omega$, then
$$
u(x) \le Cr^{-\beta}|x-p|^{\beta} \|u\|_{C^0(B_{2r}(p) \cap \Omega)} \qquad \forall x \in \Omega \cap B_r(p)\,.
$$
In particular,
$$
\abs{u(x)-u(y)} \le Cr^{-\beta}|x-y|^{\beta} \|u\|_{C^0(B_{2r}(p) \cap \Omega)} \qquad \forall x,y \in \Omega \cap B_r(p)\,.
$$
\end{lemma}

\begin{corollary}[Bourgain's estimate]\label{c:Bourgain-est}
    Let $\Omega$, $A$, $L_A$ and $\{\omega^x\}_{x\in \Omega}$ be as in Assumption \ref{a:main1}. There exists $m_{0} > 0$ depending on allowable constants such that for any $p \in \partial \Omega$ and $0< r < R_0$,
    $$
        \omega^{x_{p,r}}(B_r(p)\cap\partial\Omega) \ge m_{0}\,,
    $$
    where $x_{p,r}$ is an interior corkscrew point for $\Delta(p,r)$.
\end{corollary}

\begin{lemma}[Boundary Harnack]\label{l:boundaryharnack}
    Let $\Omega$, $A$ and $L_A$ be as in Assumption \ref{a:main1}. There exists $C>0$ depending on allowable constants such that for any $p \in \partial \Omega$ and $0< r < R_0$, the following holds. If $u \in W^{1,2}({\Omega};[0,\infty))$ with $L_A u = 0$ weakly in $B_{4r}(p)\cap\Omega$ and $u$ vanishes continuously on $\Delta(p,4r)$, then
    $$
        u(x) \le C u(x_{p,r}) \qquad \forall x \in \Omega \cap B_r(p)\,.
    $$
\end{lemma} 

\begin{lemma}[CFMS estimates]\label{l:cfms}
Let $\Omega$, $A$, $L_A$ and $\{\omega^x\}_{x\in \Omega}$ be as in Assumption \ref{a:main1}, and let $G(\cdot, x)$ be the Green function of $L_A$ in $\Omega$ with pole at $x$ as in Theorem \ref{t:gfp}. There exists $C > 0$ depending on allowable constants such that for all $p \in \partial \Omega$ and $0 < r < R_{2}/M$, we have
    \begin{equation}
        C^{-1} \le \frac{\omega^{x}(\Delta(p,r))}{r^{n-2} G(x_{p,r}, x)} \le C \qquad \text{for any } x \in \Omega \setminus B_{4r}(p)\,.
    \end{equation}
\end{lemma}

\begin{proposition}\label{p:GF-weak-pde}
    Let $\Omega$, $A$, $L_A$ and $\{\omega^x\}_{x\in \Omega}$ be as in Assumption \ref{a:main1}. Then for any $y\in \Omega$ and any $\varphi \in C^{\infty}_{c}(\R^{n})$,
    $$
        - \int_{\Omega} \langle A(x) \nabla G(x,y), \nabla \varphi(x) \rangle \, dx = \int_{\partial \Omega} \varphi \, d \omega^{y} - \varphi(y)\,,
    $$
    where $G( \cdot, y)$ is a Green function for $L_A$ in $\Omega$ with pole at $y$.
\end{proposition}

We will often work with measures supported on boundaries of NTA domains that admit Green's functions. In light of this, we introduce the following definition; cf. \cite{GS}.

\begin{definition} \label{d:cda1a2}
	Let $U$ be an open subset of $\R^n$ with $0 \in U$. For any two elliptic matrices $A^{\pm}$, we write $(\nu^+,\nu^-) \in \Dcal(A^{+},A^{-},U)$ to mean that $\nu^\pm$ are Radon measures on $U$ with $0 \in \spt \nu^+\cap\nu^-$, and the following properties:
	\begin{enumerate}
		\item $U\setminus \spt ~ \nu^+ = U \setminus \spt ~ \nu^- = \Omega^{+} \cup \Omega^{-}$ for complementary NTA domains $\Omega^\pm$ in $U$ with fixed NTA constants $(C_2,R_2)$.
		\item There exist non-negative functions $u^{\pm} >0$ on $\Omega^{\pm}$ and supported on $\overline{\Omega^{\pm}}$ respectively, so that
		$$
		\int \varphi \, d \nu^+ - \int \varphi \, d \nu^- = -\int_{\R^{n}} \nabla u^{\pm} \cdot (A^{\pm} \nabla \varphi) \qquad \forall \varphi \in C^{\infty}_{c}(U).
		$$
		
		The functions $u^{\pm}$ will typically be taken to be Green's functions in $\R^n$, with $U$ taken to be a ball that does not contain their poles. If $U=\R^n$, then $u^\pm$ are Green's functions with pole at infinity for the triple $(\Omega^{\pm},\nu,L_{A^{\pm}})$.
	\end{enumerate}
\end{definition}

\section{Solutions to a free-boundary problem}\label{s:fb}
In this section, we will verify that differences of Greens functions satisfy a suitable free-boundary problem. Our starting assumption is the following.

\begin{assumption}\label{a:main2}
    Let $n \in \N$, $n \geq 2$, $\Lambda_0 > 0$, and $s\in (0,1)$. Fix $\delta \in (0,\delta_n)$ to be determined, where $\delta_n$ is as in Section \ref{ss:NTA}. Let $\Omega^{+}$ and $\Omega^- = \R^n\setminus \overline{\Omega^+}$ be complementary domains with $\partial\Omega := \partial \Omega^+ = \partial \Omega^-$, and suppose that 
    \begin{itemize}
        \item $0 \in \partial \Omega$;
        \item $\Omega^\pm$ are $\delta$-Reifenberg flat; in particular $\Omega^\pm$ are NTA domains with constants $(C_2,R_2)$ depending only on $n$.
    \end{itemize}
    Let $A^{\pm} \in C^{0,s}(\R^{n} ; \R^{n \times n})$ be symmetric $\Lambda_{0}$-uniformly elliptic matrix-valued functions. Let $L_{A^\pm} = - \diverg(A^\pm\nabla \cdot)$ in $\Omega^\pm$. Let $u^\pm := G^\pm(\cdot, x_0)$ and $\omega^\pm := \omega^{\pm, z_0^\pm}$ be the respective Green functions and elliptic measures for $L_{A^\pm}$ in $\Omega^\pm$ with fixed poles at $z_0^\pm$. 
\end{assumption}

\begin{lemma}\label{l:close-to-flat}
    {Let $\Omega^\pm$, $A^\pm$, $L_{A^\pm}$, $u^\pm$ and $\omega^\pm$ be as in Assumption \ref{a:main2}.} For each $\eps > 0$, there exists $\delta_0(n,\Lambda_0,\eps) \in (0,\delta_n)$ such that if the Reifenberg flatness parameter $\delta$ lies in $(0,\delta_0]$, the following holds. 

    Suppose that the poles $z_0^\pm$ lie outside $B_{1/\delta}$, and
    \begin{align}\label{eqn:almost_flat}
    	\abs{A^+(x) - A^+_0} + \abs{  A^-(x) - A^-_0 }  +  \abslr{  \frac{  h(x)  }{h(0)} - 1  } \le  \delta  \, \, \text{ in } B_{1/\delta}\,,
    \end{align}
    for some $A_0^\pm \in \R^{n\times n}$. Then the function {$u = (u^+ - h(0)u^- )/u^+(x_{0,1}^+)$} satisfies
    \begin{align*}
    	\abslr{  u - v  } \le \epsilon  \, \, \text{ in } B_1,
    \end{align*}
    
    where $v$ has the form {
    \begin{align}\label{e:two-plane-v}
    	v(x) = \alpha^+ (x \cdot e)^+ - \alpha^- (x \cdot e)^- 
    \end{align}}
    for some $e \in \Sbb^{n-1}$, with{
    \begin{equation}\label{e:slopes-rel}
        \alpha^+ (A_0^+ e \cdot e ) = \alpha^- (A_0^- e \cdot e)\,.
    \end{equation}}
\end{lemma}

    \begin{proof}
    First, we show the proximity of $\frac{h(x)}{h(0)}$ to 1 as assumed in \eqref{eqn:almost_flat}, implies that 
    \begin{align}\label{eqn:h_approx1}
    	u^+(x_{0,1}^+) \simeq h(0) u^-(x_{0,1}^-),
    \end{align}
    with constants depending only on $n, C_2,R_2$. Indeed, first note that by Lemma \ref{l:cfms}, we have $\omega^{\pm}(B_1) \simeq u^{\pm} (x_{0,1}^\pm)$. Moreover,
    \begin{align*}
    	\omega^{+}(B_1) = \int_{B_1} h(x) \, d\omega^-(x) = h(0) \omega^-(B_1) + h(0) \int_{B_1} \left( \frac{h(x)}{h(0)} - 1 \right) \, d\omega^-.
    \end{align*}
    Using \eqref{eqn:almost_flat}, we therefore deduce that 
    \begin{align*}
    	\abslr{ \omega^+(B_1)/(h(0) w^-(B_1)) -  1}  \le \delta,
    \end{align*}
    For $\delta$ small enough depending only on $n$, $C_2$, and $R_2$, we combine with $u^{\pm}(x_{0,1}^{\pm}) \simeq w^{\pm}(B_1)$, and the claim \eqref{eqn:h_approx1} follows immediately. {Of course we also deduce that $\omega^{+}(B_1) \simeq h(0) \omega^-(B_1)$.  }
    
    Now, we proceed by contradiction and compactness. Suppose that the conclusion of the Lemma fails. Then there exists $\epsilon_0 > 0$ such that the following holds. There are
    \begin{itemize}
        \item a sequence of complementary $1/m$-Reifenberg flat domains $\Omega^{\pm}_m$ with $0 \in \partial \Omega_m$;\footnote{In particular, $\Omega^{\pm}_m$ have uniform-in-$m$ NTA constants $(C_2,R_2)$ for all $m$ sufficiently large.}
        \item $\Lambda_0$-uniformly elliptic coefficients $A_m = A_m^+ \mathbf{1}_{\Omega_m^+} + A_m^{-} \mathbf{1}_{\Omega_m^-}$ satisfying
        \begin{equation}\label{eqn:contr_1}
            \abs{A_m^+(x) - A_{0,m}^+} + \abs{  A_{m}^-(x) - A_{0, m}^- }  \le  \frac{1}{m}  \qquad \text{ in } B_{m}\,;
        \end{equation}
        for some $\Lambda_0$-uniformly elliptic $A_{0,m}^\pm \im \R^{n\times n}$;
        \item Greens functions $u_m^{\pm}$ with pole at $z_{0,m}^\pm \notin B_m$, satisfying
    \begin{align*}
    	{u_m^+(x_{0,1}^{(m),+}) \simeq h_m(0)  u_m^-(x_{0,1}^{(m),-}), \, \, \omega^+_m(B_1) \simeq h_m(0) \omega_m^-(B_1)}
    \end{align*}
    for corkscrew points $x_{0,1}^{(m),\pm} \in B_1$ associated to $\Omega_m^{\pm}$, such that for the associated $L_{A^\pm}$-elliptic measures $\omega_m^\pm$, the Radon-Nikodym derivative $h_m=\frac{d\omega_m^+}{d\omega_m^-}$ satisfies
    \begin{equation}\label{eqn:contr_h}
        \abslr{  \frac{  h_m(x)  }{h_m(0)} - 1  } \le \frac{1}{m} \qquad \text{ in } B_1\,.
    \end{equation}
    \end{itemize}
    On the other hand, for {$u_m \coloneqq  (u_m^+ - h_m(0) u_m^-)/u^+(x_{0,1}^{(m),+})$}, we have 
    \begin{align}\label{e:contradiction-close-to-2plane}
    	\norm{u_m - v}_{L^\infty(B_1)} \ge \epsilon_0\,,
    \end{align}
    for any $v$ of the form \eqref{e:two-plane-v} for some $e\in \Sbb^{n-1}$. Up to rotating the domains, notice that we may assume that $\partial \Omega_m^+$ is locally well-approximated by the boundary of the upper-half space $\R^n_+ :=\{x_n > 0\}$; namely, for each $R\geq 1$ we have
    \begin{align*}
    	\sup_{ x \in \partial \Omega_m^+ \cap B_R }  \mathrm{dist}(x, \partial \R^n_+) +\sup_{x \in \partial \R^n_+ \cap B_R} \mathrm{dist}(x, \partial \Omega_m^+) \le \frac{2}{m}.
    \end{align*}
    {It will be convienient to give names to our re-normalized Green's functions and elliptic measures, so set $c_m^+ = u_m^+(x_{0,1}^{(m), +})$, $c_m^- = u_m^+(x_{0,1}^{(m),+})/h_m(0)$, and then define 
    \begin{align*}
       v_m^{\pm} \coloneqq u_m^{\pm}/c_m^{\pm}, \qquad \mu_{m}^{\pm} \coloneqq \omega_m^{\pm}/c_{m}^\pm.
    \end{align*}
    In this notation, notice that $u_m = v^{+}_m - v_m^-$, and our normalization is so that $v_m^{\pm}(x_{0,1}^{(m), \pm}) \simeq 1$.}
    Since $\Omega_m^{\pm}$ are NTA (and hence uniform CDC) domains with constants uniform in $m$, the boundary Harnack inequality of Lemma \ref{l:boundaryharnack}, and H\"{o}lder continuity estimates\footnote{This is a combination of classical interior regularity for weak solutions of $-\diverg(A_m^\pm \nabla \cdot)=0$ together with the boundary estimates of Lemma \ref{e:boundaryholder}.} imply that for each $R\geq 1$ 
    \begin{align*}
    	\norm{{v_m^{\pm}}}_{ C^{0,s}(\Omega^{\pm}_m \cap B_R)} \le C_R
    \end{align*}
    for an $R$-dependent constant $C_R$ which is uniform in $m$. By a diagonalization argument, we thus see that we can extract a subsequence of indices $m_k$ for which the following holds for each $R \ge 1$:
    \begin{align}
    	&\lim_{k \rightarrow \infty} A_{0, m_k}^{\pm}  =  A_0^{\pm}\,, \qquad \lim_{k \rightarrow \infty }x_{0,1}^{(m_k),\pm} = x_{0,1}^{\pm },\label{eqn:contr_2}\\
    	&\lim_{k \rightarrow  \infty } \left[\sup_{ x \in \partial \Omega_{m_k}^+ \cap B_R }  \mathrm{dist}(x, \partial \R^n_+) \,+\sup_{x \in \partial \R^n_+ \cap B_R} \mathrm{dist}(x, \partial \Omega_{m_k}^+)\right]  = 0\,, \\
    	&\lim_{k \rightarrow \infty} \norm{   {v_{m_k}^{\pm}} - v^{\pm} }_{L^\infty(\Omega_{m_k}^{\pm} \cap B_R)}  = 0\,, \qquad {\nabla v^{\pm}_{m_k}} \overset{L^2_\loc}{\longrightharpoonup} \nabla v^{\pm} \qquad \text{ and } \qquad  {\mu^{\pm}_{m_k}}  \toweakstar_{\loc} \omega^{\pm}\,, \label{eqn:contr_3}
    \end{align}
    for some $v^{\pm} \in C^{0,s}_{\loc}(\overline{\R^n_{\pm}}) \cap W^{1,2}_\loc(\R^{n}_{\pm})$ and Radon measures $\omega^{\pm}$ supported on $\partial \R^n_+$. 
    % However, the convergence above and the fact that $u_{m_k}^{\pm}$, $\omega_{m_k}^{\pm}$ are respectively Greens functions and elliptic measures with pole at $z_{0,m_k}^\pm \notin B_{m_k}$ for the operator $-\mathrm{div}(A_{m_k}^{\pm} \nabla \, \cdot \, )$ and domains $\Omega_{m_k}^{\pm}$ implies that
    Moreover, thanks to the two-operator compactness result \cite{GS}*{Theorem 3.3}, $v^{\pm}$, $\omega^{\pm}$ are respectively the Greens functions and elliptic measures with pole at infinity for the operator $-\mathrm{div}( A_0^{\pm} \nabla \, \cdot \, )$ and the domain $\R^{n}_{\pm}$. In particular, $v^\pm$ are weak solutions to 
    \begin{equation}\label{e:limiting-PDE}
    \begin{cases}
    	-\mathrm{div}(A_0^{\pm} \nabla v^{\pm})= 0 &\text{ in } \R^{n}_{\pm} \\
    	v^{\pm} = 0 &\text{ on } \partial \R^n_{\pm} \\
        v^\pm > 0  &\text{ in } \R^n_{\pm}\,.
    \end{cases}
    \end{equation}
    This same compactness result further yields that $v \coloneqq v^+ - v^-$ is a weak solution of 
    \begin{align}\label{eqn:transmission1}
    	-\mathrm{div}(A_0 \nabla v) = 0 \text{ in } B_1\,,
    \end{align}
    where $A_0 = A_0^{+} \mathbf{1}_{\R^n_+} + A_0^- \mathbf{1}_{\R^n_-}$.
    %This is because $u^{\pm}$ are (locally) H\"{o}lder continuous functions in $\R^{n}_{\pm}$ with zero trace on $\partial \R^n_{\pm}$. Moreover, since 
    % \begin{align*}
    % 	\int A_{m_k}^{\pm} \nabla G_{m_k}^{\pm} \cdot \nabla \phi = \int \phi \, d\omega_{m_k}^{\pm}, \, \, \phi \in C_c^\infty(\R^n)
    % \end{align*}
    % then the weak convergence of $\nabla G_{m_k}^\pm$ to $\nabla u^{\pm}$ along with the uniform convergence of $A_{m_k}^{\pm}$ to $A_0^{\pm}$ on compact subsets of $\R^n$ (due to \eqref{eqn:contr_1} and \eqref{eqn:contr_2}),  implies that 
    % \begin{align*}
    % 	\int A_0^{\pm} \nabla u^{\pm } \cdot \nabla \phi = \int \phi \, d \omega^{\pm}, \, \, \phi \in C_c^\infty(\R^n).
    % \end{align*}
    
    % Since $A_0^{\pm}$ is constant, and since $u^{\pm}$ is a nonnegative solution to

    The limiting weak equations \eqref{e:limiting-PDE} tell us that $v^{\pm} =  \alpha^{\pm} x_n^{\pm}$ for some $0 < \alpha^{\pm} < \infty$ {(see e.g. \cite{BB})}.
    %This can be seen from the uniqueness of the Greens function with pole at infinity, along with the fact that $x_{n}^{\pm}$ are indeed nonnegative solutions in $\R^{n}_{\pm}$ with zero trace on $\partial \R^{n}_{\pm}$. 
    In addition, since $v^{\pm}(x_{0,1}^\pm ) \simeq 1$ (as a consequence of \eqref{eqn:contr_2} and \eqref{eqn:contr_3}), we must necessarily have $\alpha^{\pm} \simeq 1$ with implicit constant depending just on $n$ and the uniform-in-$m$ NTA constants $(C_2,R_2)$. 
    
    We further claim that $\alpha^{\pm}$ have the appropriate relationship \eqref{e:slopes-rel} for $e=e_n$. 
    %essentially by the fact that $h_{m_k}(x)/h_{m_k}(0) -1$ is small, as per \eqref{eqn:contr_1}. 
    % We claim that $w \coloneqq u^+ - h_0 u^-$ is a weak solution of 
    % \begin{align}\label{eqn:transmission1}
    % 	-\mathrm{div}(A_0 \nabla w) = 0 \text{ in } B_1,
    % \end{align}
    % where $A_0 = A_0^{+} \mathbf{1}_{\R^n_+} + A_0^- \mathbf{1}_{\R^n_-}$. Indeed, thanks to \eqref{eqn:contr_1}, for each $k \in \N$ and each $\vphi \in C_c^\infty( B_1)$, we have
    % \begin{align*}
    % 	\abslr{ \int A_{m_k} \nabla (   G_{m_k}^+ - h_{m_k}(0) G_{m_k}^-  ) \cdot \nabla \vphi } & = \abslr{ \int \vphi \, d\omega^+_{m_k} - \int h_{m_k}(0) \vphi \, d\omega_{m_k}^- }\\ 
    % 	& = \abslr{ \int (h_{m_k}(x) - h_{m_k}(0)) \vphi \, d\omega_{m_k}^-} \\
    % 	& \le \frac{  \norm{  \vphi  }_{L^\infty(B_1)}}{m_k} \omega_{m_k}^-(B_1) \le \frac{C \norm{  \vphi  }_{L^\infty(B_1)}}{m_k}  \rightarrow 0
    % \end{align*}
    % as $k \rightarrow \infty$. Here we are using our first claim, which showed that $\omega_{m_k}^{\pm}(B_1) \simeq 1$, because of the normalization of $G_{m_k}^{\pm}$. 
    % On the other hand, since $A_{m_k} \rightarrow A_0$ uniformly on compact subsets of $B_1 \setminus \partial \R^n_+$, one can check using the convergence in \eqref{eqn:contr_2}-\eqref{eqn:contr_3} that 
    % \begin{align*}
    % 	\int A_{m_k} \nabla (G_{m_k}^+ - h_{m_k}(0) G_{m_k}^-) \cdot \nabla \vphi  \, \, \rightarrow  \int A_0 \nabla(u^+ - h_0 u^-) \cdot \nabla \vphi 
    % \end{align*}
    % as $k \rightarrow \infty$, and so we have indeed shown \eqref{eqn:transmission1}. 
    Indeed, since $A_0$ has a jump discontinuity only at $\partial \R^n_+$, the fact that $u$ is a global solution of the PDE \eqref{eqn:transmission1} implies the transmission condition 
    \begin{align*}
    	A_0^{+} \nabla v^+ \cdot e_n =  - A_0^-\nabla v^- \cdot e_n  \qquad  \text{ on } \, B_1   \cap \{x_n = 0\}\,.
    \end{align*}
    In other words, 
    {\begin{align}\label{eqn:transmission2}
    	\alpha^+  (A_0^+ e_n \cdot e_n) =  \alpha^-  (A_0^- e_n \cdot e_n)\,,
    \end{align}}
    as claimed. 
    
    In particular, we have arrived at the conclusion that $u_{m_k} \coloneqq (u_{m_k}^+ - h_{m_k}(0) u_{m_k}^-)/u_{m}^{+}(x_{0,1}^{(m),+})$ converges uniformly in $B_1$ to the two-plane solution $v_0 := u^+ -  u^- = \alpha^+x_n^+ - \alpha^-x_n^-$, where $\alpha^{\pm}$ satisfy \eqref{eqn:transmission2}; this contradicts \eqref{e:contradiction-close-to-2plane}.
    \end{proof}
    
    We will additionally require the following characterization of the boundary behavior of continuous distributional solutions to \eqref{e:weak-sol} at regular boundary points, which is the analogue of \cite{CaffSalsa}*{Lemma 11.17} for solutions of elliptic equations. This is stated as a one-sided result, and therefore the interior PDE is made sense of weakly and there is no measure on the right-hand side.

    \begin{lemma}\label{l:boundary-behavior}
        Let $\Lambda_0>0$. Let $\Omega\subset\R^n$ be an NTA domain. Let $A\in  C^{0,s}(\overline{B_1(x_0) \cap \Omega}; \R^{n\times n})$ be a $\Lambda_0$-uniformly elliptic matrix-valued function. Suppose that $u \in W^{1,2}_{\loc}\cap C(\overline{\Omega})$ is nonnegative a weak solution of $-\diverg(A(x)\nabla u)$ in $\Omega$ that is not identically zero. Let $x_0\in \partial\Omega$ be such that $u \equiv 0$ on $B_1(x_0) \cap \partial\Omega$, and suppose that $B_\rho(y) \subset \Omega$ with $x_{0} \in \partial B_\rho(y)$. Then either $u$ grows faster than any linear function at $x_0$, or for the inward pointing normal $\nu$ of $\partial B_\rho(y)$ at $x_{0}$, near $x_0$ we have
        \begin{equation}\label{e:expansion-lb}
            u(x) \ge \alpha (\nu \cdot(x-x_{0}))^{+} + o(|x-x_0|)
        \end{equation}
        for some $\alpha > 0$. Moreover, equality holds near $x_0$ in every non-tangential region, the latter being a cone of the form
        \[
            \{y \in \Omega : \dist(y,\partial\Omega) \geq \sigma |y-x_0|\}
        \]
        for some $\sigma>0$.

        If instead $B_\rho(y) \subset \overline{\R^n\setminus\Omega}$ and $x_{0} \in \partial B_\rho(y)$ and $A \in C^{0,s}(\overline{B_1(x_0) \cap \Omega})$, then 
        \begin{equation}\label{e:expansion-ub}
            u(x) \le \beta (\nu \cdot(x-x_{0}))^{+} + o(|x-x_0|)
        \end{equation}
        for some $\beta \geq 0$, and equality holds near $x_0$ in every nontangential region. {Moreover, if $\beta>0$, then $B_\rho(y)$ is tangent to $\partial\Omega$ at $x_0$.}
    \end{lemma}

    \begin{remark}
        The conclusion of Lemma \ref{l:boundary-behavior} remains true for a CDC domain (cf. Remark \ref{r:cdc}), and the requirement of any topological assumptions on the domain only comes into play in Step 3 of the proof below. Therein, Bourgain's estimate of Corollary \ref{c:Bourgain-est} is used, which we note remains valid for general CDC domains; see e.g. \cite{AzzMou}.
    \end{remark}

    \begin{proof}
    \proofstep{Step 1: Proof of lower bound \eqref{e:expansion-lb} in expansion.}
    
        First, assume that $B_\rho(y) \subset \Omega$, with $x_0 \in \partial B_\rho(y)$. In addition, after rotating, translating and rescaling, we may assume that $B_\rho(y) = B_1(e_n)$ and $x_0 = 0$. Consider the solution $v$ of the boundary value problem
        \begin{equation}\label{e:h-PDE}
            \begin{cases}
                -\diverg(A \nabla v) = 0 & \text{in $B_\rho(y) \setminus \overline{B_{\rho/2}(y)}$} \\
                v = 0 & \text{on $\partial B_\rho(y)$} \\
                v = 1 & \text{on $\partial B_{\rho/2}(y)$}\,.
            \end{cases}
        \end{equation}
        We claim that near $0$ we therefore have
        \begin{align}
            \label{eqn:exp}
            v(x) = c_0(n, A)\frac{x_n}{\rho} + o(|x|),
        \end{align}
        for some $c_0(n,A)$ which depends implicitly on the values of $A(x)$ everywhere, but for which $C(n, \Lambda_0, \norm{A}_{C^{0,s}})^{-1} \le c_0(n, A) \le C(n, \Lambda_0, \norm{A}_{C^{0,s}})$. The expansion \eqref{eqn:exp} is a well-known property in the case when $A$ is H\"{o}lder continuous, and is closely related to the regularity for the Poisson kernel associated to the operator $-\diverg(A \nabla \, \cdot)$ in smooth domains. However, it does not appear to be explicitly written in the literature, so we provide here an outline of an alternative argument relying on boundary Schauder estimates, as follows.
        
        Since in particular $A \in C^{0,s}(  \overline{ B_\rho(y) \setminus B_{\rho/2}(y)  }  )$, and since $0 \le v \le 1$ by the maximum principle, Schauder theory for elliptic equations in divergence form (see e.g. \cite{GM12}*{Section 5.4}) shows that 
        \begin{align}\label{e:bdry-Schauder-h}
            \norm{v}_{C^{1,s}(  \overline{B_\rho(y)\setminus B_{\rho/2}(y)} \cap B_{1/2} ) } \le C_1,
        \end{align}
        where $C_1$ depends only on $n, \Lambda_0, \|A\|_{C^{0,s}}$. In particular, $\nabla v(0)$ exists, and $v|_{\partial B_\rho(y)} = 0$ forces $\nabla v(0) = a e_n$ for some $a \in [0, C_1]$. 
        
        The estimate \eqref{eqn:exp} will follow immediately once we show a uniform positive lower bound on $a$, depending only on $n, \Lambda_0, \|A\|_{C^{0,s}}$. We will derive the latter by a comparison to the solution of a divergence-form equation with frozen coefficient and same boundary data as $v$ near the origin. Fixing $\epsilon >0$ small, to be determined, we define the domain 
        \[
            U_\epsilon \coloneqq B_1  \cap B_{\rho/\epsilon}(y/\epsilon) = B_1  \cap B_{1/\epsilon}(e_n/\epsilon)\,.
        \]
        We further set $c_\epsilon \coloneqq v(\epsilon e_n)$, and compare $v_\epsilon(x) \coloneqq v(\epsilon x)   /c_\epsilon$ to the solution $w_\epsilon$ of the boundary value problem
        \begin{equation}\label{e:w_eps-PDE}
            \begin{cases}
                -\diverg(A(0) \nabla w_\epsilon) = 0 & \text{in $U_\epsilon$ }, \\
                w_\epsilon = v_\epsilon & \text{on $\partial U_\epsilon $}. 
            \end{cases} 
        \end{equation}
        By the boundary Harnack inequality for $v$ (cf. Lemma \ref{l:boundaryharnack}), we have 
        \begin{align*}
            &0 \le  v(x)/c_\epsilon \le  C \qquad \text{for $x \in B_{2\epsilon} \cap B_\rho(y)$\,,} \\
            &v(x)/c_\epsilon \ge  C^{-1} \qquad \text{for $x \in \partial B_\epsilon \cap B_{\epsilon/2}(\epsilon e_n)$\,.}
        \end{align*}
        This in particular implies that the boundary data $v_\epsilon|_{\partial U_\eps}$ for $w_\epsilon$ is nonnegative and bounded, and 
        \begin{equation}\label{e:v_eps-bounds}
        \begin{cases}
            v_\epsilon \ge C^{-1} & \text{on $\partial U_\epsilon \cap B_{1/2}(e_n)$\,,} \\
            v_\eps \leq C & \text{on $U_\eps$\,,} \\
            w_\epsilon = v_\epsilon \equiv 0 & \text{on $B_1 \cap \partial U_\epsilon$\,.}
        \end{cases}
        \end{equation}
        Since $w_\epsilon$ satisfies \eqref{e:w_eps-PDE}, the above conditions (along with the fact that $e_n$ is the inner unit normal to $\partial U_\epsilon$ at $0$) imply that 
        \begin{align}\label{eqn:w_close}
            \abs{w_\epsilon(x) - b x_n} \le C \abs{x}^2\,, \qquad x \in B_{1/2} \cap U_\epsilon,
        \end{align}
        with $C^{-1} \le b \le C$, and with $C$ depending only on $n, \Lambda_0$ (in particular, independent of $\epsilon$). On the other hand, thanks to the PDE \eqref{e:h-PDE} solves by $v$, we know that $v_\epsilon$ solves the equation
        \[
                -\diverg(A_\epsilon \nabla v_\epsilon) = 0  \text{ in $U_\epsilon$ },
        \]
        for $A_\epsilon(x) := A(\epsilon x )$. Combining this with the Poincar\'{e} inequality (since $v_\epsilon$ and $w_\epsilon$ have the same trace on $\partial U_\eps$), quantitative stability for $w_\eps - v_\eps$ (i.e. an $L^2$-gradient bound in terms of the oscillation of $A_\eps$), and Caccioppoli inequality for $v_\epsilon$ (with a uniform upper bound by \eqref{e:v_eps-bounds}), we obtain
        \begin{align}\label{eqn:v_close}
            \int_{U_\epsilon } (v_\epsilon - w_\epsilon)^2 \le C \int_{U_\epsilon} \abs{ \nabla v_\epsilon - \nabla w_\epsilon }^2 \le C \norm{A(0) - A_\epsilon}_{L^\infty(U_\epsilon)}^2 \int_{U_\epsilon} \abs{\nabla v_\epsilon}^2 \le C \norm{A}_{C^{0,s} } \, \epsilon^{2s },
        \end{align}
        with $C$ depending only on $n, \Lambda_0$. Finally, the same boundary Schauder estimates \eqref{e:bdry-Schauder-h} hold for $v_\epsilon$, namely
        \begin{align}\label{eqn:veps_grad}
            [\nabla v_\epsilon]_{C^{0,s}(   B_{1/2} \cap \overline{U_\epsilon} )} \le C_1 \,,
        \end{align}
        uniformly in $\epsilon$. Combining \eqref{eqn:w_close}, \eqref{eqn:v_close}, and \eqref{eqn:veps_grad}, we see that the uniform non-degeneracy of $b$ implies that if $\abs{\nabla v_\epsilon(0)} \le \delta$ then we obtain a contradiction for $\delta$ and $\epsilon$ sufficiently small, depending on $n, \Lambda_0, \|A\|_{C^{0,s}}$. Hence, there exist $\delta_0, \epsilon_0$ depending just on $n, \Lambda_0, \|A\|_{C^{0,s}}$ such that
        \begin{align*}
            \abs{\nabla v_{\epsilon_0}(0)} = \frac{\epsilon_0 a}{c_{\epsilon_0}} \ge \delta_0.
        \end{align*}
        By the usual Harnack inequality for $v$, we see that $c_{\epsilon_0}$ depends just on $n, \epsilon_0$, and $\|A\|_{C^{0,s}}$, and so we indeed obtain the claimed lower bound on $a$.

        Now, let us propagate the expansion from $v$ to $u$. For each $k \in \N$, let
        \begin{equation}\label{e:alpha_k}
            \alpha_k := \sup\{ \mu : u(x) \geq \mu v(x)  \, \, \text{in $B_{2^{-k}}\cap B_\rho(y)$} \}\,.
        \end{equation}
        Observe that $\alpha_k > 0$ are non-decreasing in $k$ by construction, and $\alpha_1 >0$ (the latter follows by the Harnack inequality and maximum principle). We may thus consider $\alpha_\infty := \sup_k \alpha_k$. If $\alpha_\infty = + \infty$, $u$ grows faster than any linear function near $x_0$, because of the expansion \eqref{eqn:exp} we obtained for $v$. Otherwise, $\alpha_\infty < + \infty$, in which case we let $\alpha = \frac{c_0(n, A)}{\rho} \alpha_\infty$ for $c_0(n,A)$ as in \eqref{eqn:exp}, and so, by definition, we obtain
        \[
            u(x) \geq \alpha_\infty v(x) + o(|x|) = \alpha x_n + o(\abs{x})\,, \qquad x \in B_\rho(y).
        \]
        The inequality $u(x) \ge \alpha x_n + o(\abs{x})$ for $x \in \Omega \setminus B_\rho(y)$ near the origin holds trivially, since $u \ge 0$ and $x_n = o(\abs{x})$ in that region. This proves this existence of \eqref{e:expansion-lb} for this choice of $\alpha > 0$, as desired.
        
        \vspace{0.5em}
        \proofstep{Step 2: Equality in non-tangential regions.}

        Let us now verify that equality holds in \eqref{e:expansion-lb} in any non-tangential region. Assume for the sake of contradiction that there exists $\delta_0 > 0$ and a sequence of points $x^k \in B_1 \cap B_\rho(y)$, $ x^k \rightarrow 0$ for which {$\dist(x^k, 0) = r_k = \abs{x^k} \le \sigma^{-1} \dist(x^k, \partial B_\rho(y))$} for some $\sigma>0$, and yet
        \begin{align*}
            u(x^k) \ge \alpha_\infty v(x^k) + \delta_0 \abs{x^k}\,, \qquad k \in \N.
        \end{align*}
        Choosing $\ell_k$ so that $ 2^{-\ell_k-2} < \abs{x^k} \le 2^{-\ell_k-1} $, we see that $ u - \alpha_{\ell_k}v \ge 0$ is a nonnegative solution of $ -\diverg(A \nabla w) = 0$ in $B_{2^{-\ell_k}}$, where $\alpha_{\ell_k}$ is as in \eqref{e:alpha_k}. Moreover, \eqref{eqn:exp} together with our earlier definition of $\alpha_\infty$ yields
        \[
            u(x^k) - \alpha_{\ell_k} v(x^k) \ge u(x^k) - \alpha_\infty v(x^k) \ge \delta_0 \abs{x^k}\,,
        \]
        and so we have
        \begin{align*}
            u(x) - \alpha_{\ell_k}v(x) \ge c \delta_0 \abs{x^k}\,, \qquad x \in  \cap B_{\epsilon 2^{-\ell_k}}(x^k) \cap \partial B_{r_k}
        \end{align*}
        for a suitably small choice of $\epsilon = \epsilon(\sigma) >0 $, by the Harnack inequality and the fact that $\abs{x^k} \simeq_\sigma \dist(x^k, \partial B_\rho(y))$. 
        
        We now proceed to bound the $\delta_0 \abs{x^k}$ deficit below in terms of $v$ itself, which will produce a larger lower bound than $\alpha_\infty$ for $k$ large enough, contradicting its definition as a supremum of $\alpha_k$. Since $A$ is H\"{o}lder continuous, then, arguing as in Step 1, we know that the solution $g_k$ of
        \[
            \begin{cases}
                -\diverg(A \nabla g_k) = 0 & \text{in $B_{r_k} \cap B_{\rho}(y)$ }, \\
                v=g_k = (c \delta_0 \abs{x^k})\mathbf{1}_{  B_{\epsilon 2^{-\ell_k}}(x^k)} & \text{on $\partial \left(B_{r_k} \cap B_{\rho}(y) \right)  $}. 
            \end{cases} 
        \]
        satisfies the lower bound
        \begin{align*}
            g_k(x) \ge  a \dist(x, \partial B_\rho(y))\,, \qquad x \in B_{r_k/2} \cap B_\rho(y)
        \end{align*}
        for some $a = a(n,\|A\|_{C^{0,s}},\Lambda_0, \delta_0) > 0$. On the other hand, another application of \eqref{eqn:exp} from Step 1 is that in particular we have
        \[
            v(x) \le C C_1 \dist(x, \partial B_\rho(y)) \qquad \text{for $x \in B_{r_k/2} \cap B_\rho(y)$\,,}
        \]
        where $C_1$ is as in \eqref{e:bdry-Schauder-h}. In particular, we conclude that there exists $\tau=\tau(n,\|A\|_{C^{0,s}},\Lambda_0, \delta_0) > 0$ such that $g_k \ge \tau v$ in $B_{r_k/2} \cap B_\rho(y)$. By the maximum principle in $B_{r_k} \cap B_\rho(y)$, we thus have
        \begin{align*}
            u(x) \ge \alpha_{\ell_k}v(x)  + g_k(x) \ge (\alpha_{\ell_k} + \tau) v(x)\,, \qquad x \in B_{r_k/2} \cap B_\rho(y).
        \end{align*}
        For $k$ large enough, 
        %so that $\alpha_{\ell_k} \ge \alpha_\infty -\tau/2$, 
        we thus obtain a contradiction to the definition of $\alpha_\infty$. We therefore indeed have $u(x)  = \alpha_\infty v(x) + o(\abs{x})$ for any $x \in \Omega$ approaching $x_0$ non-tangentially.

        \vspace{0.5em}
        \proofstep{Step 3: complementary touching ball.}
    
        Let us now consider the case when the touching ball $B_\rho(y)$ is instead contained in $\R^n \setminus \Omega$, and $x_0 \in \partial B_\rho(y)$. Extend $u$ by zero on $\R^n \setminus \Omega$. Again, we may assume after rotating and rescaling that $x_0 = 0$, $\rho = 1$, and $y = - e_n$. First, take $\overline{A}$ to be a $C^{0,s}$ extension of $A$ to $B_{10\rho}(y)$, and consider the solution $v(x)$ to the problem
        \[
            \begin{cases}
                -\diverg(\overline{A} \nabla v) = 0 & \text{in $B_2 \setminus B_\rho(y) $} \\
                v = 0 & \text{on $\partial B_\rho(y)$} \\
                v = 1 & \text{on $\partial B_2$}\,.
            \end{cases}
        \]
        Extend $u$ by zero outside $\Omega$, so that $u$ is a subsolution of $-\diverg(A \nabla u) \ge 0$ in $B_2$. As in the proof of \eqref{eqn:exp} in Step 1, near the origin we have
        \begin{align*}
            v(x) = c_0(n, A)\frac{x_n}{\rho} + o(\abs{x})\,.
        \end{align*}
        By the maximum principle, analogously to \eqref{e:alpha_k} we may define
        \begin{align*}
            \beta_k \coloneqq \inf \{\mu \ge 0 \, : \, \mu v(x) \ge u(x)\text{ in } B_{2^{-k}} \setminus B_\rho(y) \}\,,
        \end{align*}
        for $k\in \N$, so that $\beta_k \ge 0$ are non-increasing, and thus $\beta_\infty = \inf_k \beta_k \ge 0$ exists. Setting $\beta = \beta_\infty c_0(n,A)/\rho$, for $x \not \in B_\rho(y)$ (in particular for every $x\in \Omega$) near the origin we have
        \begin{align*}
            u(x) \le \beta_\infty v(x) + o(\abs{x}) \le \beta x_n^+ + o(\abs{x})\,,
        \end{align*}
        %Of course the same inequality holds for $x \in B_\rho(y)$ since $u = 0$ there.
        This yields \eqref{e:expansion-ub}, and the very same reasoning as in Step 2 yields equality in non-tangential regions (here we use that $u$ extended by zero is a sub-solution, and thus still satisfies a maximum principle). Let us therefore move on to showing that if $\beta > 0$, then $B_\rho(y)$ is tangent to $\partial \Omega$ at $0$. 

        We prove this claim by contradiction; note that this is the only part that relies on the CDC hypothesis. Suppose for a contradiction that $\beta > 0$ but $\partial \Omega$ does not have a tangent at zero. Then there is a sequence of points $x^k \in \partial \Omega \cap B_1$, $x^k \rightarrow 0$, so that $\dist(x^k, \partial B_\rho(y)) \le r_k = \abs{x^k} \le \sigma^{-1} \dist(x^k, \partial_\rho (y))$ for some $\sigma >0$. Choose $\ell_k$ so that $2^{-\ell_k-2} < r_k \le 2^{-\ell_k-1}$, and define the following sets. Let $\Gamma_k \coloneqq \partial \Omega \cap B_{\epsilon r_k}(x^k)$ for a fixed choice of $\epsilon=\epsilon(\sigma) > 0$ sufficiently small so that $B_{\epsilon r_k}(x^k)$ is well-separated (with distance comparable to $r_k$) from $\partial B_\rho(y)$. Let $U_k \coloneqq B_{2^{-\ell_k}}  \setminus (\Gamma_k \cup B_{\rho}(y))$, and separate the boundary $\partial U_k$ into the three pieces
        \begin{align*}
            \partial U_k = (\partial B_{2^{-\ell_k}} \setminus B_\rho(y))  \, \cup (B_{2^{-\ell_k}} \cap \partial B_\rho(y)) \cup \Gamma_k \eqqcolon \Sigma_{k,1} \cup \Sigma_{k,2} \cup \Gamma_k.
        \end{align*}
        Observe that by construction, we may decompose $v$ as $v = v_{\Sigma_{k,1}} + v_{\Gamma_k} $ where 
        \begin{align*}
            \begin{cases}
                -\diverg(A \nabla v_{\Sigma_1})   = 0 &  \text{ in } U_k, \\
                 v_{\Sigma_{k,1}}  = v \mathbf{1}_{\Sigma_{k,1}} & \text{ on } \partial U_k,
            \end{cases}
        \end{align*}
        and similarly for $v_{\Gamma_k}$. Then for some $\tau > 0$ depending on $n$, $\Lambda_0$, $\|A\|_{C^{0,s}}$, $\epsilon$, and $\sigma$, we have
        \begin{align*}
            v_{\Gamma_k}(x) \ge \tau v(x)\,, \qquad x \in B_{r_k/2} \setminus B_\rho(y).
        \end{align*}
        Indeed, this is a consequence of Bourgain's estimate (Corollary \ref{c:Bourgain-est}) and \eqref{eqn:exp}, which together tell us that for $k$ large enough, for $x\in B_{r_k/2} \setminus B_\rho(y)$ we have 
        \begin{align*}
            v_{\Gamma_k}(x) \ge a \dist(x, \partial B_\rho(y)) \ge \tau v(x)\,,
        \end{align*}
        %by the same estimates shown at the begining of the proof of the Lemma. 
        for some $a=a(n, \Lambda_0, \|A\|_{C^{0,s}}, \epsilon, \sigma)>0$. In particular, this implies that 
        \begin{align*}
            v_{\Sigma_{k,1}}(x) \le (1-\tau) v(x), \, \,x \in B_{r_k/2} \setminus B_\rho(y).
        \end{align*}
        Noticing that $u \le \beta_k v|_{\Sigma_{k,1}}$ on $\partial U_k$, the maximum principle for $u$ then yields
        \begin{align*}
            u(x) \le \beta_k (1-\tau) v(x) \,, \qquad x \in B_{r_k/2} \setminus B_\rho(y) \supset B_{2^{-\ell_k-3}} \setminus B_\rho(y).
        \end{align*}
        In particular, this shows that $\beta_{k+3} \le (1-\tau)\beta_k$ for $k$ sufficiently large. We conclude that $\beta_\infty =0$, which is not possible unless $u \equiv 0$. 
        
        The proof of the lemma is therefore complete.
    \end{proof}

    It will henceforth be convenient to work with cylindrical domains. For $r>0$, we write $B_r':= B_r\cap \{x_n=0\}$ and $\Ccal_r := B'_r \times (-r,r)$. We will now work under the following assumption, which we may easily ensure by localizing the hypotheses of Assumption \ref{a:main2}, recentering and rescaling.
    %, and renormalizing $\omega^+$ by $h(0)$.
    
    \begin{assumption}\label{a:fb-starting-pt}
    Let $n \in \N$, $n \geq 2$, and $\Lambda_0 > 0$. Let $\Omega^{\pm}$, $\partial\Omega$, $A^{\pm}$, $L_{A^\pm}$, $u^\pm$ and $\omega^\pm$ be as in Assumption \ref{a:main2}. Suppose in addition that $A^\pm\in \Lip(\R^n;\R^{n\times n})$. Moreover, suppose that $(\omega^+,\omega^-)\in \Dcal(A^+,A^-,\Ccal_1)$, with the Radon-Nikodym derivative $h=\tfrac{d\omega^+}{d\omega^-}$ satisfying $\log h \in C^{0,s}(\partial\Omega)$. Extend $\log h$ to a $C^{0,s}$-function on $\Ccal_1$ via the Whitney extension theorem (see e.g. \cite{AlvMitMit}); this will be necessary later in the proof of Lemma \ref{l:subsol-family}. Suppose in addition that the poles $z_0^\pm$ lie outside $\Ccal_1$, so that $u = u^+ - {h(0)}u^- \in W^{1,2}\cap C(\Ccal_1)$ is a distributional solution to
    \begin{equation}\label{e:weak-sol}
        L^{A} u := -\diverg (A(u) \nabla u) = -(\omega^+ -{h(0)}\omega^-)\,,
    \end{equation}
    as given by Definition \ref{d:cda1a2} with $\nu^\pm = \omega^\pm$, where
    \[
        A(u) := A^+ \mathbf{1}_{\Omega^+_u} + A^- \mathbf{1}_{\overline{\Omega}^-_u}\,.
    \]
    Here, $\Omega^+_u := \{u > 0\}\cap \Ccal_1 = \Omega^+\cap \Ccal_1$, $\Omega^-_u:= \{u<0\}\cap \Ccal_1 = \Omega^-\cap \Ccal_1$ and $\partial\Omega_u := \partial\Omega_u^\pm \equiv \{u=0\}$, namely,
     $$
    - \int_{\Omega_u^+\cup \Omega_u^-} \langle A(u) \nabla u(x), \nabla \varphi(x) \rangle \, dx = \int_{\partial \Omega_u} \varphi \, d \omega^+ - {h(0)} \int_{\partial \Omega_u} \varphi \, d \omega^- \,.
    $$
    Analogously, for any $x_0 \in \Ccal_1$, $u^+ - h(x_0) u_-$ is a distributional solution to 
    \[
        -\diverg (A(u) \nabla(u^+ - h(x_0) u_-)) = -(\omega^+ -{h(x_0)}\omega^-).
    \]
\end{assumption}

Notice that \eqref{e:weak-sol} can be guaranteed by Proposition \ref{p:GF-weak-pde}, together with localizing, rescaling, and renormalizing and assuming that the difference of Greens functions $u$ has no pole in $\Ccal_1$, thus suppressing its implicit dependence on a pole $y \notin \Ccal_1$.
        
Fix $p> n$ arbitrarily. We will henceforth be working with a suitable notion of viscosity solution to the problem \eqref{e:weak-sol}. Let us first recall the notion of of an $L^p$ viscosity solution for the interior PDE.

\begin{definition}[Interior $L^p$ viscosity solutions]
    Let $\Lambda_0$, $n \geq 2$, let $\Omega$ be an open set and let $u \in C(\Omega)$. Let $A_0$ be a symmetric, $\Lambda_0$-uniformly elliptic, Lipschitz matrix-valued function, and let $L_0:=-\diverg(A_0 \nabla \cdot) = 0$. Recall that $u$ is a classical viscosity subsolution (resp. supersolution) of $L_0 u = 0$ if for every $x_0 \in \Omega$ and every $\vphi \in C^2(\Omega)$ that touches $u$ from above (resp. below) at $x_0$, we have $(L_0 \vphi)(x_0) \leq 0$ (resp. $(L_0 \vphi)(x_0) \geq 0$). 
    
    Given $p > n/2$, so that $u \in C^{0,2-n/p}$ by the Sobolev-Morrey embedding, we say that $u$ is an $L^p$ viscosity subsolution (resp. supersolution) of $L_0 u = 0$ if for every $x_0 \in \Omega$ and every $\vphi \in C^2(\Omega)$ that touches $u$ from above (resp. below) at $x_0$, for every $\eps>0$ and every sufficiently small open neighborhood $U$ of $x_0$, we have $|\{L_0 \vphi < \eps \} {\cap U }  | > 0$ (resp. $|\{L_0 \vphi > -\eps \} {\cap U }| > 0$).

    We say that $u$ is a (classical or $L^p$) viscosity solution of $L_0 u=0$ if it is both a subsolution and a supersolution.
\end{definition}

\begin{definition}[Viscosity solutions of the free-boundary problem]\label{d:viscosity-sol}
    Let $p > n/2$. We say that a function $u\in C(\Ccal_1) \cap W^{2,p}(\Omega_u^+ \cup \Omega_u^-)$ is a \emph{($W^{2,p}$-strong) viscosity subsolution of \eqref{e:weak-sol}} if
    \begin{enumerate}
        \item $L_{A^+} u \leq 0$ in $\Omega^{+}_u$ and $L_{A^-}u \leq 0$ in $\Omega^{-}_u$ pointwise a.e.;
        \item If $B_\rho(y) \subset \Omega_u^+$ and $x_{0} \in \partial B_\rho(y) \cap \partial \Omega_u$, then for the inward pointing unit normal $\nu$ of $\partial B_\rho(y)$ at $x_{0}$, $u$ has the following asymptotic development near $x_0$:
        $$
            u(x) \ge \alpha (\nu \cdot(x-x_{0}))^{+} - \beta (\nu \cdot (x-x_{0}))^{-} + o(|x-x_0|)
        $$
        for some $\beta \ge 0$ and $\alpha$ such that
        \begin{equation}\label{e:viscosity-bdry-subsol}
            \alpha \ge \beta \frac{h(x_0)}{h(0)} \frac{(A^-(x_0) \nu)\cdot \nu}{(A^+(x_0)\nu) \cdot \nu}\,;
        \end{equation}      
    \end{enumerate}
        We say that $u\in C(\Ccal_1)$ is an $L^p$ viscosity subsolution of \eqref{e:weak-sol} if (1) above is instead replaced with the requirement that $u$ is an $L^p$ viscosity subsolution of $L_{A^+} u = 0$ in $\Omega^{+}_u$ and of $L_{A^-}u \leq 0$ in $\Omega^{-}_u$.
    
    We say that such a $u$ is a ($W^{2,p}$ strong or $L^p$) \emph{viscosity supersolution of \eqref{e:weak-sol}} if the inequalities are reversed in (1), and if in place of (2) we instead have the following property: 
    \begin{itemize}
        \item[(3)] if $B_\rho(y) \subset \Omega^{-}_u$ and $x_{0} \in \partial B_\rho(y) \cap \partial \Omega_u$, then for the outward pointing unit normal $\nu$ of $\partial B_\rho(y)$ at $x_{0}$, $u$ has the following asymptotic development near $x_0$:
        $$
            u(x) \le \alpha (\nu \cdot(x-x_{0}))^{+} - \beta (\nu \cdot (x-x_{0}))^{-} + o(|x-x_0|)
        $$
        for some $\beta \ge 0$ and $\alpha$ such that
        \begin{equation}\label{e:viscosity-bdry-supersol}
            \alpha \le \beta \frac{h(x_0)}{h(0)} \frac{(A^-(x_0) \nu)\cdot \nu}{(A^+(x_0)\nu) \cdot \nu}\,.
        \end{equation}
    \end{itemize}
    We say that such a $u$ is a ($W^{2,p}$ strong or $L^p$) \emph{viscosity solution} of \eqref{e:weak-sol} if it is both a subsolution and a supersolution.
\end{definition}

\begin{remark}\label{r:strong-visc-implies-Lp}
    Note that any $W^{2,p}$ pointwise a.e. solution (resp. subsolution, supersolution) of $L_0 u = 0$ in $\Omega$ is in particular an $L^p$ viscosity solution (resp. subsolution, supersolution), so in particular any $W^{2,p}$ strong solution (resp. subsolution, supersolution) of \eqref{e:weak-sol} is an $L^p$ viscosity solution (resp. subsolution, supersolution) of \eqref{e:weak-sol}.
\end{remark}

    \begin{remark}
        Note that our notions of viscosity solution are consistent with those in \cite{Ferrari-Salsa}, and differ slightly in the interior to that originally considered in \cite{Caff1-Lip-implies-reg,Caff2-flat-implies-Lip,Caff3}. The version herein is more suitable for an interior PDE that has lower order terms which are merely $L^\infty$ and therefore not defined pointwise everywhere.
    \end{remark}
    
    We will often refer to points $y$ for which (2) (resp. (3)) holds as \emph{regular boundary points} for $\Omega_u^+$ (resp. $\Omega_u^-$).
    
%    Super-solutions (and {regular boundary points} for $\Omega_u^-$) are defined similarly, with all the inequalities above reversed and the ball $B(y,\rho) \subset \Omega^{-}_u$. A solution is any continuous function that is both a sub- and a super-solution.

    We will often wish to work with two-plane solutions that are in addition viscosity solutions to \eqref{e:weak-sol}; we will refer to these as two-plane solutions of \eqref{e:weak-sol}. By analogous reasoning to that in \cite{GS} (see also \cite{AM}), it is easy to verify that any distributional solution of \eqref{e:weak-sol} is in particular a viscosity solution. However, since we have variable coefficients herein, we repeat the argument here for the convenience of the reader. We begin with the following important lemma, which allows us to deduce closeness to two-plane solutions from flatness of the boundary and closeness of the coefficients and the Radon-Nikodym derivative $h$ to respective constants.

We now have the following lemma, which will allow us to verify that our normalized difference of Greens functions is indeed a viscosity solution to our free-boundary problem.

    \begin{lemma} \label{l:twoplane-at-touching-pts}
    Suppose that the hypotheses of Assumption \ref{a:fb-starting-pt} hold. If $B_\rho(y) \subset \Omega^{-}_u$ or $B_\rho(y) \subset \Omega^{+}_u$ with $x_{0} \in \partial B_\rho(y) \cap \{u=0\}$, then there exists a unique two-plane solution $P= P_{x_{0}}$ so that near $x_0$,
    \begin{equation} \label{e:am36}
        u(x) - P(x-x_{0})= o(|x-x_{0}|).
    \end{equation}
    In particular, the rescalings
    $$
        u_{x_0,r}(\cdot) := \frac{u(r \cdot + x_{0})}{r}
    $$
    converge locally uniformly to $P$. Moreover, the following three properties hold:
    \begin{enumerate}
        \item For all $\Lambda > 0$,
    \begin{equation} \label{e:l1setconv}
        \frac{|(\Omega^{\pm}_u \Delta \Omega^{\pm}_P) \cap B_{r\Lambda}(x_{0})|}{|B_{r\Lambda}(x_{0})|} \rightarrow 0 \qquad \text{as $r\to 0$};
    \end{equation} \label{cond1}
        \item $u_{r} \to P$ strongly in $L^{2}_\loc$ and weakly in $W^{1,2}_\loc$; \label{cond2}
        \item the pushforwards $\omega^-_r := r^{-(n-1)}T_{a,r}[\omega^-]$ of $\omega^-$ under the maps $T_{a,r}(x) := \frac{x-a}{r}$ converge locally weakly-$*$ to the (unique!) tangent measure $\omega^-_\infty:= c_0\Hcal^{n-1}\mres \{P=0\} \in \Fcal$, for some $c_0>0$, while $\omega^+_r$ converge to $h(x_0) c_0\Hcal^{n-1}\mres \{P=0\}$; \label{cond3}
        \item  $P$ is a distributional solution of 
        \begin{equation}\label{e:weak-sol-P}
        	L^{A_{x_0}} P := -\diverg (A_{x_0}(P) \nabla P) = -(h(x_0)-1)\omega^-_\infty\,,
        \end{equation}
        where $A_{x_0}(P):= A^+(x_0)\mathbf{1}_{P>0} + A^-(x_0)\mathbf{1}_{P<0}$. \label{cond4}
    \end{enumerate}
\end{lemma}

\begin{proof}
First, let us prove the expansion \eqref{e:am36} for \emph{some} two-plane function $P$, using Lemma \ref{l:boundary-behavior} and a non-degeneracy argument from the proof of \cite[Lemma 3.6]{AM}. Assume that $B_\rho(y) \subset \Omega_u^-$ with $x_0 \in \partial B_\rho(y) \cap \{u = 0\}$. Since $B_\rho(y) \subset \Omega_u^-$, Lemma \ref{l:boundary-behavior} implies that for $x$ near $x_0$ we have the asymptotic expansion 
\begin{align}\label{e:u^+ub}
    u^+(x) \le \beta(\nu \cdot (x-x_0))^+ + o(\abs{x-x_0}) \qquad \text{for some $\beta \ge 0$.}
\end{align}
Similarly, either $u^-$ grows faster than any linear function around $x_0$, or for $x$ near $x_0$ we have in addition
\begin{align}\label{e:u^-lb}
    u^-(x) \ge \alpha ((-\nu) \cdot(x-x_0))^+ + o(\abs{x-x_0}) \qquad \text{for some $\alpha > 0$\,.}
\end{align}
Here, $\nu$ is the unit outer normal to $\partial B_\rho(y)$ at $x_0$. We will now proceed to show that $\beta>0$ and $u^-$ cannot grow faster than any linear function around $x_0$.

First of all, note that the expansions \eqref{e:u^+ub}, \eqref{e:u^-lb} in particular imply that
\begin{equation}\label{e:growth-bds-u^pm}
    \sup_{B_r(x_0)} u^- \gtrsim r \qquad \text{and} \qquad \sup_{B_r(x_0)}u^+ \lesssim r \lesssim \sup_{B_r(x_0)} u^-\,,
\end{equation}
for all $r >0$ sufficiently small. Now, consider the rescaled, re-normalized solutions 
\[
    v_r(y) \coloneqq \frac{u^+(x_0 + ry) - h(x_0) u^-(x_0 + ry)}{\sup_{B_r(x_0)}u^-}
\]
in $B_1$; these are uniformly H\"{o}lder continuous in $B_{1}$ thanks to Lemma \ref{e:boundaryholder} and Lemma \ref{l:boundaryharnack}. Moreover, since $h(x_0) > 0$ is a positive constant, the NTA condition on $\Omega_u^-$  combined with the growth bounds \eqref{e:growth-bds-u^pm} tell us that 
\begin{equation}\label{e:v_r-bounds}
    0 < h(x_0) \lesssim \sup_{B_1} \abs{v_r} \lesssim 1 + h(x_0) \qquad \text{uniformly in $r$.}
\end{equation}
Let us now suppose for the sake of contradiction that there exists a sequence $r_k \downarrow 0$ for which 
\begin{equation}\label{eqn:contr}
\lim_{k \rightarrow \infty } \frac{\sup_{B_{r_k}(x_0)} u^+  }{\sup_{B_{r_k}(x_0)} u^-  } = 0.
\end{equation}
Since $\{v_{r_k}\}$ are uniformly H\"{o}lder in $k$, we may choose a subsequence (not relabeled) and $v \in W^{1,2}(B_1)$ so that $v_{r_k} \rightarrow v$ uniformly in $B_1$ and weakly in $W^{1,2}(B_1)$. Since $u^+ - h(x_0) u^-$ solves 
\begin{align*}
    -\Div(A \nabla (u^+ - h(x_0)u^-)) = -(\omega^+ - h(x_0) \omega^-) = - (h(x)-h(x_0)) d\omega^-(x)\,,
\end{align*}
one readily checks that the H\"{o}lder continuity of $\log(h)$ implies that $v$ solves a uniformly elliptic equation in $B_1$. Moreover, the assumption \eqref{eqn:contr} implies that $v \le 0$, while the uniform bounds \eqref{e:v_r-bounds} imply that $v$ is a non-trivial solution. {However, upon taking a further subsequence if necessary, the existence of a corkscrew ball of radius comparable to $r_k$ in $\Omega^+_u \cap B_{r_k}(x_0)$ implies that there is a non-trivial ball $\tilde{B} \subset B_1$ where $v \equiv  0$.} Since $v$ is non-trivial, this is a contradiction to the Harnack inequality, and thus we have proved that indeed $\sup_{B_r(x_0)} u^+ \gtrsim \sup_{B_r(x_0)}u^-$ holds uniformly for all $r$ sufficiently small.

Returning to our expansions \eqref{e:u^+ub}, \eqref{e:u^-lb} for $u^+$ and $u^-$, we thus conclude that $\sup_{B_r(x_0)} u^{\pm} \simeq r$ for all $r > 0$ sufficiently small, so indeed we have $\beta  >0 $ and $u^-$ cannot grow faster than any linear function around $x_0$, as claimed. We thus conclude via Lemma \ref{l:boundary-behavior} that in fact $B_\rho(y)$ is tangent to $\partial \Omega$ at $x_0$. The same lemma further tells us that $u^+(x) = \beta (\nu \cdot (x-x_0))^+ + o(\abs{x-x_0})$ in non-tangential regions (and similarly for $u^-$), and thus the existence of the tangent to $\partial \Omega$ at $x_0$ implies that 
\begin{align}
    u(x) - P(x) = o(\abs{x-x_0})
\end{align}
for 
\[
    P(x) = \beta(\nu \cdot (x-x_0))^+ - h(0) \alpha((-\nu) \cdot (x-x_0))^+\,,
\]
as desired.

For the remaining properties, the arguments remain completely unchanged from that of \cite{GS}*{Lemma 4.6}, but we provide them here for convenience, regardless. We may again assume without loss of generality that $x_{0} = 0$ and simply write $u_r$ in place of $u_{0,r}$ for simplicity. Moreover, observe that $\Omega^{\pm}_P$ are half-spaces and hence invariant under scaling. This in particular guarantees that for any $N>0$ such that $B_{rN} \subset B_1$,
    \begin{align*}
        \frac{|(\Omega^{\pm}_u \Delta \Omega^{\pm}_P) \cap B_{rN}|}{|B_{rN}|}  & = \frac{|(\Omega^{\pm}_{u_{rN}} \Delta \Omega^{\pm}(P)) \cap B_{1}|}{|B_{1}|} \\
        & \le \int_{B_{1}} |\mathbf{1}_{\Omega^+_{u_{rN}}} - \mathbf{1}_{\Omega^+_{P}}| + |\mathbf{1}_{\Omega^-_{u_{rN}}} - \mathbf{1}_{\Omega^-_{P}}| \,,
    \end{align*}
    where $A\Delta B$ denotes the symmetric difference between sets $A$ and $B$. The dominated convergence theorem guarantees that the right-hand side converges to zero as $r \to \infty$ for any fixed $N$, which in turn implies \eqref{cond1}.

    As for \eqref{cond2}, it suffices show that for any fixed $N >1$, for all $r>0$ sufficiently small we have $\| u_{r}\|_{W^{1,2}(B_{N})} \leq C < \infty$, for a uniform constant $C$, since this would guarantee subsequential compactness, which then upgrades to convergence to the unique limit $P$ by \eqref{e:am36}. To see that such a uniform local $W^{1,2}$-bound indeed holds, first observe that the Caccioppoli inequality with test function $\varphi \in W^{1,\infty}_{0}(B_{N+1})$ satisfying $\varphi \equiv 1$ on $B_{N}$ and $\|\nabla \varphi\|_{L^\infty(B_{N+1})} \lesssim 1$ yields
    \begin{align*}
    \int_{B_{N}} |\nabla u_{r}|^{2} \le \int |\nabla u_{r}|^{2} \varphi^{2} \lesssim_{\Lambda_{0}} \int |\nabla \varphi|^{2} u^{2} \lesssim \int_{B_{N+1} } u_{r}^{2}.
    \end{align*}
    Combining this again with \eqref{e:am36}, we observe that for $r>0$ sufficiently small enough, we have $|u_{r}| \lesssim N+1$ on $B_{N+1}$, where the implicit constant is dependent on the H\"{o}lder seminorms of $A^\pm$ but independent of $N$, and thus
    $$
        \int_{B_{N}} |\nabla u_{r}|^{2} \lesssim (N+1)^{2} |B_{N+1}|.
    $$
    In particular, yet another application of \eqref{e:am36} gives
    $$
        \|u_{r}\|_{W^{1,2}(B_{N})}^{2} \lesssim N^{n+2} + (N+1)^{n+2} < \infty
    $$
    for all $r$ sufficiently small, concluding the proof of \eqref{cond2}.

    Finally, we observe that \eqref{cond3} is an immediate consequence of the local uniform convergence of $u_r$ to $P$, together with Lemma \ref{l:cfms} and the regularity of $h$. Meanwhile, \eqref{cond4} follows easily from \eqref{cond1}--\eqref{cond3}. Indeed, for $\varphi \in W^{1,{2}}_{0}(B_{N})$, from \eqref{cond2} we deduce that
    \begin{align*}
        \int & \langle A_{x_0}(P) \nabla P, \nabla \varphi \rangle \overset{(2)}{=} \lim_{r \to 0} \int \langle A_{x_0}(P) \nabla u_{r}, \nabla \varphi \rangle\,.
    \end{align*}
    On the other hand, we also have
    \begin{align*}
        \limsup_{r \to 0} & \bigg| \int \langle A_{x_0}(P) \nabla u_{r}, \nabla \varphi \rangle - \int \langle A(u_{r}) \nabla u_{r}, \nabla \varphi \rangle \bigg| \\
        & \le \limsup_{r \to 0} \int_{( \Omega^{+}_{u_{r}} \Delta \Omega^{+}_P) \cap B_{N}} |A(u_{r}) - A(P)| |\nabla u_{r}| |\nabla \varphi| \\
        &\qquad+ \limsup_{r \to 0} \int_{( \Omega^{+}_{u_{r}} \Delta \Omega^{+}_P) \cap B_{N}} |A(P)-A_{x_0}(P)| |\nabla u_{r}| |\nabla \varphi| \\
        & \lesssim_{\Lambda_{0}} {\limsup_{r \to 0} \left( \int_{ (\Omega^{+}_{u_{r}} \Delta \Omega^{+}_{P}) \cap B_{N}} |\nabla \varphi|^{2} \right)^{1/2}}  \|\nabla u_{r}\|_{L^{2}(B_{N})} \\
        &= 0\,.
    \end{align*}
    Here, the final equality uses \eqref{cond1}, \eqref{cond2}, Cauchy-Schwarz, {and the continuity of the absolutely continuous (with respect to Lebesgue) measure $|\nabla \varphi|^{2} \, dx$.} Combining this with the observation that
    \[
    	-\diverg (A(u_r) \nabla u_r) = -(\omega_r^+ -h(0)\omega_r^-)\,,
    \]
    and the conclusion of \eqref{cond3}, we deduce \eqref{cond4}.
\end{proof}

We have the following consequence of Lemma \ref{l:twoplane-at-touching-pts}.

\begin{corollary}[Distributional solutions are viscosity solutions]\label{c:viscosity}
    Suppose that $u = u^+ - h(0) u^-$, $\omega$, $A^\pm$ satisfy Assumption \ref{a:fb-starting-pt} with $u(0)=0$; in particular, $u$ is a distributional solution of \eqref{e:weak-sol}. Then $u$ is a ($W^{2,p}$ strong or $L^p$) viscosity solution of \eqref{e:weak-sol}.
\end{corollary}

This follows by the same reasoning as that in \cite{GS}*{Lemma 4.7}, since the only task is to verify the condition on the conormal derivatives at boundary points with touching balls. The only difference is that here, the limiting two-plane solutions $P$ at such points $x_0$ satisfies \eqref{e:weak-sol-P} rather than $\diverg(A_{x_0}(P)\nabla P)=0$ (namely, $h(0)\equiv 1$).

\begin{proof}
    First of all, the validity of the PDE away from $\partial \Omega_u$ is an immediate consequence of classical ellipic regularity theory and Remark \ref{r:strong-visc-implies-Lp}. By translation, we may assume that $x_0=0$ and that the unique two-plane solution $P$ for which \eqref{e:am36} holds is of the form $P= \alpha (x\cdot \nu)^+ - \beta (x\cdot \nu)^- + o(|x|)$ without loss of generality. In light of Lemma \ref{l:twoplane-at-touching-pts}, one merely needs to verify the relationship between the coefficients $\alpha,\beta$ of the slopes for $P$. To see this, recalling that $P$ satisfies \eqref{e:weak-sol-P} in $B_1$, and letting $v_{1}(x) =  \alpha (x\cdot A^+(x_0) \nu)^{+}$ and $v_{2}(x) = \beta h(x_0)(x \cdot A^-(x_0) \nu)^{-}$ so that $A^+(x_0) \nabla P \mathbf{1}_{P> 0} - h(x_0) A^-(x_0) \nabla P \mathbf{1}_{P< 0}= \mathbf{1}_{P> 0} \nabla v_{1} + \mathbf{1}_{A_{x_0}\leq 0} \nabla v_{2}$, for any $\vphi\in W_0^{1,2}(B_r)$ with $\vphi \geq 0$ we have 
\begin{align*}
    0 &= \int_{B_{r}} (A^+(x_0) \nabla P \mathbf{1}_{P> 0} - h(x_0) A^-(x_0) \nabla P \mathbf{1}_{P< 0}) \cdot \nabla \varphi \, dx \\
    &= \int_{B_{r} \cap \Omega^+_{P}} \nabla v_{1} \cdot \nabla \varphi \, dx + \int_{B_{r} \cap \Omega^-_{P} }  \nabla v_{2} \cdot \nabla \varphi \, dx \\
    & = - \int_{B_{r} \cap \Omega^+_{P}} \varphi \Delta v_{1} \, dx - \int_{B_{r} \cap \Omega^-_{P}} \varphi \Delta v_{2} \, dx \\
    &\qquad+ \int_{\partial(B_{r} \cap \Omega^+_{P})} \varphi \partial_{\nu} v_{1} \,d \Hcal^{n-1} + \int_{\partial(B_{r} \cap \Omega^-_{P})} \varphi \partial_{\nu} v_{2} \,d \Hcal^{n-1} \\
    & = \int_{ \{P=0\} \cap B_{r}} \varphi \left( \alpha A^+(x_0) \nu - \beta h(x_0) A^-(x_0) \nu \right) \cdot \nu \,d \Hcal^{n-1} \,.
\end{align*}
Note that in the final equality we have used that $\varphi|_{\partial B_{r}} = 0$ (in the Sobolev trace sense) and $\Delta v_{1}= \Delta v_{2} = 0$. Since $\varphi \ge 0$ was arbitrary in $W^{1,2}_{0}(B_{r})$, this in turn verifies the validity of the inequality \eqref{e:viscosity-bdry-subsol}. Repeating this with $\vphi \leq 0$ instead, we verify in addition the reverse inequality \eqref{e:viscosity-bdry-supersol} and conclude.
\end{proof}

\section{Improvement of flatness}\label{s:impr-flat}
We are now in a position to exploit the techniques established in \cite{Caff1-Lip-implies-reg,Caff2-flat-implies-Lip,Caff3}, adapted to this setting. Note that in non-divergence form, in $\Omega_u^\pm$ our operator is
\[
    L^A u= -\diverg (A(u) \nabla u) = -\tr[A(u) D^2 u] -\diverg A(u) \cdot \nabla u\,,
\]
Thus, together with Corollary \ref{c:viscosity}, our free-boundary takes the same form as that in \cite{Ferrari-Salsa} in the interior with $A_1 = -A^+$, $A_2=-A^-$, $b_1 = -\diverg A^+$, $b_2 = -\diverg A^-$.

\begin{remark}[Comparison to arguments in \cite{GS,AM}]
    Note that here we are not invoking the two-step ``flat free boundaries are Lipschitz, Lipschitz free boundaries are $C^{1,s}$" mechanism of Caffarelli \cite{Caff2-flat-implies-Lip,Caff1-Lip-implies-reg} as in \cite{GS,AM,Feldman}, and instead directly show that (quantitatively) flat free boundaries are $C^{1,s}$, following the streamlined version of Caffarelli's mechanism performed in \cite{Ferrari-Salsa}. Indeed, in \cite{GS} it was necessary to go through the intermediate Lipschitz estimate on the free boundary in order to blow down and obtain the rigidity conclusion (i.e. that the free boundary is exactly flat) under a flatness at infinity assumption. Here, we instead merely require the local regularity result, and therefore the intermediate Lipschitz conclusion is not necessary for us, beyond an intermediate enlargement of cone of monotonicity result (Lemma \ref{l:cone-enlargement}) used from the latter. 
\end{remark}

\subsection{$\eps$-monotonicity}
We begin by recalling a quantitative notion of $\eps$-monotonicity, known as \emph{strict $\eps$-monotonicity}, for $u$ as in Lemma \ref{l:close-to-flat}, cf. \cite{Ferrari-Salsa}. This notion is stronger than the original $\eps$-monotonicity property introduced by Caffarelli in \cite{Caff2-flat-implies-Lip}, but we will nevertheless proceed to demonstrate that $u$ satisfies it. 

\begin{definition}[strict $\eps$-monotonicity]
Let $\eps>0$ and $U\subset \R^n$ open. We say that a function $u\in C(U)$ is \emph{strictly $\eps$-monotone with constant $\mu>0$} in a direction $\zeta\in \Sbb^{n-1}$ on $U$ if for every $\tilde\eps \geq\eps$ we have 
\[
    u(x +\tilde\eps \zeta) - u(x) \geq \mu \eps {|u(x)|} \qquad \text{for every $x, x+ \tilde\eps \zeta\in U$\,.}
\]

We subsequently say that $u$ is strictly $\eps$-monotone with constant $\mu$ in the cone $\Gamma(\theta,e) := \{\zeta \in \Sbb^{n-1}: \zeta\cdot e \geq \cos\theta \}$ if $u$ is strictly $\eps$-monotone with constant $\mu$ in direction $\zeta$ for every $\zeta\in \Gamma(\theta,e)$.
\end{definition}

\begin{lemma}\label{l:eps-mon}
     Let $\Omega^\pm$, $A^\pm$, $L_{A^\pm}$, $u^\pm$ $\omega^\pm$ be as in Assumption \ref{a:fb-starting-pt}. Let $z_0 \in \partial\Omega$. For every $\eps \in (0,1)$ and $0 < \eta < {\frac{\eps}{8C}}$ for a constant $C$ depending only on $n$, the following holds:

    There exists $\delta_{0}(n, \Lambda_{0},\eta) \in (0,\delta_n)$ such that for every $\delta \in (0,\delta_0]$, there exists 
    \[
        r_0(n,\Lambda_0,\Lip(A^\pm),[\log h]_{C^{0,s}},\eta,z_0,\delta)>0
    \]
    for which the following holds. Let $z_0 \in \partial \Omega$ and let
    \begin{equation}\label{e:rescaling-u}
        u_{z_0,r_0}(x) := \frac{u^+(z_0 +r_0 x) - h(z_0) u^-(z_0+r_0 x)}{u^+(z_0 +r_0 x_{z_0, r_0}^+)}\,,
    \end{equation}
    where $x_{z_0, r_0}^+ \in B_{r_0}(z_0)$ is a corkscrew point for $\Omega^+$ associated for $\Delta(z_0,r_0)$ (see Definition \ref{d:csc}). If $\partial\Omega$ is $\delta$-Reifenberg flat, then there exists a direction $\nu$ so that $u_{z_0,r_0}$ is strictly $\eps$-monotone with constant {$\frac{2\eta}{\eps \|u_{z_0, r_0}\|_{L^\infty(\Ccal_1)}} \simeq 2\eta/\epsilon$}
    inside $\Ccal_{1}$ in the cone of directions $\Gamma(\theta,\nu)$, for any $\theta$ with $\cos(\theta) \ge {\frac{8 \eta C}{\eps}}$.
\end{lemma}

\begin{remark}\label{r:mu}
    We will henceforth fix $\eta = {\frac{a_0 \eps}{8 C}}$ in Lemma \ref{l:eps-mon} for $a_0\in (0,1)$ is such that
    \[
        \cos(\theta_0) \geq a_0\,,
    \]
    and $\theta_0 \in (\frac{\pi}{4}, \frac{\pi}{2})$ is the initial cone angle that we are able to fix arbitrarily in Proposition \ref{p:impr-of-mon} in the succeeding subsection. We also fix an arbitrary center point $z_0 \in \partial\Omega$, and for the associated scale $r_0$ (dependent on this choice of $\eta$) given by the lemma around $z_0$, we henceforth relabel the rescaling $u_{z_0,r_0}$ by $u$, at the risk of abusing notation.

    This in turn means that we initially fix strict $\eps$-monotonicity constant $\mu=\frac{2\eta}{\eps \|u\|_{L^\infty(\Ccal_1)}} =\frac{2a_0}{8C \|u\|_{L^\infty(\Ccal_1)}}$.
    
    Note that when we then iterate Proposition \ref{p:impr-of-mon} and Proposition \ref{l:cone-enlargement} below, the strict monotonicity constant $\mu$ remains unchanged with each application of Proposition \ref{p:impr-of-mon}, while with each application of Proposition \ref{l:cone-enlargement} it gets replaced by $c\varsigma_k$ for a geometrically degenerating sequence of angle defects $\varsigma_k = \frac{\pi}{2} - \theta_k \to 0$. Notice that none of the constants in these results depend on $\mu$.
\end{remark}

\begin{proof}
    The proof of Lemma \ref{l:eps-mon} will follow by a similar deduction from Lemma \ref{l:close-to-flat} as that performed in \cite{GS}*{Proof of Lemma 4.11}, only now we will use Reifenberg flatness in place of Preiss' notion of flatness (which is in fact stronger in general), together with Lemma \ref{l:close-to-flat} for a suitable rescaling $u_{z_0,r_0}$. Fix $\eps\in (0,1)$. By the regularity of $A^\pm$ and $h$, there exists $\delta_0 = \delta_0(n, \Lambda_{0},\eta) \in (0,\delta_n)$ such that for any $\delta\in (0,\delta_0]$, there exists $r_0(n,\Lambda_0,\Lip(A^\pm), [\log h]_{C^{0,s}},\eta,\delta)>0$ such that \eqref{eqn:almost_flat} holds in $B_{1/\delta}$ for $u_{z_0,r_0}$ for this choice of $\delta$. We will henceforth relabel $u_{z_0,r_0}$ as $u$ for simplicity.
    
    Thanks to the above discussion and Lemma \ref{l:close-to-flat}, provided that in $\partial \Omega$ is in addition $\delta$-Reifenberg flat, there exists a two-plane solution $P = \alpha (x \cdot \nu)^{+} - \beta (x \cdot \nu)^{-}$ with
    \begin{equation} \label{e:almost2ps}
    	\|u-P\|_{L^{\infty}(\Ccal_{1})} \le \eta \,.
    \end{equation}
    
   Fix any such $\delta\in (0,\delta_0]$. We claim this implies $u$ is strictly $\eps$-monotone with constant $\frac{2\eta}{\eps \|u\|_{L^\infty(\Ccal_1)}}$ in $\Gamma(\theta,\nu)$ for $\theta$ such that $\cos(\theta) \ge {\frac{8 \eta C}{\eps}}$. Note that such $\theta$ exists since $\eta < \frac{\eps}{8C}$.
    Indeed, considering the rescaled corkscrew points $\tilde{x}_{0,1}^\pm := \tfrac{x_{z_0,r_0}^\pm-z_0}{r_0} \in B_1 \subset \Ccal_1$, we have
    \[
        \Big|u(\tilde{x}_{0,1}^{\pm})\Big| {\ge \min\left\{1,h(z_0) \tfrac{u^-(x_{z_0,r_0}^-)}{u^+(x_{z_0,r_0}^+)}\right\}} =: C^{-1}\,.
    \]
    Note that, thanks to the CFMS estimates of Lemma \ref{l:cfms}, indeed such a choice of constant $C$ is only dependent on $n$ when $\delta< \delta_n$. 
    Since in particular $\eta < \tfrac{1}{2C}$, we deduce from \eqref{e:almost2ps}, the fact that $\tilde{x}_{0,1}^\pm\in B_1$, and the fact that $P$ is a two plane solution with $\{P=0\} = \nu^{\perp}$ that
    $$
    |P(\pm \nu)|  \ge \Big|P\big(\tilde{x}^{\pm}_{0,1}\big)\Big| \ge  \Big|u(\tilde{x}^{\pm}_{0,1})\Big| - \Big|u\big(\tilde x^{\pm}_{0,1}\big) - P(\tilde x_{0,1}^{\pm})\Big| \ge \tfrac{1}{2 C}= : m_{0} .
    $$
    In particular, since $P$ is a two-plane solution this implies that
    \begin{equation} \label{e:nondegslope}
    	P(x+t\nu) \ge m_{0} t + P(x) \qquad \forall x \in \R^{n} \quad \forall t >0.
    \end{equation}
    Combining \eqref{e:almost2ps} with \eqref{e:nondegslope}, it follows that if $x,\, x+t\nu \in \Ccal_1$ for some $t>0$, we have
    $$
    u(x) \le P(x) + \eta \le P(x+t\nu) - m_{0}t + \eta \le u(x+t\nu) - m_{0} t + 2 \eta,
    $$
    so that
    {\begin{align*}
        u(x+t\nu) - u(x) &\geq m_0 t - 2\eta \geq 2\eta \geq \frac{2\eta}{\eps \|u\|_{L^\infty(\Ccal_1)}} \eps |u(x)|\,,
    \end{align*}}
    provided that {$t \ge \frac{4 \eta}{m_{0}} = 8\eta C$. This demonstrates that $u$ is strictly $\eps$-monotone with constant $\frac{2\eta}{\eps \|u_{z_0,r_0}\|_{L^\infty(\Ccal_1)}}$} in direction $\nu$. Because $P$ is a two-plane solution, \eqref{e:nondegslope} can be reformulated as
    $$
    P(x+te) \ge m_{0} \langle e,\nu \rangle t + P(x)\qquad \forall x \in \R^{n} \quad \forall t >0.
    $$
    An analogous computation therefore verifies strict $\eps$-monotonicity in $\Ccal_1$ with constant 
    \begin{equation}\label{eq}
        \frac{2\eta}{\eps \|u\|_{L^\infty(\Ccal_1)}} \in \Big(0, \frac{1}{4C \|u\|_{L^\infty(\Ccal_1)}}\Big) \qquad \text{for $\eps\geq \frac{8 \eta C}{\cos(\theta)}$}\,,
    \end{equation}
    in $\Gamma(\theta,\nu)$, as desired.
\end{proof}

\subsection{Flat free boundaries are $C^{1,\tilde{s}}$}
With strict $\eps$-monotonicity at hand, we are now in a position to start the improvement of flatness procedure that yields $C^{1,\tilde{s}}$ regularity of the free boundary for \emph{some} exponent $\tilde{s}$, possibly smaller than the desired one $s$. The main result of this section is the following.

\begin{theorem}\label{t:C1alpha}
    Suppose that $u^{\pm}$, $\omega^{\pm}$, and $A^\pm$ satisfy Assumption \ref{a:fb-starting-pt}, and let $z_0 \in \partial \Omega$. Then there exists $\delta_1(n,\Lambda_0,\Lip(A^\pm), [\log h]_{C^{0,s}}) \in (0,\delta_0]$ such that for every $\delta\in (0,\delta_1]$, there exists
    \[
        r_1(n, \Lambda_0, \Lip(A^\pm), [\log h]_{C^{0,s}}, z_0,\delta) > 0
    \]
    such that the following holds for $u_{z_0,r_1}$ as defined in \eqref{e:rescaling-u}.
    
    If $\partial \Omega$ is $\delta$-Reifenberg flat, then $\{u_{z_0,r_1}=0\}\cap \Ccal_{1/16}$ is a $C^{1,\tilde{s}}$ graph over some $(n-1)$-dimensional plane $\pi_0:=\nu^\perp$, with $\tilde{s}=\tilde{s}(n,\Lambda_0,C_2,R_2,\Lip(A^\pm),[\log h]_{C^{0,s}}, z_0,\delta )>0$.
\end{theorem}

The proof of Theorem \ref{t:C1alpha} follows by analogous reasoning to that in \cite{Ferrari-Salsa}*{Section 4}. However, the function $G$ characterizing the transmission condition that we are considering herein (namely, $h$) has spatial dependency which is merely H\"{o}lder. In \cite{Ferrari-Salsa} the authors work with a function $G$ that is independent of the spatial variable, and remark that the very same arguments remain valid if its spatial dependency is Lipschitz. The key observation herein is that H\"{o}lder regularity in space for the transmission condition is in fact sufficient for the arguments to remain valid, up to redefining the choices of parameters accordingly. For this reason, we repeat the key steps of the strategy here for clarity, and emphasize where the H\"{o}lder regularity of $\log h$ is used.

The conclusion of Theorem \ref{t:C1alpha} follows from two key intermediate results. The first is the following ``improvement of strict monotonicity":

\begin{proposition}\label{p:impr-of-mon}
    Suppose that $u = u^+ - h(0) u^-$, $\omega$, $A^\pm$ satisfy Assumption \ref{a:fb-starting-pt} with $u(0)=0$, let $\tfrac{\pi}{4} < \theta_0 \leq \theta < \tfrac{\pi}{2}$, let $\nu\in \Sbb^{n-1}$ and let $\mu > 0$. There exist constants
    \begin{align*}
        R&= R(n) \gg 1\,, \\
        \eps_1&=\eps_1(n,\Lambda_0,\theta_0,\Lip(A^\pm),[\log h]_{C^{0,s}},{C_2,R_2})>0\,, \\
        \lambda_0 &=\lambda_0(n,\Lambda_0,\theta_0,\Lip(A^\pm),[\log h]_{C^{0,s}},{C_2,R_2})\in (0,1)\,, \\
        c_2&=c_2(n,\Lambda_0,\theta_0,\Lip(A^\pm),[\log h]_{C^{0,s}},{C_2,R_2})>0\,,
    \end{align*}
    such that for any $\eps\in (0,\eps_1]$ {and $\lambda\in [\lambda_0,1)$}, if $u$ is strictly $\eps$-monotone with constant $\mu$ in the cone $\Gamma(\theta,\nu)$ {outside of a $R\eps$-neighborhood of $\partial\Omega_u$ in $\Ccal_{1}$}, then $u$ is $\lambda\eps$-monotone in the cone $\Gamma(\theta- c_2\eps^{1/4},\nu)$ in $\Ccal_{1-\eps^{1/8}}$, and 
    strictly $\lambda\eps$-monotone with constant $\mu$ in the cone $\Gamma(\theta- c_2\eps^{1/4},\nu)$ outside of a $\lambda R\eps$-neighborhood of $\partial\Omega_u$ in $\Ccal_{1-\eps^{1/8}}$.
\end{proposition}

The next is the following ``enlargement of cone of monotonicity" result:

\begin{proposition}[\cite{Cerutti-Ferrari-Salsa}*{Lemma 9}, \cite{Ferrari-Salsa}*{Lemma 3.8, Corollary 3.9}]\label{l:cone-enlargement}
    Suppose that $u = u^+ - h(0) u^-$, $\omega$, $A^\pm$, $\theta$, $\nu$, $\mu$, $R$ are as in Proposition \ref{p:impr-of-mon}. In particular, suppose that $u$ is strictly $\eps$-monotone with constant $\mu$ in the cone $\Gamma(\theta,\nu)$ {outside of a $R\eps$-neighborhood of $\partial\Omega_u$ in $\Ccal_{1}$}. Let $\varsigma := \frac{\pi}{2} - \theta$. There exist
    \begin{align*}
        &\bar\eps(n,\Lambda_0,C_2,R_2, \Lip(A^\pm),[\log h]_{C^{0,s}}) > 0\,, \\
        &\bar\rho(n,\Lambda_0,C_2,R_2,\Lip(A^\pm),[\log h]_{C^{0,s}})\in (0,1)\,,
    \end{align*}
    such that for $\eps\in (0,\bar\eps]$ and $\rho\in [\bar\rho,1)$, $u$ is $\eps$-monotone in $\Ccal_{1/8}$ and strictly $\eps$-monotone in a cone of directions $\Gamma(\theta_1,\nu_1)$ outside of an $R\eps$ neighborhood of $\partial\Omega_u$ in $\Ccal_{1/8}$ with constant $c\varsigma$ for some $c=c(\theta_0,R,\lambda_0)>0$, where
    \[
        \varsigma_1 := \frac{\pi}{2} - \theta_1 \leq \rho \varsigma\,, \qquad |\nu_1 - \nu| \leq R \varsigma\,.
    \]
\end{proposition}

The proof of Theorem \ref{t:C1alpha} will follow from a careful iteration procedure involving a careful iterative application of the above propositions in a coupled way. Notice that the improvement of (strict) $\eps$-monotonicity in Proposition \ref{p:impr-of-mon} comes at a cost of shrinking the cone of directions slightly. An initial application of Proposition \ref{l:cone-enlargement} will counteract this subsequent shrinking of the cone, with the help of an additional gain coming the fact that Proposition \ref{p:impr-of-mon} will then be applied in the smaller cylinder $\Ccal_{1/8}$. We will then iterate this in strings of a suitable length and deduce a power law decay of flatness as the scales decrease. Note that in Proposition \ref{p:impr-of-mon} the constant of strict $\eps$-monotonicity may remain the same in the improvement to strict $\lambda\eps$-monotonicity, while in Proposition \ref{l:cone-enlargement} this constant becomes more degenerate, decreasing to $c\varsigma$ in each application of cone enlargement step. This in turn yields a degenerating constant of strict monotonicity in the iteration procedure described above, but we will see that none of the other parameters that are fixed in the proof of Theorem \ref{t:C1alpha} will depend on this degenerating constant.

The remainder of this section is dedicated to the proof of Proposition \ref{p:impr-of-mon} and Proposition \ref{l:cone-enlargement}, from which we will then deduce the validity of Theorem \ref{t:C1alpha}. The strategy is as in \cite{Ferrari-Salsa}*{Proof of Lemma 4.2} and \cite{Ferrari-Salsa}*{Proof of Lemma 3.8 \& Corollary 3.9} respectively, using the relevant preliminary results therein. We will verify herein that the results therein valid, stated with Lipschitz regularity of the transmission condition in both space and the normal variable, remain valid in our setting, where we have mere H\"{o}lder spatial regularity in space (but retain higher regularity in the normal). We will proceed to first introduce all of the relevant intermediate results required for the proofs of these key propositions, and then explain how they fit together to prove the propositions. We begin with those results that will be useful for the proofs of both propositions.

The first required preliminary result is the following, which holds in great generality and can be found in \cite{Caff2-flat-implies-Lip}*{Lemma 2}, and thus we omit the proof herein.

\begin{lemma}\label{l:v-full-mon}
    Let $g \in C^2(\Ccal_1;(0,\rho_0])$ with $\rho_0 < \frac{1}{2}$ and suppose that $u\in C(\Ccal_1)$ is $\eps$-monotone in a cone $\Gamma(\theta,\nu)$. For $s \leq \frac{1}{2} - \|g\|_{L^\infty}$, consider the function $v$ on $B_s$ given by
    \begin{equation}\label{e:barrier}
        v(x) := \sup_{B(x,g(x))} u\,.
    \end{equation}
    Assume in addition that $\tilde\theta$ satisfies
    \[
        \sin\tilde\theta \leq \frac{1}{1+|\nabla g(x)|} \left(\sin \theta - \frac{\eps}{2g(x)}\cos^2\theta - |\nabla g(x)| \right)\qquad \text{for every $x\in \Ccal_1$}\,.
    \]
    Then $v$ is monotone in the cone $\Gamma(\tilde\theta,\nu)$.
\end{lemma}

We next state a collection of interior results, all of which will be used sufficiently far from the free boundary. The first of these is the following, which says that our strictly $\eps$-monotone solution $u$ is fully monotone \emph{outside of} a neighborhood of size comparable to $\eps$ around the free boundary, provided that the coefficients of the PDE are sufficiently close to constant.
\begin{lemma}[\cite{Ferrari-Salsa}*{Lemma 2.3}]\label{l:full-mon-away-from-fb}
    Let $\Lambda_0$, $p \geq 5$ and $\mu>0$. There exist constants $R(n) >0$, and $C_0(n,\Lambda_0)>0$, $c_1(n,\Lambda_0)>0$, $c_2(n,\Lambda_0)>0$,  $\eps_0(n,\Lambda_0) > 0$ such that for $\eps\in (0,\eps_0]$, the following holds. Let $A_0$ be a symmetric, $\Lambda_0$-uniformly elliptic, Lipschitz matrix-valued function in $B_{4R\eps}$. Suppose that $u\in C(B_{4R \eps})$ is a positive viscosity solution of $-\diverg(A_0 \nabla u) = 0$ such that
    \begin{itemize}
        \item[(i)] $u$ is $\eps$-strictly monotone with constant $\mu$ in $B_{2R\eps}$ in direction $\zeta \in \Sbb^{n-1}$;
        \item[(ii)] $\|A_0 - A_0(0)\|_{L^\infty(B_{4R\eps})} \leq C_0 \eps^{p+1}$\,, $\Lip(A_0)|_{B_{4R\eps}} \leq C_0 \eps^p$;
        \item[(iii)] $\eps^{(p+1)/3} \leq  c_1 \mu$.
    \end{itemize}
    Then
    \begin{equation}
        D_\zeta u(0) \geq c_2 \mu \frac{u(\eps \zeta) - u(0)}{\eps}\,.
    \end{equation}
\end{lemma}

\begin{remark}\label{r:unif-small-coeffs-base-scale}
We make the following important observations.
    \begin{itemize}
        \item[(i)] For an initial fixed choice of $\eps$, the validity of Lemma \ref{l:full-mon-away-from-fb} can be ensured to hold for the recentering $u_{x,1} := u(\cdot - x)$ uniformly over all $x$ lying outside of a $4R\eps$-neighborhood of $\partial\Omega_u$ in $\Ccal_{1-4R\eps}$, after an initial rescaling of the form $x\mapsto x/s_0$ and asking that for $M:= \Lip (A_0)$ we have
        \[
            M s_0 \leq C_0\eps^{p+1}\,.
        \]
        We will then carefully iterate in order to retain this behavior for the coefficients of our free boundary problem as we improve the $\eps$ parameter in the strict monotonicity via Proposition \ref{p:impr-of-mon}.
        \item[(ii)] Note that the constants do not depend on the parameter $p$. This will be important later, when we conclude the proof of Theorem \ref{t:C1alpha} by iteratively applying Proposition \ref{p:impr-of-mon} and Proposition \ref{l:cone-enlargement}, which will involve carefully choosing parameters, including $p$. More precisely, we will need to ensure that the iteration scheme can be continued indefinitely, in spite of a degenerating constant of strict monotonicity $\mu$; the latter occurs from each application of Proposition \ref{l:cone-enlargement}. This will be compensated by a geometrically improving $\eps$ parameter, and this precise trade-off will be crucial.
    \end{itemize}
\end{remark}

The next interior result that we require is the following gradient estimate.

\begin{lemma}[\cite{Ferrari-Salsa}*{Lemma 2.5}]\label{e:bdrygradient}
    Let $\Lambda_0>0$ and $\nu \in \Sbb^{n-1}$. Let $A^\pm$ be $\Lambda_0$-uniformly elliptic, Lipschitz matrix-valued functions. Suppose that $u$ is strictly $\eps$-monotone (with constant $\mu$) along the cone of directions $\Gamma(\nu,\theta)$ and solves $L_{A^\pm} u = 0$ in $\Omega^\pm_u$ in $\Ccal_1$. Then, up to decreasing the choice of $\eps_0(p,n,\Lambda_0)$ in Lemma \ref{l:full-mon-away-from-fb} (not relabeled), there exist constants $R$ and $C(\theta)$ such that for $\eps \in (0,\eps_0]$ and $x\in \Ccal_{1/2}$ with $\dist(x,\partial\Omega_u) > CR\eps$ we have
    \[
        \frac{u(x)}{\dist(x,\partial\Omega_u)} \simeq_{n,\Lambda_0} |\nabla u(x)|\,.
    \]
\end{lemma}

We also require the following key lemma, which in particular yields an enlarged, possibly slightly tilted, cone of monotonicity, around points {sufficiently far from} the free boundary. This will be important for subsequently propagating this enlargement to the free boundary, ultimately yielding the conclusion of Proposition \ref{l:cone-enlargement}. Before stating the lemma, we recall some useful notation from \cite{Cerutti-Ferrari-Salsa,Ferrari-Salsa}. For a given cone of directions $\Gamma(\nu,\theta)$ and a fixed vector $e\in \Gamma(\nu,\theta)$, we consider the angle $\alpha_e$ between the planes $\mathrm{span}\{\nu, \nabla u(\nu)\}$ and $\mathrm{span}\{\nu, e\}$. We then let $\Gamma'(\nu,\theta)$ denote the smaller cone of directions
\begin{equation}\label{e:reduced-cone}
    \Gamma'(\nu,\theta) := \big\{ e \in \Gamma(\nu,\theta) : \alpha_e \in [0,\tfrac{99}{100} \pi) \big\}\,.
\end{equation}
Notice that by construction, $\langle \frac{\nabla u(\nu)}{|\nabla u(\nu)|}, e\rangle \gtrsim \varsigma := \frac{\pi}{2} - \theta$.

\begin{lemma}[\cite{Ferrari-Salsa}*{Lemma 3.2, Corollary 3.3}, \cite{Cerutti-Ferrari-Salsa}*{Lemma 5}]\label{l:enlargement-interior}
    Let $\Lambda_0>0$, $\nu \in \Sbb^{n-1}$, and $\frac{\pi}{4}< \theta_0 \leq \theta < \frac{\pi}{2}$. Let $A_0$ be a symmetric, $\Lambda_0$-uniformly elliptic, Lipschitz matrix-valued function. Suppose that $u$ is a positive viscosity solution of $L_0 u:=-\diverg(A_0 \nabla u) = 0$ in $\Ccal_1$, and is strictly $\eps$-monotone with constant $\mu$ along the cone of directions $\Gamma(\nu,\theta)$. There exist $d_0 =d_0(n,\Lambda_0)$, $\hat{c}= \hat{c}(n)>0$ and $\tilde\eps_0= \tilde\eps_0(n,\Lambda_0) \in (0,\eps_0]$ for $\eps_0$ as in Lemma \ref{l:full-mon-away-from-fb}, such that the following holds for any $\eps\in (0,\tilde\eps_0]$, as long as the condition (iii) of Lemma \ref{l:full-mon-away-from-fb} is satisfied (up to relabeling $c_1$). If
    \begin{equation}\label{e:osc-bounds-for-cone-enlargement}
        \|A_0 - A_0(0)\|_{L^\infty(\Ccal_1)} \leq C_0 \eps^{p+1}\,, \qquad \Lip(A_0)|_{\Ccal_1} \leq C_0 \eps^p\,,
    \end{equation}
    for $C_0$ and $p$ as in Lemma \ref{l:full-mon-away-from-fb}, then for every $\tilde\nu \in \Gamma'(\nu, \frac{\theta}{2})$ and every $x\in B_{1/16}(\frac{\nu}{4})$, we have
    \[
        \sup \{u (y - \eps \tilde\nu) : y \in B_{(1+d_0 \varsigma) \eps \sin \frac{\theta}{2}}(x) \} \leq u (x) - \hat{c} \eps \varsigma {u(\nu)} \,.
    \]
    In particular, there exists $\rho_0=\rho_0(n,\Lambda_0, \Lip(A_0)) \in (0,1)$ and $\tilde\nu\in \Sbb^{n-1}$ such that $u$ is monotone increasing in every direction $e$ in a cone of directions $\Gamma(\tilde\nu,\tilde\theta)$ with
    \[
        \frac{\pi}{2} - \tilde\theta =: \tilde\varsigma \leq \rho_0 \varsigma\,, \qquad |\tilde\nu - \nu| \leq C \varsigma\,.
    \]
\end{lemma}
Note that by requiring the condition (iii) of Lemma \ref{l:full-mon-away-from-fb} to be satisfied, together with the oscillation bounds \eqref{e:osc-bounds-for-cone-enlargement} on the coefficients, we are replacing the smallness condition on the threshold $\bar{r}_0$ for the scale $r$ in \cite{Cerutti-Ferrari-Salsa}*{Lemma 5}. 

Our final interior result is the following, which is not applied a quantitative distance from the free boundary, but rather on either side of the free boundary. It will later enable us to construct a subsolution of $-\diverg(A_\pm \nabla u) = 0$ away from the free boundary.

\begin{lemma}[\cite{Ferrari-Salsa}*{Lemma 3.6}]\label{l:Lp-subsol}
    Let $\Lambda_0>0$, let $A_0$ be a symmetric, $\Lambda_0$-uniformly elliptic, Lipschitz matrix-valued function, and let $u$ be a positive viscosity solution of $L_0 u:=-\diverg(A_0 \nabla u) = 0$ in an open set $\Omega$. Suppose that $g$ is a positive $C^2$ function on $\Omega$ and that
    \[
        v(x) := \sup_{B(x,g(x))} u
    \]
    is well-defined in $\Omega$. Let $\omega_0 = \Lip(A_0) \frac{\|g\|_{L^\infty}}{\Lambda_0}$. There exist $\mu_0(n,\Lambda_0, \|g\|_{L^\infty})>0$ and $C_1(n,\Lambda_0)>0$ such that if $|\nabla g| \leq \mu_0$ and
    \[
        \Mcal^-(D^2 g, \Lambda_0^{-1},\Lambda_0) - \frac{C_1}{g}\big(|\nabla g|^2 + \omega_0^2 \big) - C_1\Lip(A_0) \geq 0\,,
    \]
    then $v$ is an $L^p$ viscosity subsolution of $L_0 v=0$ in $\Omega_v^+ := \{v>0\}\cap \Omega$. Here, 
    \[
        \Mcal^-(D^2 g, \Lambda_0^{-1},\Lambda_0) := \inf\{\tr(A D^2 g): \ \text{$A$ is $\Lambda_0$-uniformly elliptic}\}
    \]
    is the Pucci minimal operator.
\end{lemma}

We refer the reader to \cite{Ferrari-Salsa} for the proofs of Lemmas \ref{l:full-mon-away-from-fb}- \ref{l:enlargement-interior} (see also \cite{Cerutti-Ferrari-Salsa}*{Section 3} for Lemma \ref{l:enlargement-interior} specifically). Note that therein, they are stated in the more general case of linear operators with an $L^\infty$-small first order drift term, and do not require any information about the transmission condition at the boundary, since they are all concerning the behavior of $u$ away from the free boundary, on one of the sides $\Omega^\pm$ and for one of the operators $L_{A^\pm}$. Thus, they all apply verbatim in our setting.

Let us now introduce some setup that will be important for the proof of Proposition \ref{p:impr-of-mon} in particular. Suppose that $\Lambda_0$, $u = u^+ - h(0) u^-$, $\omega$, $A^\pm$, $L^A$, $C_2$, $R_2$ are as in Assumption \ref{a:fb-starting-pt} with $u(0)=0$, let $\eps\in (0,\eps_0]$ and $R$, $\eps_0$ as in Lemma \ref{l:full-mon-away-from-fb}. Suppose that $u$ is strictly $\eps$-monotone with constant $\mu$ in a cone of directions $\Gamma(\theta,\nu)$ in $\Ccal_1$, with $\varsigma := \frac{\pi}{2}-\theta \in (0,\varsigma_0)$ for $\varsigma_0$ to be determined. Let $\pi_0 := \nu^\perp$; without loss of generality, we may assume that $\nu = e_n$ so that $\pi_0 = \{x_n=0\}$. Let $M:= \max\{\Lip(A^+), \Lip(A^-)\}$, and suppose that the hypothesis Lemma \ref{l:full-mon-away-from-fb}(ii) is satisfied by $A_0 = A^\pm$ and $M$ with this choice of $\eps$. Note that for a fixed choice of $\eps$, this may be ensured by an initial rescaling (which depends on $\eps$). Let
    \[
        N_{R\eps}(\partial \Omega_{u}) := \{\dist(\cdot, \partial \Omega_{u}) < R\eps\} \cap \Ccal_1\,.
    \]
    Let $G$ be the graph $\{(x',g(x')): x' \in B'_{1}\}$ of a Lipschitz function $g$ with $g(0)=0$ and Lipschitz constant $\Lip(g) \leq \tan\left(\frac{\pi}{2} - \theta_0\right)$, and suppose that
    \[
        \partial\Omega_u \subset N_\eps(G)\,.
    \]
    Let $\tilde\nu\in \Gamma'(e_n,\theta/2) \cap \Sbb^{n-1}$. Suppose in addition that $B_{1/16}(\tfrac{e_n}{4}) \subset \Ccal_1 \setminus N_{R\eps}(\partial \Omega_u)$. Moreover, the strict monotonicity in particular guarantees that
    \begin{equation}\label{e:cylinder-bdry-comparison}
       \sup_{B_{\eps \sin(\theta/2)}(x)} u(\cdot- \eps \tilde\nu) \leq u(x) \qquad \text{in $\Ccal_{1-2\eps}$\,.}
    \end{equation}
    Indeed, note that the radius $\eps \sin(\theta/2)$ is the largest one possible centered around $x-\eps \tilde\nu$ to fit such a ball inside a ``backward cone" of angle $\theta$ for analyzing $\eps$-monotonicity at the point $x$.
    
    Let $\Omega_{u,R\eps}$ be a smooth domain with the following properties:
    \begin{itemize}
        \item[(i)] $N_{R\eps/2}(\partial \Omega_{u}) \subset \Omega_{u,R\eps} \subset N_{R\eps}(\partial \Omega_{u})$;
        \item[(ii)] Letting $\Gamma_{u,\eps}^+ := \partial\Omega_{u,R\eps}\cap \Ccal_1 \cap \{u > 0\}$ and $\Gamma_{u,\eps}^- := \partial\Omega_{u,R\eps}\cap \Ccal_1 \cap \{u < 0\}$, the distance functions $d_{u,\eps}^\pm(x):= \dist(x,\Gamma_{u,\eps}^\pm) \in C^\infty(\bar\Omega_{u, R\eps})$ satisfy 
    \[
        d_{u,\eps}^\pm \leq \bar{C}\eps\,, \qquad |\nabla d_{u,\eps}^\pm| = 1\,, \qquad \|D^2 d_{u,\eps}^\pm\|_{L^\infty} \leq \bar{C}\frac{\varsigma}{\eps}\,,
    \]
    for a suitable constant $\bar{C}(n,R, C_2,R_2)>0$.
    \end{itemize}

We will now state two versions of a result providing a one-parameter family of functions that will subsequently be used to perturb a solution to our free boundary problem on one side of the free boundary, while maintaining the property of being a subsolution to the problem. These perturbations will act as comparison functions for $u$. The only first version is the following, and will be used to give a comparison family for $u$ on the $R\eps$-scale neighborhood of the free boundary $\Omega_{u,R\eps}$ introduced above; this is required for the proof of the improvement of monotonicity in Proposition \ref{p:impr-of-mon}.

\begin{lemma}[\cite{Ferrari-Salsa}*{Lemma 4.1}]\label{l:1-param-for-barrier}
    Fix $\kappa_0\in(0,1)$. Let $\Lambda_0$, $\eps\in (0,\eps_0]$, $R$, $\Omega_{u,R\eps}$, $u$, $\mu$, $C_2$, $R_2$, $L^A$, $A^\pm$, $M$ and $\bar{C}$ be as above. Let $C_1$ and $\omega_0$ be as in Lemma \ref{l:Lp-subsol}. There exist positive constants
    \begin{itemize}
        \item $\varsigma_0>0$, $c_0>0$, $b > 1$ depending on $n,\Lambda_0, C_2,R_2,\bar{C}$;
        \item $m_0$, $\omega_0$ depending on $n,\Lambda_0,C_2,R_2,\bar{C}, C_1,c_0$;
        \item $\eps_0$ depending on $n,\Lambda_0,C_2,R_2,\bar{C}, C_1,c_0, \kappa_0,m_0, \omega_0$\,,
    \end{itemize}
    such that for any $\gamma \in (0,1-\kappa_0)$ and $\omega\in (0,\omega_0]$, the following holds. There exists a family $\{\vphi_t\}_{t\in [0,1]} \subset C^2(\bar\Omega_{u_0,R\eps})$ satisfying
    \begin{itemize}
        \item[(i)] $0< 1- 2\omega < \vphi_t \leq 1+ m_0 t$;
        \item[(ii)] $\vphi_t \tr[A^\pm D^2 \vphi_t] \geq C_1 (|\nabla \vphi_t|^2 + \omega^2 + \vphi_t M)$;
        \item[(iii)] $\vphi_t \leq 1$ in $\bar\Omega_{u,R\eps}\cap \{(x', x_n)\in \Ccal_1 : 1-\tfrac{\eps^{\kappa_0}}{2} < |x'| < 1\}$; 
        \item[(iv)] $\vphi_t \geq 1 - \omega + m_0 t (1-b\eps^\gamma)$ in $\bar\Omega_{u,R\eps}\cap \{(x', x_n)\in \Ccal_1: |x'| < 1-\eps^{\kappa_0}\}$;
        \item[(v)] $\|\nabla\vphi_t\|_{L^\infty} \leq c_0 \eps^{-{\kappa_0}}$.
    \end{itemize}
\end{lemma}

The second version is the following, which is instead stated in an annular domain with an off-centered hole, and will be key for the proof of the cone of monotonicity enlargement in Proposition \ref{l:cone-enlargement}. We will want to insert the enlarged ball behavior from Lemma \ref{l:enlargement-interior} into the latter hole, and then use the one-parameter family to propagate this enlargement to points near the free boundary. In this case, we \emph{do not} want the domain to be a thin $R\eps$-scale neighborhood around the free boundary, since each application of Lemma \ref{l:enlargement-interior} yields a tilted cone of monotonicity, so there is not necessarily any hope to choose the same cone near the ``sides" of the neighborhood $\Omega_{u, R\eps}$, namely those points close to $\partial\Ccal_1$. The best that one can hope for is to obtain the enlargement in a cylinder around $0 \in \partial\Omega_u$ that is ``influenced" by the fixed interior reference point $\frac{\nu}{4}$; this is why the final conclusion of Proposition \ref{l:cone-enlargement} is in $\Ccal_{1/8}$.

\begin{lemma}[\cite{Cerutti-Ferrari-Salsa}*{Lemma 7}]\label{l:1-param-family-for-cone-enl}
    One can choose the parameters in Lemma \ref{l:1-param-for-barrier} such that in addition, there exists another family $\{\tilde\vphi_t\}_{t\in [0,1]} \subset C^2(\bar\Ccal_{1} \setminus B_{1/16}(\frac{\nu}{4}))$ with the following properties:
    \begin{itemize}
        \item[(i)] $0< 1- 2\omega < \tilde\vphi_t \leq 1+ m_0 t$;
        \item[(ii)] $\tilde\vphi_t \tr[A^\pm D^2 \tilde\vphi_t] \geq C_1 (|\nabla \tilde\vphi_t|^2 + \omega^2 + \tilde\vphi_t M)$;
        \item[(iii)] $\tilde\vphi_t \leq 1$ in $\bar\Ccal_1 \setminus \Ccal_{7/8}$; 
        \item[(iv)] $\tilde\vphi_t \geq 1 - \omega + \frac{m_0 t}{b}$ in $\bar\Ccal_{1/8}$;
        \item[(v)] $\|\nabla\tilde\vphi_t\|_{L^\infty} \leq c_0 (\omega + m_0 t)$.
    \end{itemize}
\end{lemma}

Note that in Lemma \ref{l:1-param-family-for-cone-enl} and Lemma \ref{l:1-param-for-barrier}, the same families $\{\vphi_t\}$, $\{\tilde\vphi_t\}$ can be used independently of the choice of matrices $A^\pm$; the families depend only on the matrices through $\Lambda_0$ and $\Lip(A^\pm)$. {The original versions of Lemma \ref{l:1-param-for-barrier} and Lemma \ref{l:1-param-family-for-cone-enl}, where the operator is the Laplacian on either side, go back to \cite{Caff2-flat-implies-Lip}*{Lemma 3} and \cite{Caff1-Lip-implies-reg}*{Lemma 13} respectively. Observe that these one-parameter families are in particular only depending on our PDE via the Pucci minimal operators $\Mcal^-(D^2 \cdot, \Lambda_0^{-1},\Lambda_0)$, and not on the transmission condition.}

We now use the family of Lemma \ref{l:1-param-for-barrier} for a suitable choice of parameters in order to construct a corresponding family of subsolutions, {following \cite{Caff2-flat-implies-Lip}*{Lemma 4}.}

For the families $\{\vphi_t\}$ and $\{\tilde\vphi_t\}$ as in Lemmas \ref{l:1-param-for-barrier} and \ref{l:1-param-family-for-cone-enl} with parameters to be chosen later, and $\sigma \in (\frac{\eps}{2},\eps)$, consider the corresponding families of \emph{sup-convolutions}
    \begin{equation}\label{e:subsol}
        v_{\sigma\vphi_t}(x) := \sup_{B_{\sigma\vphi_t(x)}(x)} u\,, \qquad \text{and} \qquad v_{\sigma\tilde\vphi_t}(x) := \sup_{B_{\sigma\tilde \vphi_t(x)}(x)} u\,.
    \end{equation}
By construction, $v_{\sigma\vphi_t}$ and $v_{\sigma\tilde\vphi_t}$ are well-defined in $\Ccal_{1-4\eps}$. In addition, thanks to Lemma \ref{l:1-param-for-barrier}(ii), choosing $C_1$ to be as in Lemma \ref{l:Lp-subsol} and $c_0 = \mu_0 \eps^{\kappa_0}$ for $\mu_0$ as in Lemma \ref{l:Lp-subsol}, the latter lemma guarantees that $v_{\sigma\vphi_t}$ and $v_{\sigma\tilde\vphi_t}$ are $L^p$ viscosity subsolutions of $L_{A^\oldepsilon}  v_{\sigma\vphi_t}=0$ in $\Omega^\oldepsilon(v_{\sigma\vphi_t})\cap \Ccal_{1-4\eps}$ and $\Omega^\oldepsilon(\tilde v_{\sigma\vphi_t})
    \cap (\Ccal_{1-4\eps}\setminus
    \overline{B}_{1/16}(\oldepsilon\tfrac{e_n}{4}))$ respectively.
    
We will now proceed to construct viscosity subsolutions of \eqref{e:weak-sol} via a suitable correction. Fix all parameters as above; note that Lemma \ref{l:full-mon-away-from-fb} guarantees that $u$ is fully monotone outside of $N_{R\eps/2}$. Let $w_{\sigma,t,\oldepsilon}$ solve
\begin{equation}\label{e:pert-PDE}
    \begin{cases}
        L_{A^\oldepsilon} w_{\sigma,t,\oldepsilon} = 0 & \text{in $\Ccal_{1-4\eps}\cap\Omega_{u,R\eps}\cap \Omega^\oldepsilon(v_{\sigma\vphi_t})$}; \\
        w_{\sigma,t,\oldepsilon} = u & \text{on $\Gamma_{v_{\sigma\vphi_t},\eps}^\oldepsilon := \partial\Omega_{u,R\eps}\cap \Omega^\oldepsilon(v_{\sigma\vphi_t})$}; \\
        w_{\sigma,t,\oldepsilon} = 0 & \text{on $\partial\Omega_{u,R\eps}\setminus\Omega^\oldepsilon(v_{\sigma\vphi_t})$}\,,
    \end{cases}
\end{equation}
extended by zero. Note that $w_{\sigma,t,+}$ is a positive perturbation, while $w_{\sigma,t,-}$ is a negative one. Similarly, let $\tilde w_{\sigma,t,\oldepsilon}$ solve
\begin{equation}\label{e:pert-PDE-2}
    \begin{cases}
        L_{A^\oldepsilon} \tilde w_{\sigma,t,\oldepsilon} = 0 & \text{in $(\Ccal_{1-4\eps}\setminus
    \overline{B}_{1/16}(\oldepsilon\tfrac{e_n}{4}))
    \cap\Omega^\oldepsilon(\tilde v_{\sigma\tilde\vphi_t})$}; \\
        \tilde w_{\sigma,t,\oldepsilon} = u(\oldepsilon\tfrac{e_n}{4}) & \text{on $\partial B_{1/16}(\oldepsilon\tfrac{e_n}{4})$}; \\
        \tilde w_{\sigma,t,\oldepsilon} = 0 & \text{on the remainder of $\partial[(\Ccal_{1-4\eps}\setminus
    \overline{B}_{1/16}(\oldepsilon\tfrac{e_n}{4}))
    \cap\Omega^\oldepsilon(\tilde v_{\sigma\tilde\vphi_t})]$}\,,
    \end{cases}
\end{equation}
extended by zero. Observe that the reason we may choose the boundary data $u(\oldepsilon\tfrac{e_n}{4})$ on $\partial B_{1/16}(\oldepsilon\tfrac{e_n}{4})$ is due to Lemma \ref{l:enlargement-interior}. Moreover, note that $w_{\sigma,t,+}$, $\tilde w_{\sigma,t,+}$ are positive perturbations, while $w_{\sigma,t,-}$, $\tilde w_{\sigma,t,-}$ are negative ones.

We may now consider
\begin{align*}
    V_{\sigma,t,+} &= v_{\sigma \vphi_t} + B_+\eps^\gamma w_{\sigma,t,+}\,,\qquad V_{\sigma,t,-} = v_{\sigma \vphi_t} - B_-\eps^\gamma w_{\sigma,t,-} \\
    \tilde V_{\sigma,t,+} &= v_{\sigma \tilde\vphi_t} +\tilde B_+\eps \tilde w_{\sigma,t,+}\,,\qquad \tilde V_{\sigma,t,-} = v_{\sigma \tilde\vphi_t} - \tilde B_-\eps \tilde w_{\sigma,t,-}
\end{align*}
for $\gamma\in (0,1-{\kappa_0}]$ as in Lemma \ref{l:1-param-for-barrier}, and suitably small choices of $B_\pm, \tilde B_\pm >0$, both {to be determined} below in the proofs of Proposition \ref{p:impr-of-mon} and \ref{l:cone-enlargement} respectively. We point out that $B_\pm$ will depend on $\theta$, $R$ and the choice of $\lambda_0$ in Proposition \ref{p:impr-of-mon}, while $\tilde B_\pm$ will depend only on $\theta$.

\begin{lemma}\label{l:subsol-family}
    There exists $\tilde\eps_0 \in (0,\eps_0]$, depending on the same quantities as $\eps_0$ and in addition on $[h]_{C^{0,s}}$ and $s$, such that the functions $V_{\sigma,t,+}$, $\tilde V_{\sigma,t,+}$ (resp. $V_{\sigma,t,-}$, $\tilde V_{\sigma,t,-}$) as defined above are viscosity subsolutions (resp. supersolutions) of \eqref{e:weak-sol} in their respective domains.
\end{lemma}

\begin{remark}\label{r:shift}
    Note that the conclusions of Lemma \ref{l:subsol-family} remain valid if $u$ is replaced by $u(\cdot - \lambda\eps\nu)$ for any $\lambda \in (0,1]$. 
\end{remark}

\begin{proof}
    We prove this for $V_{\sigma,t,\oldepsilon}$; the proof for $\tilde V_{\sigma,t,\oldepsilon}$ is entirely analogous, using its respective estimates within its respective domain. By construction, $V_{\sigma,t,\oldepsilon}$ satisfies the interior PDE inequality in property (1) of Definition \ref{d:viscosity-sol} in an $L^p$ viscosity sense in $\Ccal_{1-4\eps}$. Indeed, note that we are perturbing $v_{\sigma\vphi_t}$ by $\eps^\gamma w_{\sigma\vphi_t,\oldepsilon}$, which is in particular an $L^p$ viscosity solution of $L_{A^\oldepsilon} w_{\sigma\vphi_t,\oldepsilon}=0$, in the region $\Omega^\oldepsilon(v_{\sigma\vphi_t})$, where $v_{\sigma\vphi_t}$ is an $L^p$ viscosity subsolution of the same PDE. It therefore remains to verify (2) in Definition \ref{d:viscosity-sol} for $V_{\sigma,t,+}$, and (3) therein for $V_{\sigma,t,-}$. We will proceed to show it for $V_{\sigma,t,+}$ and observe that the argument for $V_{\sigma,t,-}$ is entirely analogous. First of all, we claim that $\partial \Omega^+(v_{\sigma\vphi_t})$ is uniformly Lipschitz.

    Let us first verify the existence of a cone in which Lemma \ref{l:v-full-mon} may be applied, with $g= \sigma\vphi_t$. In order to obtain full monotonicity of $v_{\sigma\vphi_t}$ in $\Gamma(\tilde \theta,\nu)$ for a given angle $\tilde\theta$, we need
    \[
        \sin\tilde\theta \leq \frac{1}{1+\sigma|\nabla \vphi_t(x)|} \left(\sin \theta - \frac{\eps}{2\sigma \vphi_t(x)}\cos^2\theta - \sigma|\nabla \vphi_t(x)| \right)\,.
    \]
    Now, Lemma \ref{l:1-param-for-barrier} guarantees that $\frac{\eps}{2\sigma \vphi_t} \leq 2$, $\sigma|\nabla\vphi_t| \leq c_0\sigma\eps^{-{\kappa_0}}$. Thus, since $\sigma \in (\frac{\eps}{2},\eps)$, for any fixed absolute value of $\varsigma_0 \in (0, \frac{\pi}{4}]$ and $\eps$ sufficiently small depending on ${\kappa_0}$ and $c_0$, we have
    \begin{align*}
        \frac{1}{1+\sigma|\nabla \vphi_t(x)|} \left(\sin \theta - \frac{\eps}{2\sigma \vphi_t(x)}\cos^2\theta - \sigma|\nabla \vphi_t(x)| \right) &\geq \frac{\sin\theta - \cos^2\theta - c_0\eps^{1-{\kappa_0}}}{1+ c_0\eps^{1-{\kappa_0}}} \\
        &\geq \frac{\sin\theta - 2\cos^2\theta}{2} \\
        &> 0\,.
    \end{align*}
    Thus, applying Lemma \ref{l:v-full-mon}, for any $\tilde\theta$ satisfying $\sin\tilde\theta \leq \frac{\sin\theta - 2\cos^2\theta}{2}$, $v_{\sigma\vphi_t}$ is monotone in the cone of directions $\Gamma(\tilde\theta,\nu)$, and it is easy to further verify from this that $\partial\Omega^+(v_{\sigma\vphi_t})$ is a Lipschitz graph with Lipschitz constant $L \leq \cot \tilde\theta$ (cf \cite{Caff2-flat-implies-Lip}).

    As for the validity of the inequality in (2) from Definition \ref{d:viscosity-sol}, we first note that, by exactly the same reasoning as in \cite{Caff1-Lip-implies-reg}*{Lemma 10}, we deduce that $\partial\Omega^+(v_{\sigma\vphi_t})$ has a touching ball $B_\rho(z_0)\subset \Omega^+(v_{\sigma\vphi_t})$ at the point $y_0 \in \partial\Omega^+(v_{\sigma\vphi_t})$ with $x_0\in \partial B_{\sigma \vphi_t(y_0)}(y_0)$, and we have the asymptotic development
    \[
        v_{\sigma\vphi_t}(y) \geq \alpha((y-y_0) \cdot (\nu_{y_0} + \sigma\nabla \vphi_t(y_0)))^+ \rangle - \beta ((y-y_0) \cdot (\nu_{y_0} + \sigma\nabla \vphi_t(y_0)))^- + o(|y-y_0|)\,,  
    \]
    for $y$ near $y_0$ and $\nu_{y_0}$ the inward pointing unit normal of $\partial B_\rho(z_0)$ at $y_{0}$, with $\alpha$ and $\beta$ satisfying \eqref{e:viscosity-bdry-subsol} with $x_0$.
    
    Now, thanks to Lemma \ref{l:boundary-behavior}, at any $y$ close enough to $y_0$ (in particular the vicinity is such that $y\notin \partial\Omega_{u,R\eps}\setminus \Omega^+(v_{\sigma\vphi_t})$, to avoid the discrepancy in boundary data between $w_{\sigma,t,+}$ and $v_{\sigma\vphi_t}$ there) near $\Ccal_{1- 4\eps}\cap \partial \Omega^+(v_{\sigma\vphi_t})$ we have $w_{\sigma,t,+} \geq C v_{\sigma\vphi_t}$, and
    \[
        V_{\sigma,t,+}(y) \geq \tilde\alpha((y-y_0) \cdot \nu_{y_0})^+ \rangle - \tilde\beta ((y-y_0) \cdot \nu_{y_0})^-\,, 
    \]
    with
    \[
        \tilde\alpha \geq (1+ C B_+ \eps^\gamma)(1- \sigma |\nabla \vphi_t|) \alpha\,, \qquad \tilde \beta \leq (1+ \sigma |\nabla \vphi_t|) \beta\,.
    \]
    Thus, in order to satisfy (2), we need
    \[
        (1+ C B_+ \eps^\gamma)(1- \sigma |\nabla \vphi_t|)\alpha \geq (1+ \sigma |\nabla \vphi_t|) \beta h(y_0) \frac{(A^-(y_0)\nu_{y_0})\cdot \nu_{y_0})}{(A^+(y_0)\nu_{y_0})\cdot \nu_{y_0})}\,.
    \]
    Combining with \eqref{e:viscosity-bdry-subsol} and the fact that $|x_0 - y_0| = \sigma\vphi_t(y_0)$ and $|\nu_{x_0}- \nu_{y_0}| \leq \sigma \|\nabla\vphi_t\|_{L^\infty}$, as well as the H\"{o}lder continuity of $h$ and the Lipschitz continuity of $A^\pm$, this in turn reduces to asking that
    \begin{align*}
        (1+ C B_+ &\eps^\gamma)(1- \sigma |\nabla \vphi_t|) h(x_0) \frac{(A^-(x_0)\nu_{x_0})\cdot \nu_{x_0})}{(A^+(x_0)\nu_{x_0})\cdot \nu_{x_0})} \\
        &\geq  (1+ \sigma |\nabla \vphi_t|) h(y_0) \frac{(A^-(y_0)\nu_{y_0})\cdot \nu_{y_0})}{(A^+(y_0)\nu_{y_0})\cdot \nu_{y_0})}\\
        &= (1+ \sigma |\nabla \vphi_t|) h(x_0)\frac{(A^-(x_0)\nu_{x_0})\cdot \nu_{x_0})}{(A^+(x_0)\nu_{x_0})\cdot \nu_{x_0})} \\
        &\qquad + (1+ \sigma |\nabla \vphi_t|) h(x_0)\left[\frac{(A^-(y_0)\nu_{y_0})\cdot \nu_{y_0})}{(A^+(y_0)\nu_{y_0})\cdot \nu_{y_0})} - \frac{(A^-(x_0)\nu_{x_0})\cdot \nu_{x_0})}{(A^+(x_0)\nu_{x_0})\cdot \nu_{x_0})}\right]\\
        &\qquad+ (1+ \sigma |\nabla \vphi_t|) (h(y_0)-h(x_0)) \frac{(A^-(y_0)\nu_{y_0})\cdot \nu_{y_0})}{(A^+(y_0)\nu_{y_0})\cdot \nu_{y_0})} \\
        &= (1+ \sigma |\nabla \vphi_t|) h(x_0)\frac{(A^-(x_0)\nu_{x_0})\cdot \nu_{x_0})}{(A^+(x_0)\nu_{x_0})\cdot \nu_{x_0})} \\
        &\qquad + (1+ \sigma |\nabla \vphi_t|) h(x_0)\left[\begin{array}{c}\frac{(A^-(y_0)\nu_{y_0})\cdot\nu_{y_0} -(A^-(x_0)\nu_{x_0})\cdot\nu_{x_0}}{(A^+(y_0)\nu_{y_0})\cdot\nu_{y_0}} \\ + \frac{(A^-(x_0)\nu_{x_0})\cdot\nu_{x_0}}{(A^+(x_0)\nu_{x_0})\cdot\nu_{x_0}}\cdot \frac{(A^+(x_0)\nu_{x_0})\cdot\nu_{x_0} -(A^+(y_0)\nu_{y_0})\cdot\nu_{y_0}}{(A^+(y_0)\nu_{y_0})\cdot\nu_{y_0}}\end{array}\right]\\
        &\qquad+ (1+ \sigma |\nabla \vphi_t|) (h(y_0)-h(x_0)) \frac{(A^-(y_0)\nu_{y_0})\cdot \nu_{y_0})}{(A^+(y_0)\nu_{y_0})\cdot \nu_{y_0})} \,.
    \end{align*}
    Now, the left-hand side is bounded above by
    \begin{align*}
        &(1+ \sigma\|\nabla \vphi_t\|_{L^\infty}) h(x_0)\frac{(A^-(x_0)\nu_{x_0})\cdot \nu_{x_0})}{(A^+(x_0)\nu_{x_0})\cdot \nu_{x_0})} \\
        &\qquad + (1+ \sigma \|\nabla \vphi_t\|_{L^\infty}) \|h\|_{L^\infty(\Ccal_1)}\left[\begin{array}{c}\frac{\Lip(A^-)\|\sigma\vphi_t\|_{L^\infty} + 2\|A^-\|_{L^\infty(\Ccal_1)}|\nu_{x_0}- \nu_{y_0}|}{|(A^+(y_0)\nu_{y_0})\cdot\nu_{y_0}|} \\ + \left|\frac{(A^-(x_0)\nu_{x_0})\cdot\nu_{x_0}}{(A^+(x_0)\nu_{x_0})\cdot\nu_{x_0}}\right| \frac{\Lip(A^+)\|\sigma\vphi_t\|_{L^\infty} +2\|A^+\|_{L^\infty(\Ccal_1)}|\nu_{x_0}- \nu_{y_0}|}{|(A^+(y_0)\nu_{y_0})\cdot\nu_{y_0}|}\end{array}\right]\\
        &\qquad + (1+ \sigma \|\nabla \vphi_t\|_{L^\infty}) [\log h]_{C^{0,s}}\|\sigma\vphi_t\|_{L^\infty}^s \left|\frac{(A^-(y_0)\nu_{y_0})\cdot \nu_{y_0})}{(A^+(y_0)\nu_{y_0})\cdot \nu_{y_0})}\right| \,,
    \end{align*}
    where $\nu_{x_0}$ is the inward pointing unit normal of $\partial B_{\sigma \vphi_t(y_0)}(y_0)$ at $x_0$. Once again recalling that $\sigma \in (\tfrac{\eps}{2},\eps)$ and using the properties of $\vphi_t$ from Lemma \ref{l:1-param-for-barrier}, we thus require that
    \begin{align*}
        (1+ C B_+ &\eps^\gamma)(1- c_0\eps^{1-{\kappa_0}}) h(x_0) \frac{(A^-(x_0)\nu_{x_0})\cdot \nu_{x_0})}{(A^+(x_0)\nu_{x_0})\cdot \nu_{x_0})} \\
        &\geq (1+ c_0\eps^{1-{\kappa_0}}) h(x_0) \frac{(A^-(x_0)\nu_{x_0})\cdot \nu_{x_0})}{(A^+(x_0)\nu_{x_0})\cdot \nu_{x_0})} \\
        &\qquad+ C(1+ \sigma \|\nabla \vphi_t\|_{L^\infty})\max\{\sigma\|\vphi_t\|_{L^\infty}^s,\sigma |\nabla \vphi_t|\} \,,
    \end{align*}
    where
    \[
        C=C\big(n,\Lambda_0,m_0, \|h\|_{L^\infty(\Ccal_1)},[\log h]_{C^{0,s}}, \|A^\pm\|_{L^\infty(\Ccal_1)}, \Lip(A^\pm)\big)>0\,.
    \]
    Since $\gamma\in (0,1-{\kappa_0})$, the left-hand side can indeed be forced to dominate the left-hand side, as long as $\tilde\eps_0$ is taken sufficiently small depending on ${\kappa_0}$, $s$, $m_0$, and uniform ellipticity and upper bounds on $A^\pm$, which we have locally around the origin (and in general will depend on the center we fix).
\end{proof}

We are now in a position to conclude the proof of Proposition \ref{p:impr-of-mon} and Proposition \ref{l:cone-enlargement}, using all the above preliminary lemmas. The broad strategy is very similar for both, and we outline it first for the sake of clarity. For Proposition \ref{l:cone-enlargement}, we wish to show that the angle of the cone of monotonicity can be enlarged by a proportional factor of $\varsigma$, namely, the difference to being a half-space. To this end, we may suppose that $0 \in \partial\Omega_u$, and then we may translate by $-\eps \tilde\nu$ for $\tilde\nu$ inside the reduced cone of directions $\Gamma'(\nu,\theta/2)$ as defined in \eqref{e:reduced-cone}, and fix a point $x\in \Omega_u^\pm\cap \Ccal_{1/8}$, so that
    \[
        B_{\eps \sin \theta}(x- \eps \nu) \subset \Omega_u^+\cap \Ccal_{1- \eps^{1/8}}\,,
    \]
    and $\dist(B_{\eps \sin \theta}(x- \eps \nu),x) = \eps(1-\sin(\theta))$. In particular, this ball consists of points at which the value of $u$ has to be compared quantitatively to its value at $x$, in order to satisfy the definition of (strict) $\eps$-monotonicity, and enlarging the angle of the cone proportionally as described above goes hand-in-hand with enlarging the radius of the ball proportionally. The latter is precisely what we will show that we can do, by propagating the interior enlargement established in Lemma \ref{l:enlargement-interior} to the boundary via sup-convolutions associated to the family $\{\tilde\vphi_t\}$ in Lemma \ref{l:1-param-family-for-cone-enl}. The resulting tilt in the cone is inherited from the one that already appears in the interior enlargement.
    
    As for Proposition \ref{p:impr-of-mon}, we instead perform an initial proportionally smaller shift of $-\lambda\eps\nu$, so that establishing a quantitative comparison between the value of $u$ at $x$ and its values in this ball indeed corresponds to a proportional improvement to (strict) $\lambda\eps$-monotonicity in a narrower cone of angle merely comparable to $\lambda\theta$. This is derived in the very same way as above, other than the fact that we propagate the $\eps$-monotonicity from the boundary of $\Omega_{u,R\eps}\cap \Ccal_{1-\eps^{1/8}}$ instead of from a fixed interior ball, exploiting the reduced shift. This in turn means that we do not have to shrink the cylinder $\Ccal_1$ by a proportional factor, and we do not need to change the cone of monotonicity. In this case, we again establish an enlarged radius of ball, but relative to the smaller radius $\lambda\eps$ corresponding to the reduced shift; this gain is what corresponds to an improvement of monotonicity, in spite of the fact that the new enlarged radius is as a proportion of $\lambda\eps$ rather than $\eps$, and so the angle of the cone of monotonicity corresponding to the enlarged ball is still smaller than that of the original one $\Gamma(\nu,\theta)$.

\begin{proof}[Proof of Proposition \ref{p:impr-of-mon}]
    Let $\nu$ be as in the statement of the proposition. Fix $\lambda\in [\lambda_0,1)$ for $\lambda_0\in (0,1)$ to be determined later. For $\eps \in (0,\eps_1]$, for $\eps_1\leq \eps_0$  (with $\eps_0$ as in Lemma \ref{l:full-mon-away-from-fb}) to be determined, consider the function
    \[
        \tilde u (x) := u (x- \lambda \eps \nu)\,.
    \]
    The $\eps$-monotonicity of $u$, together with the observation that
    \[
        B_{\eps(\sin \theta - (1-\lambda))}(x-\lambda \eps \nu)\subset B_{\eps\sin \theta} (x-\eps\nu)\,,
    \]
    guarantees that
    \[
        \sup_{B_{\eps(\sin\theta - (1-\lambda))}(x)} \tilde u \leq u(x)\,,
    \]
    as long as $1-\lambda < \sin(\pi/4)$. On the other hand, Lemma \ref{l:full-mon-away-from-fb} then guarantees full monotonicity on $N_{R\eps/2}$. This in particular implies that
    \[
        \sup_{B_{\lambda\eps \sin \theta}(x)} \tilde u \leq u(x)\qquad \text{for any $x\notin N_{R\eps/2}$.}
    \]
    We will proceed to demonstrate that there exists a choice of $\lambda$ satisfying $1-\lambda < \sin(\pi/4)$ and $c_2(\lambda)>0$ such that, for a suitably small choice of $\eps_1$ (with the claimed dependencies) we have
    \begin{align}
        &\sup_{B_{\lambda\eps\sin(\theta - c_2 \eps^{1/4})}(x)} \tilde u \leq u(x) \qquad \text{for any $x\in \Ccal_{1-\eps^{1/8}}\cap N_{R\eps}$\,,}\label{e:upper-bd-param-fn} \\
        &\sup_{B_{\lambda\eps\sin(\theta - c_2 \eps^{1/4})}(x)} \tilde u \leq u(x) - c\eps^{1/4} |u(x)| \qquad \text{for any $x\in \Ccal_{1-\eps^{1/8}}\cap (N_{R\eps}\setminus N_{\lambda R\eps/2})$\,,}\label{e:mon-improvement-conclusion}
    \end{align}
    Clearly together these immediately yield the desired conclusions of Proposition \ref{p:impr-of-mon}, up to taking $\eps_1$ smaller if necessary (with the dependencies unchanged), ensuring in particular that $c\eps^{1/4} \geq \eps$ for every $0 < \eps \leq \eps_1$. To achieve these estimates, we will proceed to verify that there exists $\bar{t}\in[0,1]$ such that for every $t\in[0,\bar t]$ and every $x\in \Ccal_{1-\eps^{1/8}}\cap N_{R\eps}$ we have
    \begin{align}
        \hat V_{\sigma,t,+}(x) &:= v_{\sigma \vphi_{t}}(x-\lambda \eps\nu) + B_+ \eps^\gamma \hat w_{\sigma,t,+}(x) = \sup_{B_{\sigma \vphi_{t}}(x)} \tilde u(x) + B_+ \eps^\gamma \hat w_{\sigma,t,+}(x) \leq u(x)\,, \label{e:upper-bd-param-fn} \\
        \hat V_{\sigma,t,-}(x) &:= v_{\sigma \vphi_{t}}(x-\lambda \eps\nu) - B_- \eps^\gamma \hat w_{\sigma,t,-}(x) = \sup_{B_{\sigma \vphi_{t}}(x)} \tilde u(x) - B_- \eps^\gamma \hat w_{\sigma,t,-}(x) \leq u(x) \label{e:upper-bd-param-fn-2}\,,
    \end{align}
    where $\hat w_{\sigma,t,\oldepsilon}$ solves \eqref{e:pert-PDE} with $u(\cdot-\lambda\eps\nu)$ in place of $u$, for $B_\pm$ to be fixed below, where $\{\vphi_t\}$ is the family given by Lemma \ref{l:1-param-for-barrier}, with
    \[
        {\kappa_0} = \frac{1}{2}\,, \qquad \gamma = \frac{1}{4}\,, \qquad \omega \leq \min\{\omega_0, \eps^{1/4}\}\,.
    \]
    Let us now proceed with proving \eqref{e:upper-bd-param-fn} for $\hat V_{\sigma,t,+}$. The argument to establish \eqref{e:upper-bd-param-fn-2} for $\hat V_{\sigma,t,-}$ is entirely analogous. Fix
    \begin{align*}
        \sigma = \eps(\sin\theta - (1-\lambda))\,, \qquad \lambda \geq \frac{3-\sqrt{2}}{2}\,.
    \end{align*}
    We first ensure that
    \begin{equation}\label{e:radius-lb}
         \eps(\lambda \sin \theta - c_1\eps^{1/4}) \leq \sigma \vphi_t \leq \eps\Big(\lambda \sin \theta - \frac{c_1\eps^{1/4}}{2}\Big)\,,
    \end{equation}
    so that, for a choice of $c_2(\lambda)$ such that $\lambda\sin(\theta - c_2\eps^{1/4}) \leq \lambda \sin \theta - c_1\eps^{1/4}$, we have
    \begin{equation*}
        B_{\lambda \eps \sin (\theta - c_2\eps^{1/4})} \subset B_{\sigma \vphi_t} \subset B_{\eps(\lambda \sin \theta - c_1\eps^{1/4}/2)}\,,
    \end{equation*}
    for a suitable choice of $c_1>0$ to be determined. Invoking the properties of $\vphi_t$ from Lemma \ref{l:1-param-for-barrier}, combined with the above choices of parameters, the upper bound rearranges to the condition
    \[
        1+m_0 t \leq \frac{\lambda\sin\theta - \tfrac{c_1\eps^{1/4}}{2}}{\sin\theta - (1-\lambda)}\,.
    \]
    Fix $\bar t$ to attain equality above, i.e.
    \begin{equation}
        (1+m_0 \bar t)(\sin\theta - (1-\lambda)) = \lambda\sin\theta - \frac{c_1\eps^{1/4}}{2}\,;
    \end{equation}
    this may be done by taking $\lambda\in [\lambda_0,1)$ for $\lambda_0$ sufficiently close to 1 (with the claimed dependencies stated in the proposition). As for the lower bound, for this choice of $\bar t$, Lemma \ref{l:1-param-for-barrier}(i),(iv) and the above choices of parameters yield
    \begin{align*}
        \sigma\vphi_{\bar t} &\geq \sigma [1-\omega + m_0 \bar{t} (1-b\eps^{1/4})] \\
        &= \eps(\sin\theta - (1-\lambda)) [1-\omega + m_0 \bar{t} (1-b\eps^{1/4})] \\
        &= \eps\left[\lambda\sin \theta - \frac{c_1\eps^{1/4}}{2}\right] - c\bar{t}\eps^{5/4}\,,
    \end{align*}
    for an absolute constant $c>0$. By further decreasing $\eps$ (depending on $\bar{t}$, $c$) if necessary, we deduce the validity of \eqref{e:radius-lb} as desired.
    
    We henceforth fix $t\in [0,\bar t]$. With \eqref{e:radius-lb} at hand, we next recall the linear growth gradient estimate that we obtain at distance larger than $CR\eps$ from $\partial\Omega_u$:
    \[
        |\nabla \tilde u(x)|\simeq \frac{\tilde u(x)}{\dist(x,\partial \Omega^+(\tilde u))} \simeq w_{\sigma, t,+}(x) \qquad \text{for $x\in\Gamma^+_{v_{
    \sigma \vphi_t},\eps}\cap \Ccal_{1-\eps^{1/8}}$}\,,
    \]
    see Lemma \ref{e:bdrygradient}. From this we deduce that for any $0<\rho_0 \leq \rho_1\leq \rho_2\leq \lambda\eps\sin\theta$, on the set $\Gamma^+_{v_{\sigma \vphi_t},\eps}$ we have
    \[
        \sup_{B_{\rho_0}(x)}\tilde u \leq \sup_{B_{\rho_1}(x)}\tilde u \leq \sup_{B_{\rho_2}(x)}\tilde u - (\rho_2 - \rho_1) |\nabla \tilde u(x)| \leq \left(1-\mathrm{sgn}(u)\frac{\rho_2-\rho_1}{CR\eps}\right) u(x)
    \]
    where $\mathrm{sgn}(u)$ denotes the sign of $u$ in $B_{\rho_2}(x)$. Choosing 
    \[
        \rho_0 = \eps(\lambda \sin \theta - c_1\eps^{1/4})\,, \qquad \rho_1 = \sigma \vphi_t\,, \qquad \rho_2 = \eps(\lambda \sin \theta - \tfrac{c_1\eps^{1/4}}{2})
    \]
    and recalling that these radii satisfy the bounds \eqref{e:radius-lb}, we deduce that as long as in addition $\bar t \in (0, \lambda \sin \theta - c_1\eps^{1/4})$, there exists a suitable choice of $B_+= B_+(\theta, R,\lambda_0) >0$ sufficiently small such that
    \[
        \hat V_{\sigma,t,+} \leq u \qquad \text{on $\Gamma^+_{v_{
    \sigma \vphi_t},\eps}\cap \Ccal_{1-\eps^{1/8}}$}\,.
    \]
    On the other hand,
    \[
        \hat V_{\sigma,t,+}  \leq u \qquad \text{in} \qquad N_{R\eps}\cap \partial\Ccal_{1-\eps^{1/8}}\,,
    \]
    by a simple application of the boundary Harnack inequality, since $\vphi_t \simeq 1$ close to $\partial\Ccal_{1-\eps^{1/8}}$ (see Lemma \ref{l:1-param-for-barrier}(iii),(iv)).

    From here, we conclude the validity of \eqref{e:upper-bd-param-fn} for a suitable choice of $t\in [0,\bar t]$ by the same continuity-in-$t$ argument as in \cite{GS}*{Proof of Proposition 4.1} (see also \cite{Caff2-flat-implies-Lip}. Namely, letting
    \[
        E:= \{t\in [0,1] :  \hat V_{\sigma,t,+} \leq u \ \text{in} \ N_{R\eps}\cap \Ccal_{1-\eps^{1/8}}\}\,,
    \]
    we note that $0 \in E$, and we claim that $E = [0,\bar t]$. Indeed, if this were not the case, then since $E$ is clearly closed we may consider the first closed interval $I = [0,t_0] \subsetneq E$. Then, since Lemma \ref{l:subsol-family} guarantees that $\hat V_{\sigma,t_0,+}$ is a viscosity subsolution of \eqref{e:weak-sol} in $\Ccal_{1-\eps^{1/8}}$ (cf. Remark \ref{r:shift}) and we have just verified that $\hat V_{\sigma,t_0,+} \leq u$ on $\partial (N_{R\eps} \cap \Ccal_{1-\eps^{1/8}})$, we deduce that the free boundaries of $\hat V_{\sigma,t_0,+}$ and $u$ must touch. The latter is not permitted, however, for any pair of functions consisting of a viscosity solution and a viscosity subsolution to our free boundary problem; see \cite[Lemma 6]{Feldman} and \cite[Lemma 6.7]{AM}, \cite[Lemma 4.9]{CaffSalsa}. Note that this latter property remains valid when the operator has variable coefficients. This completes the proof.
    \end{proof}

    \begin{proof}[Proof of Proposition \ref{l:cone-enlargement}]
    In this case, since we do not perform a proportionally reduced shift but rather one of size $\eps$, we fix $\tilde\nu\in\Gamma'(e_n,\theta/2)\cap\Sbb^{n-1}$, we let
    \[
        \tilde u(x):=u(x-\eps \tilde\nu)\,,
    \]
    and consider the one-sided perturbations $\hat w_{\eps\sin(\theta/2),t,\oldepsilon}$ solving \eqref{e:pert-PDE-2} with $u(\cdot-\eps e)$ in place of $u$, as well as the family $\{\tilde\vphi_t\}$ given by Lemma \ref{l:1-param-family-for-cone-enl}.
    
    This time, we claim that there exists $\bar t \in [0,1]$ such that for each $t\in [0,\bar t]$ we have
    \begin{align}
        \hat V_{\eps\sin(\theta/2),t,+}(x) &:= v_{\eps\sin(\theta/2) \tilde \vphi_{t}}(x-\eps \tilde\nu) + \tilde B_+ \eps \hat w_{\eps\sin(\theta/2),t,+}(x) \\
        &\ = \sup_{B_{\eps\sin(\theta/2) \tilde \vphi_{t}}(x)} \tilde u(x) + B_+ \eps \hat w_{\eps\sin(\theta/2),t,+}(x) \,, \label{e:upper-bd-param-fn} \notag\\
        \hat V_{\eps\sin(\theta/2),t,-}(x) &:= v_{\eps\sin(\theta/2) \tilde\vphi_{t}}(x-\eps \tilde\nu) - \tilde B_- \eps \hat w_{\eps\sin(\theta/2),t,-}(x) \\
        &\ = \sup_{B_{\eps\sin(\theta/2)\tilde \vphi_{t}}(x)} \tilde u(x) - \tilde B_- \eps \hat w_{\eps\sin(\theta/2),t,-}(x) \label{e:upper-bd-param-fn-2}\,,\notag
    \end{align}
    satisfy 
    \[
        \hat V_{\eps\sin(\theta/2),t,+}(x) \leq u(x)\,, \qquad \hat V_{\eps\sin(\theta/2),t,-}(x) \leq u(x) \qquad \text{in $\Ccal_{1/8}$}
    \]
    and that the radius $\eps\sin(\theta/2)\tilde \vphi_{t}$ satisfies
    \begin{equation}\label{e:var-radius-lb}
        \eps\sin(\theta/2)\tilde \vphi_t \geq \eps\sin(\theta/2)\Big(1+\frac{m_0 t}{2b}\Big)\qquad \text{in $\Ccal_{1/8}$}\,.
    \end{equation}
    Recalling that $\eps\sin(\theta/2)$ is the initial radius of the largest ball that sits around $x-\eps\tilde\nu$ inside the ``backward cone" of angle $\theta$ in which we want to compare to $u(x)$ for $\eps$-monotonicity, this yields the desired cone of monotonicity enlargement by a factor $1+\frac{m_0 \bar t}{2b} > 1$ in the end when we apply this at the upper endpoint $t=\bar t$. Firstly, note that it suffices to prove the above comparison for $\hat V_{\eps\sin(\theta/2),t,+}$, since the argument is the very same for $\hat V_{\eps\sin(\theta/2),t,-}$.

    Now, let $\bar t =\frac{d_0 \eps\sin(\theta/2)}{m_0}$ and let $\omega\leq \min \{\omega_0, \frac{m_0\bar t}{2b}\}$. The lower bound \eqref{e:var-radius-lb} is then an immediate consequence of Lemma \ref{l:1-param-family-for-cone-enl}(iv) and this choice of $\omega$. As for the comparison between $\hat V_{\eps\sin(\theta/2),t,+}$ and $u$, we proceed as follows. On one hand, for $t\in [0,\bar t]$, Lemma \ref{l:1-param-family-for-cone-enl}(iii) and \eqref{e:cylinder-bdry-comparison} together ensure that 
    \[
        \hat V_{\eps\sin(\theta/2),t,+}(x) \leq u(x) \qquad  \text{on $\partial\Ccal_{1-4\eps}$\,.}
    \]
    Meanwhile, since Lemma \ref{l:1-param-family-for-cone-enl}(i) guarantees that $\tilde\vphi_t \leq 1+m_0\bar t\leq 1+d_0\varsigma$, Lemma \ref{l:enlargement-interior} combined with the boundary data of $\hat w_{\eps\sin(\theta/2),t,+}$ yield
    \[
        \hat V_{\eps\sin(\theta/2),t,+}(x) \leq u(x) - (1+d_0\varsigma)(\tfrac{\pi}{2} - \theta)\eps \hat{c} u(e_n) + \tilde B_+ \eps u(\tfrac{e_n}{4}) \qquad \text{on $\partial B_{1/16}(\tfrac{e_n}{4})$}\,.
    \]
    Thus, choosing
    \[
        \tilde B_+ = (1+d_0\varsigma)(\tfrac{\pi}{2} - \theta)\hat{c} \frac{u(e_n)}{u(\tfrac{e_n}{4})}\,,
    \]
    we deduce that $\hat V_{\eps\sin(\theta/2),t,+}(x) \leq u(x)$ on $\partial B_{1/16}(\tfrac{e_n}{4})$, as well as the desired strict monotonicity property. Note that the factor $\tfrac{\pi}{2} - \theta = \varsigma$ in $B_+$ is exactly what yields the new strict monotonicity constant $c\varsigma$. Proceeding exactly as in the proof of Proposition \ref{p:impr-of-mon}, we therefore establish
    \[
        \hat V_{\eps\sin(\theta/2),t,+}\leq u \qquad \text{in $\Ccal_{1-4\eps}\setminus\overline B_{1/16}(\tfrac{e_n}{4})$}\,.
    \]
    Via the same continuity-in-$t$ argument as in the proof of Proposition \ref{p:impr-of-mon}, the conclusion follows.
\end{proof}

We are now ready to demonstrate the validity of Theorem \ref{t:C1alpha}. The arguments follow the same line of reasoning as \cite{Ferrari-Salsa}*{Proof of Theorem 4.3}, but we repeat it here for the purpose of clarity.

\begin{proof}[Proof of Theorem \ref{t:C1alpha}]
    Fix the following parameters:
    \begin{itemize}
        \item $\theta$ satisfying the hypotheses of Lemma \ref{l:eps-mon}, with $\varsigma := \frac{\pi}{2}-\theta$;
        \item $\eps_1$ and $\lambda\in [\lambda_0,1)$ as in Proposition \ref{p:impr-of-mon};
        \item $p \geq 5$ is fixed as in Lemma \ref{l:full-mon-away-from-fb}, to be determined;
        \item $\bar \eps$ and $\bar\rho \in (0,1)$ are as in Proposition \ref{l:cone-enlargement};
        \item $\eps := \min\{\eps_1,\bar\eps\}$.
    \end{itemize}
    As already observed in Remark \ref{r:unif-small-coeffs-base-scale}, we may perform an initial rescaling in order to ensure that the hypothesis Lemma \ref{l:full-mon-away-from-fb}(ii) holds for $u_{x,1}$ uniformly over $x \in \Ccal_{1-4R\eps} \setminus N_{4R\eps}(\partial \Omega_{u})$. Recall that Lemma \ref{l:eps-mon} guarantees strict $\eps$-monotonicity for $u$ in $\Ccal_{1}$. We first enlarge this cone slightly while retaining strict monotonicity away the free boundary, to give us some room for to iterate Proposition \ref{p:impr-of-mon} which gives a loss in the angle of the cone to compensate for the gain in strict monotonicity. More precisely, applying Proposition \ref{l:cone-enlargement}, we deduce the existence of a cone of directions $\Gamma(\nu_1,\theta_1)$ in which $u$ is strictly $\eps$-monotone with constant $c \varsigma$ in $\Ccal_{1/8}$, and such that $\nu_1$ and $\varsigma_1:=\frac{\pi}{2}-\theta_1$ satisfy
    \[
        \varsigma_1 \leq \rho \varsigma\,, \qquad |\nu_1-\nu| \leq C\varsigma\,,
    \]
    for arbitrarily fixed $\rho \in (0,\bar\rho]$, where $\bar\rho$ is as in Proposition \ref{l:cone-enlargement}. Rescaling so that $\Ccal_{1/8}$ becomes $\Ccal_{1}$ (without relabeling the rescaled functions and operators) and assuming that we may apply Proposition \ref{p:impr-of-mon} $j_0$ times in this new cone $\Gamma(\nu_1,\theta_1)$, we obtain strict $8\lambda^{j_0}\eps$ monotonicity with constant $c \varsigma$ inside $\Ccal_{1-\sum_{j=0}^{j_0}(8\lambda^{j}\eps)^{1/8})}\setminus N_{8\lambda^{j_0} R\eps}(\partial \Omega_{u})$ in the cone of directions $\Gamma(\nu_1,\theta_1 - c_2 \sum_{j=0}^{j_0}(8\lambda^{j}\eps)^{1/4})$, and the coefficients satisfy
    \[
        \|A_0(\cdot) - A_0(x)\|_{L^\infty(B_{32\lambda^{j_0}R\eps}(x))} \leq C_0 \lambda^{j_0}\eps^{p+1}\,, \qquad \Lip(A_0)|_{B_{32 \lambda^{j_0}R\eps}(x)} \leq \frac{C_0}{8}\eps^p
    \]
    {Now, in order to make sure that we may indeed apply Proposition \ref{p:impr-of-mon} $j_0$ times, we need the following for $u_{x,1}$ uniformly over $x\in \Ccal_{1-\sum_{j=0}^{j_0}(8\lambda^{j}\eps)^{1/8})}\setminus N_{32\lambda^{j_0} R\eps}(\partial \Omega_{u})$:
    \begin{align*}
        &\|A_0(\cdot) - A_0(x)\|_{L^\infty(B_{32\lambda^{j_0} R\eps}(x))} \leq C_0 (8\lambda^{j_0}\eps)^{p+1}\,; \\
        &\Lip(A_0)|_{B_{32 \lambda^{j_0} R\eps}(x)} \leq C_0 (8\lambda^{j_0} \eps)^p \,; \\
        &(8\lambda^{j_0} \eps)^{(p+1)/3} \leq c_1 c\varsigma \,.
    \end{align*}
    To satisfy the first two conditions, we thus need $(8 \lambda^{j_0})^{p+1} \geq \lambda^{j_0}$ and $(8 \lambda^{j_0})^p \geq \frac{1}{8}$, which holds as long as $\lambda^{j_0} \geq 8^{-\frac{p+1}{p}}$. We therefore fix $j_0\in \N$ and $\lambda = 8^{-\frac{p+1}{p j_0}}\in [\lambda_0,1)$ such that
    \[
        8^{-\frac{p+1}{p j_0}} \leq \lambda < 8^{-\frac{1}{j_0}}.
    \]
    A particularly convenient explicit choice, for $p\geq 5$ that we are yet to specify, is a pair $(j_0, \lambda)$ with
    \[
        \lambda = 8^{-\frac{p+1/2}{p j_0}}\,.
    \]
    This ensures both that we may restart the procedure described above after $j_0$ applications of Proposition \ref{p:impr-of-mon}, and that $8\lambda^{j_0} < 1$ so that the new strict monotonicity parameter has dropped. As for the third condition $(8\lambda^{j_0} \eps)^{(p+1)/3} \leq c_1 c\varsigma$, the above explicit choice of $\lambda$ means that this reduces to asking that
    \[
        (8^{-\frac{1/2}{p}} \eps_0)^{(p+1)/3} \leq c_1 c\varsigma\,.
    \]
    For $p$ sufficiently large depending on $c_1$, $c$, which together depend on $n,\theta_0,R,\lambda_0$, we can indeed make sure that this holds.
    
    Undoing the rescaling that took us from $\Ccal_{1/8}$ to $\Ccal_1$, we have thus obtained strict $\lambda^{j_0} \eps$ monotonicity inside 
    \[
        \Ccal_{(1-\sum_{j=0}^{j_0-1}(8\lambda^{j}\eps)^{1/8})/8}\setminus N_{\lambda^{j_0} R\eps}(\partial \Omega_{u})\,,
    \]
    in the cone of directions 
    \[
        \Gamma(\nu_1,\theta_1 - c_2 \sum_{j=0}^{j_0-1}(8\lambda^{j}\eps)^{1/4})\,.
    \]
    We then iterate the above (including the first cone enlargement step).} Let
    \[
        M_{1}(j_0,\lambda):= \sum_{j=0}^{j_0-1}(8\lambda^{j})^{1/8}\,, \qquad M_{2}(j_0,\lambda):= \sum_{j=0}^{j_0-1}(8\lambda^{j})^{1/4}\,.
    \]
    Since $\eps$ has now been replaced with $\lambda^{j_0}\eps$ after this string of $j_0$ applications of Proposition \ref{p:impr-of-mon}, we therefore obtain a sequence of cones of directions
    \[
        \Gamma_k := \Gamma\Big(\nu_k,\theta_k-c_2 M_2 \eps^{1/4}(8\lambda^{j_0})^{(k-1)/4} \Big)
    \]
    in which $u$ is strictly $\lambda^{j_0 k}\eps$-monotone in the cone of directions $\Gamma_k$ inside the domain
    \[
        \Ccal_{(1-M_1 \eps^{1/8}\sum_{l=0}^{k-1} (8\lambda^{j_0})^{l/8})\cdot 8^{-k}}\setminus N_{\lambda^{j_0 k} R\eps}(\partial \Omega_{u})\,,
    \]
    as well as direction tilts and angle deficits from $\frac{\pi}{2}$ satisfying, respectively,
    \[
        |\nu_{k+1}-\nu_k| \leq C\left(\varsigma_k +c_2M_2\eps^{1/4}(8\lambda^{j_0})^{(k-1)/4}\right)\,, \qquad \varsigma_{k+1} \leq \rho\left(\varsigma_k +c_2M_2\eps^{1/4}(8\lambda^{j_0})^{(k-1)/4}\right)\,.
    \]   
    Note that the cumulative change in angle for $\Gamma_k$ is implicitly contained in $\theta_k$. We therefore obtain
    \[
        \varsigma_k \leq \rho^k \varsigma + c_2 M_2\eps^{1/4} \sum_{l=1}^{k-1} \rho^{l} (8\lambda^{j_0})^{(k-1-l)/4} \leq C(c_2,M_2,\eps, \varsigma_0) [\max\{\rho,(8\lambda^{j_0})^{1/4}\}]^k\,.
    \]
    This clearly yields the desired $C^{1,\tilde{s}}$-graphicality for some exponent $\tilde s$ with the claimed dependencies.
\end{proof}

\section{Optimal regularity and bootstrapping}
Thanks to Theorem \ref{t:C1alpha}, we have established $C^{1,\tilde{s}}$-regularity for $\partial \Omega$. In the case where $\log h \in C^s$, it remains to upgrade this to $C^{1,s}$-regularity. In the higher regularity case $\log h \in C^{k,s}$ with $k\geq 1$, we first upgrade the $C^{1,s}$-regularity of $\partial\Omega$ to $C^{2,\frac{s}{2+s}}$, which then puts us in a position to apply classical non-linear boundary Schauder estimates (see \cite{KN77,ADN59}) which upgrade the regularity to the sharp $C^{k,s}$ one. 

In all cases, this regularity bootstrapping is obtained via performing a \emph{partial hodograph transform}, so that in the transformed variables, the boundary is graphed over a hyperplane, thus transforming the desired conclusion to that of improved boundary regularity for this graphing function, which satisfies a suitable elliptic and coercive nonlinear system of PDEs. These regularity bootstrapping arguments are performed in \cite{Engelstein-thesis} for a sufficiently general form of elliptic and coercive system, thus allowing us to invoke the results therein directly, once we verify that the hodograph transform yields a system of that form.

Suppose that Assumption \ref{a:fb-starting-pt} holds and that $\partial\Omega$ is $C^{1,\tilde{s}}$ for some $\tilde{s} \in (0,s]$. Up to rotation, we may assume in addition that $e_n$ is a normal to $\partial\Omega$ that points into $\Omega^+$. We begin by recalling the partial hodograph transform, which allows us to parameterize level sets of $u^\pm$ over level sets of $x_n$. Let $F^\pm : \Omega^\pm \to H :=\{x_n > 0\}$ be given by
\[
    F^\pm(x',x_n):= (x',u^\pm(x))\,.
\]
Recall that $u$ satisfies
\[
    \begin{cases}
        L_{A^+} u^+ = 0 & \text{in $\Omega^+$} \\
        L_{A^-} u^- = 0 & \text{in $\Omega^-$} \\
        \nu \cdot A^+ \nabla u|_{\partial\Omega^+} = h \, \nu \cdot A^- \nabla u|_{\partial\Omega^-} & \text{on $\partial\Omega$}\,,
    \end{cases}
\]
where $\nabla u|_{\partial\Omega^\pm}$ are the one-sided traces of $\nabla u$ and $\nu$ is the unit normal to $\partial\Omega$ that points inward to $\Omega^+$. In particular, the $C^{1,\tilde{s}}$ regularity of $\partial\Omega$ guarantees that $\pm \partial_n u^\pm(0) > 0$, by the Hopf lemma, so $DF^\pm(0)$ is invertible and thus we may apply the inverse function theorem. This yields relatively open neighborhoods $\Ocal^\pm \ni 0$ for which $\Ocal^\pm \cap \Omega^\pm$ is mapped diffeomorphically via $F^\pm$ to a neighborhood $U$ of $0$ in $H$. These diffomorphisms in addition admit $C^1$ extensions from $\bar\Ocal^\pm$ to $\bar U$ (not relabeled). Note that $F^\pm$ are locally injective on $\bar\Ocal^\pm$. Let $\psi: \bar U \to \R$ be given by $\psi(y) := x_n$ for $y=F^+(x)\in \bar U$, and let $\phi: \bar U \to \R$ be given by $\phi(y) := -x_n$, for $y=F^-(x)\in \bar U$. Let us now derive the transformed PDE under this change of variables. Differentiating the level set identities $\psi(x', u^+(x)) = x_n$ and $\phi(x', u^-(x)) = -x_n$ for $(x',x_n)\in U$ we obtain the following for $(x',u^+(x))\in U$:
\begin{align*}
    &\partial_i \psi (x', u^+(x)) + \partial_n \psi(x', u^+(x)) \partial_i u^+(x) = 0\,, \qquad i = 1,\dots, n-1\,,\\
    &\partial_n \psi(x', u^+(x)) \partial_n u^+(x) = 1\,,
\end{align*}
and the following for $(x',u^-(x))\in U$:
\begin{align*}
    &\partial_i \phi (x', u^-(x)) + \partial_n \phi(x', u^-(x)) \partial_i u^-(x) = 0\,, \qquad i = 1,\dots, n-1 \\
    &\partial_n \phi(x', u^-(x)) \partial_n u^-(x) = -1\,.
\end{align*}
In other words, 
\begin{align*}
    &\partial_i u^+(x) = - \frac{\partial_i \psi (x', u^+(x))}{\partial_n \psi (x', u^+(x))}\,, \qquad \partial_i u^-(x) = - \frac{\partial_i \phi (x', u^-(x))}{\partial_n \phi (x', u^-(x))}\,, \qquad i=1,\dots, n-1\,, \\
    &\partial_n u^+(x) = \frac{1}{\partial_n \psi(x',u^+(x))}\,, \qquad \partial_n u^-(x) = -\frac{1}{\partial_n \phi(x',u^-(x))}\,,
\end{align*}
and thus
\begin{align*}
    \sum_{i=1}^n \partial_i \left[\sum_{j=1}^{n-1} A^+_{ij}(x) \frac{\partial_j \psi (x', u^+(x))}{\partial_n \psi (x', u^+(x))} - A_{in}^+(x) \frac{1}{\partial_n \psi(x',u^+(x))} \right]\,, \\
    \sum_{i=1}^n \partial_i \left[\sum_{j=1}^{n-1} A^-_{ij}(x) \frac{\partial_j \phi (x', u^-(x))}{\partial_n \phi (x', u^-(x))} + A_{in}^-(x) \frac{1}{\partial_n \phi(x',u^-(x))} \right]\,. \\
\end{align*}
Meanwhile, since $\psi(x',u^+(x)) = - \phi(x', u^-(x)) \in \partial \Omega$ for $x\in \partial\Omega$, we have $\partial_i \psi(x',u^+(x)) = -\partial_i \phi(x',u^-(x))$ there. Thus, the same computations as above yield
\begin{align*}
     \nabla u(x)|_{\partial\Omega^+} &= \left(-\frac{\partial_1 \psi (x', u^+(x))}{\partial_n \psi (x', u^+(x))},\dots,-\frac{\partial_{n-1} \psi (x', u^+(x))}{\partial_n \psi (x', u^+(x))}, \frac{1}{\partial_n \psi (x', u^+(x))}\right) \\
     &=\left(\frac{\partial_1 \phi (x', u^+(x))}{\partial_n \psi (x', u^+(x))},\dots,\frac{\partial_{n-1} \phi (x', u^-(x))}{\partial_n \psi (x', u^+(x))}, \frac{1}{\partial_n \psi (x', u^+(x))}\right) \\
     &= \frac{\partial_n \phi (x', u^-(x))}{\partial_n \psi (x', u^+(x))}
     \nabla u(x)|_{\partial\Omega^-} \,.
\end{align*}
Recalling that
\[
    h(x) = \frac{\nu\cdot A^+(x) \nabla u(x)|_{\partial\Omega^+}}{\nu\cdot A^-(x) \nabla u(x)_{\partial\Omega^-}}\,,
\]
and noting that, since $\partial \Omega$ is parameterized by $\{(x',\psi(x',0))\} = \{(x',-\phi(x',0))\}$, we have
\[
    \nu = \frac{(-\nabla_{x'}\psi,1)}{\sqrt{1+|\nabla_{x'}\psi|^2}} = \partial_n\psi(x',0)\frac{\nabla u(x)|_{\partial\Omega^+}}{\sqrt{1+|\nabla_{x'}\psi|^2}} = \partial_n\phi(x',0)\frac{\nabla u(x)|_{\partial\Omega^-}}{\sqrt{1+|\nabla_{x'}\psi|^2}}\,.
\]
Now, note that since $\log h \in C^{0,s}$, in particular $h$ does not vanish, we may assume that
\begin{equation}
    \partial_n \psi, \partial_n \phi > 0 \qquad  \text{on $\bar U$}\,.
\end{equation}
We thus obtain
\[
    h(x) = \frac{\partial_n \phi (x', 0)}{\partial_n \psi (x', 0)}\, \frac{\nu\cdot A^+(x) \nu}{\nu\cdot A^-(x) \nu} \qquad \text{for $x\in \partial\Omega$}\,,
\]
where $\nu$ may be expressed in terms of $\nabla\psi$ or $\nabla \phi$ as above. This in particular implies that for $k\geq 1$, whenever $h \in C^{k,s}(\partial\Omega)$ and $\psi,\phi \in C^{k,s}(\bar U)$, we necessarily have
\begin{equation}\label{e:higher-bdry-reg-transformed}
     \tilde{h}(y',0):= h(y', \psi(y',0)) \qquad \text{lies in $C^{k,s}(\partial U \cap \{y_n=0\}$}\,.
\end{equation}

Before proceeding, let us make the following important observation concerning propagating regularity of the boundary to regularity in the interior up to the boundary. This may be easily seen from combining classical elliptic boundary estimates with the fact the hodograph transform turns the regularity of $\partial\Omega$ into regularity of the trace data on the flat boundary in the half-space; see \cite{Engelstein-thesis}*{Remark 2.8.1} for a more detailed justification.

\begin{remark}\label{r:from-bdry-to-int-reg}
    Suppose that $\psi, \phi \in C^{k,\beta}(\partial U\cap\{y_n=0\}$ for $k\geq 1$. Then $u^\pm \in C^{k,\beta}(\bar\Ocal^\pm)$. Equivalently, $\psi,\phi \in C^{k,\beta}(\bar U)$.
\end{remark}

For $t=(t',0)\in \R\times \R^{n-1} \cong \R^n$, let
\[
    u^{1,t}(x) := \psi(x+t) - \psi(x) \,, \qquad u^{2,t}(x) : = \phi(x+t) - \phi(x)\,.
\]
Let $\sigma,\gamma$ denote multi-indices and for $i=1,2$ let $m_i,p_i,q_i,t_i,s_i$ denote integers (not necessarily non-negative!). Let $\chi\in C_c^\infty$ and $\zeta \in C_c^\infty(\partial U \cap \{y_n=0\})$. We claim that $u^{i,t}$, $i=1,2$, satisfy a system of the form
\begin{align}
    &\int_U \sum_{\substack{|\sigma|\leq m_i \\ |\gamma| \leq p_i + q_i - m_i}} a^{i}_{\sigma\gamma}(y) \partial^\gamma u^{i,t}(y) \partial^\sigma \chi(y) = \int_U \sum_{|\sigma|\leq m_i} f^{i,t}_\sigma \partial^\sigma \chi \,, \qquad i =1,2 \label{e:interior-system}\\
    &\int_{\partial U \cap \{y_n = 0\}} \sum_{\substack{|\sigma|\leq s_i \\ j=1,2}} B^{i}_{j\sigma}(\partial_{y'},\partial_n,y) u^{j,t}(y',0) \partial^\sigma_{y'} \zeta(y') \, dy' = \int_{\partial U \cap \{y_n = 0\}} \sum_{|\sigma|\leq s_i} g^{i,t}_\sigma \partial^\sigma_{y'} \zeta \, dy' \,, \qquad i =1,2\,, \label{e:bdry-system}
\end{align}
where $B_{j\sigma}^i$ is of order at most $p_j-t_i -s_i$. Let us recall some terminology from \cite{Engelstein-thesis}. We say that the system has a \emph{proper assignment of weights} if there exists $l_0 \in \N$ such that for $j,i \in \{1,2\}$ we have
\begin{itemize}
    \item $\min_{j,i} q_j + p_i \geq 1$ and $\min_{j,i} p_j + q_i - m_i \geq 0$;
    \item $\min_i m_i \geq 0$ and $\max_i q_i = 0$;
    \item $\min_i s_i \geq 0$ and $l_0 +\min_i t_i + s_i \geq 1$;
    \item $\min_i p_i+l_0\geq 0$ and $l_0 +\min_i m_i - q_i \geq 0$.
\end{itemize}
We say that the system is (uniformly) elliptic if the interior system \eqref{e:interior-system} is elliptic in the Legendre-Hadamard sense (for the principal part of the operator), i.e. for any $x_0\in U$ we have
\[
    \sum_{\substack{|\sigma|= m_1 \\ |\gamma| = p_1 + q_1 - m_1}} a^1_{\sigma\gamma}(x_0) \xi^{(\sigma,\gamma)} + \sum_{\substack{|\sigma|= m_2 \\ |\gamma| = p_2 + q_2 - m_2}} a^2_{\sigma\gamma}(x_0) \eta^{(\sigma,\gamma)} \geq c_0(|\xi|^{p_1+q_1} + |\eta|^{p_2+q_2})\,,
\]
for every $(\xi,\eta) \in \R^{p_1+q_1} \times \R^{p_2+q_2}\setminus\{0\}$, with $c_0$ independent of $x_0$.

Let $\tilde B_{j\sigma}^i$ denote the principal (order $p_j-t_i -s_i$) part of $B_{j\sigma}^i$. We say that the boundary system \eqref{e:bdry-system} is \emph{coercive} if for every $y_0 \in \partial U\cap \{y_n=0\}$ and $y = (y',y_n) \in \bar U$, the frozen principal part
\begin{align*}
    &\sum_{\substack{|\sigma|=m_i, \\ |\gamma| = p_i+q_i-m_i}} a^i_{\sigma\gamma}(y_0) \partial^{\gamma+\sigma} v^i(y) = 0\,, \qquad i=1,2 \\
    &\sum_{|\sigma| = s_i} \sum_{j=1}^2 \tilde B^{i}_{j\sigma}(\partial_{y'},\partial_n,y_0) v^{j}(y',0) = 0\,, \qquad i=1,2\,,
\end{align*}
has no non-zero ``tangential decaying mode" solutions of the form $v^j(y',y_n) = e^{2\pi i y' \cdot \xi '} \tilde v^j(y_n)$ with $\xi'\in \{y_n=0\}$ and $\tilde{v}^j(y_n) \to 0$ as $y_n \to +\infty$, for $j=1,2$.

For $l\in \Z$ and $\mu\in (0,1)$, we say that $\{a_{\sigma\gamma}^i\}_{i,\sigma,\gamma}$ satisfy the $l-\mu$-conditions in an open set $V$ if
\begin{itemize}
    \item[(i)] for the principal symbols $a_{\sigma\gamma}^i$ with $|\gamma| = p_i+q_i-m_i$ and $|\sigma|=m_i$ we have $a_{\sigma\gamma}^i \in C^{0,\mu}(\bar{V})$;
    \item[(ii)] for $l - q_i + |\sigma|>0$ we have $a_{\sigma\gamma}^i\in C^{l-q_i+|\sigma|,\mu}(\bar V)$, otherwise $a_{\sigma\gamma}^i \in C^{0,\mu}(\bar V)$.
\end{itemize}
We say that $\{B_{j\sigma}^i\}_{i,j,\sigma}$ satisfy the $l-\mu$-conditions in an open set $W\subset \{y_n =0\}$ if 
\[
    B_{j\sigma}^i(\partial_{y'},\partial_n,\cdot)\in C^{l+t_i+s_i,\mu}(\bar W)\,.
\]
We recall the following result, which is proven in \cite{Morrey66}*{Theorem 6.4.8} in the case $l\geq l_0$ and in \cite{Engelstein-thesis}*{Appendix A} in the case $l_0=0$, $l=-1$.

\begin{theorem}\label{t:Morrey}
    Suppose that $u^{i,t}$, $i=1,2$, satisfy an elliptic and coercive system of the form \eqref{e:interior-system}-\eqref{e:bdry-system} with a proper assignment of weights $l_0,t_i,s_i, p_i,q_i,m_i$, in a smooth open neighborhood $U$ of 0 in the upper half space. Let $V\Supset U$ be an open set. Suppose in addition that
    \begin{itemize}
        \item $\{a_{\sigma\gamma}^i\}_{i,\sigma,\gamma}$ and $\{B_{j\sigma}^i\}_{i,j,\sigma}$ satisfy the $l-\mu$-conditions on $V$ for either $l\geq l_0$ or $l_0=0,l=-1$, and $\mu\in (0,1)$;
        \item $f_\sigma^{i,t}\in C^{r,\mu}$ with $r=\max\{0,l-q_i+|\sigma|\}$;
        \item $g_\sigma^{i,t} \in C^{b,\mu}$ with $b=\max\{0,l+t_i+|\sigma|\}$;
        \item $u^{i,t} \in C^{p_i+l,\mu}(\bar U)$.
    \end{itemize}
    Then we have the following quantitative estimate (which is in particular uniform in $t$):
    \begin{equation}
        \sum_{i=1}^2 \|u^{i,t}\|_{C^{p_i+l,\mu}(U)} \leq C\left[\sum_{j=1}^2\sum_{|\sigma|\leq m_j} \|f^{j,t}_\sigma\|_{C^{r,\mu}(U)} + \sum_{j=1}^2\sum_{|\sigma|\leq s_j} \|g^{j,t}_\sigma\|_{C^{b,\mu}(U)} + \sum_{i=1}^2 \|u^{i,t}\|_{C^0(U)} \right]\,.
    \end{equation}
\end{theorem}

\subsection{Proof of Theorem \ref{t:main}}
Let us now explain how to conclude our main result.

\bigskip
    \textit{Step 1: $C^{1,s}$-regularity.} We proceed in the same spirit as that in \cite{Engelstein-thesis}*{Proof of Proposition 8.5} (see also \cite{Jer90}). Let us begin by constructing a suitable elliptic and coercive system for for $\psi$ and $\phi$. We observe that
    \[
        \diverg \vec{B}^+(D\psi(x),x) = 0\,, \qquad \diverg \vec{B}^-(D\phi,x) = 0\,,
    \]
    where
    \begin{align*}
        \vec{B}^+_i(D\psi(x),x) &:= \sum_{j=1}^{n-1}A_{ij}^+(x)\frac{\partial_j \psi(x)}{\partial_n \psi(x)} - A_{in}^+(x) \frac{1}{\partial_n \psi(x)} \\
         \vec{B}^-_i(D\phi(x),x) &:= \sum_{j=1}^{n-1}A_{ij}^-(x)\frac{\partial_j \phi(x)}{\partial_n \phi(x)} + A_{in}^-(x) \frac{1}{\partial_n \phi(x)} \,.
    \end{align*}
    Thus, we obtain
    \begin{align*}
        &\diverg \int_0^1 \frac{d}{ds} \vec{B}^+ (D (\psi + s u^{1,t})) \, ds = \diverg[\vec{B}^+_i(D\psi(x+t),x) - \vec{B}^+_i(D\psi(x+t),x+t)]\,, \\
        &\diverg \int_0^1 \frac{d}{ds} \vec{B}^- (D (\phi + s u^{2,t})) \, ds = \diverg[\vec{B}^-_i(D\phi(x+t),x) - \vec{B}^-_i(D\phi(x+t),x+t)]\,,
    \end{align*}
    and therefore
    \begin{align*}
        &\diverg \int_0^1 b^+_{ij} (D (\psi + s u^{1,t})) \partial_i u^{1,t}\, ds = \diverg[\vec{B}^+_i(D\psi(x+t),x) - \vec{B}^+_i(D\psi(x+t),x+t)]\,, \\
        &\diverg \int_0^1 b^-_{ij} (D (\psi + s u^{2,t})) \partial_i u^{2,t} \, ds = \diverg[\vec{B}^-_i(D\phi(x+t),x) - \vec{B}^-_i(D\phi(x+t),x+t)]\,,
    \end{align*}
    with $b_{ij}^\pm(\vec{v}) := \partial_{v_j} B^\pm_i(\vec{v})$. Thus, $u^{k,t}$ satisfy \eqref{e:interior-system} with $a_{ij}^1(x) := b_{ij}^+(D\psi(x))$, $a_{ij}^2(x) := b_{ij}^-(D\phi(x))$, and
    \begin{align*}
        f^{1,t}_j(x) &:= \sum_i\left[b_{ij}^+(D\psi(x)) - \int_0^1 b_{ij}^+(D (\psi + s u^{1,t})) \right]\partial_i u^{1,t} + \vec{B}^+_i(D\psi(x+t),x) - \vec{B}^+_i(D\psi(x+t),x+t) \\
        f^{2,t}_j(x) &:= \sum_i\left[b_{ij}^+(D\phi(x)) - \int_0^1 b_{ij}^+(D (\phi + s u^{1,t})) \right]\partial_i u^{2,t} + \vec{B}^-_i(D\phi(x+t),x) - \vec{B}^-_i(D\phi(x+t),x+t)\,.
    \end{align*}
    In this case, $m_1=m_2=1$, $p_1=p_2=2$, and $q_1=q_2=0$. Moreover, observe that on $\partial U \cap \{y_n=0\}$ we have the two boundary conditions
    \[
        u^{1,t} + u^{2,t} = 0\,,
    \]
    and
    \begin{align*}
     &\frac{h(x)}{\partial_n\psi(x'+t',0)} \partial_n u^{1,t}(x',0) - \frac{1}{\partial_n\psi(x'+t',0)} \, \frac{\nu_{x}\cdot A^+(x) \nu_{x}}{\nu_{x}\cdot A^-(x) \nu_{x}}\partial_n u^{2,t}(x',0) \\
        &\qquad=h(x) - \frac{\partial_n \phi (x'+t', 0)}{\partial_n \psi (x'+t', 0)}\, \frac{\nu_{x+t}\cdot A^+(x+t) \nu_{x+t}}{\nu_{x+t}\cdot A^-(x+t) \nu_{x+t}} \\
        &\qquad\qquad+ \frac{\partial_n \phi (x'+t', 0)}{\partial_n \psi (x'+t', 0)} \left[\frac{\nu_{x+t}\cdot A^+(x+t) \nu_{x+t}}{\nu_{x+t}\cdot A^-(x+t) \nu_{x+t}}-\frac{\nu_{x}\cdot A^+(x) \nu_{x}}{\nu_{x}\cdot A^-(x) \nu_{x}}\right]\\
        &\qquad=h(x) - h(x+t) + \frac{\partial_n \phi (x'+t',0)}{\partial_n \psi (x'+t', 0)} \left[\frac{\nu_{x+t}\cdot A^+(x+t) \nu_{x+t}}{\nu_{x+t}\cdot A^-(x+t) \nu_{x+t}}-\frac{\nu_{x}\cdot A^+(x) \nu_{x}}{\nu_{x}\cdot A^-(x) \nu_{x}}\right]\,.
    \end{align*}
    Here, $x= (x', \psi(x'))$ for $(x',0)\in \partial U \cap \{y_n=0\}$. Since neither of the above equations contains tangential derivatives of $u^{i,t}$ along $\{y_n = 0\}$, while the highest order of normal derivative is 1, we have the boundary system \eqref{e:bdry-system} with $s_1=s_2=0$, $t_1=2$, $t_2=1$, and we take $l_0 = 0$. More precisely, we have the boundary operators 
    \[
        B^0_{1}(\partial_n,x) := 1 + \frac{h(x)}{\partial_n\psi(x'+t',0)} \partial_n\,, \qquad B^0_2(\partial_n,x) := 1 - \frac{1}{\partial_n\psi(x'+t',0)} \, \frac{\nu_{x}\cdot A^+(x) \nu_{x}}{\nu_{x}\cdot A^-(x) \nu_{x}}\partial_n\,,
    \]
    and associated right-hand side
    \begin{align*}
        g^{0,t}(x) &:= h(x) - h(x+t) + \frac{\partial_n \phi (x'+t',0)}{\partial_n \psi (x'+t', 0)} \left[\frac{\nu_{x+t}\cdot A^+(x+t) \nu_{x+t}}{\nu_{x+t}\cdot A^-(x+t) \nu_{x+t}}-\frac{\nu_{x}\cdot A^+(x) \nu_{x}}{\nu_{x}\cdot A^-(x) \nu_{x}}\right]\\
        &=: h(x) - h(x+t) + w^{0,t}(x)
    \end{align*}
    In particular,  Clearly this choice of parameters gives a proper assignment of weights. A direct computation, analogous to that in \cite{Engelstein-thesis}*{Proof of Proposition 8.5, Step 3} verifies that the system is elliptic and coercive; we leave the details to the reader.

    Let us now proceed with the iterative bootstrapping of regularity. Recalling that $u^{i,t} \in C^{1,\tilde{s}}(\bar U)$ thanks to Theorem \ref{t:C1alpha}, we deduce that the coefficients $\{a_{\sigma\gamma}^i\}$ and $\{B^i_{j\sigma}\}$ satisfy the $l-\mu$-conditions for $l=-1$ and $\mu=\tilde{s}$; namely, they are all $C^{0,\tilde{s}}$.

    Applying Theorem \ref{t:Morrey}, we arrive at the following bound:
    \begin{align}
        \sum_{i=1}^2 \|u^{i,t}\|_{C^{1,\tilde{s}}(\bar U)} &\lesssim \sum_{i=1}^2 \sum_{j=1}^n \|f^{i,t}_j\|_{C^{0,\tilde{s}}(\bar U)} + \|w^{0,t}\|_{C^{0,\tilde{s}}(\partial U \cap \{y_n=0\}} \label{e:bootstrap}\\
        &\qquad+ \|h(\cdot,\psi(\cdot)) - h(\cdot+t',\psi(\cdot+t'))\|_{C^{0,\tilde{s}}(\partial U \cap \{y_n=0\}} +\sum_{i=1}^2 \|u^{i,t}\|_{C(\bar U)}\,.\notag
    \end{align}
    Note that the implicit constant in the bound is depending only on allowable constants, and is in particular independent of $t$.

    Now, recalling the assumed $C^{0,s}$-regularity of $\log h$, an elementary computation yields
    \[
        \|h(\cdot,\psi(\cdot)) - h(\cdot+t',\psi(\cdot+t'))\|_{C^{0,\tilde{s}}} \leq 2\|h\|_{C^{0,s}}|t|^{s-\tilde{s}}\,.
    \]
    Moreover, the Banach algebra property of $C^{0,s}$ spaces, together with the a priori $C^{0,\tilde{s}}$-regularity of $\partial_i\psi,\partial_i\phi$, $\partial_n\psi,\partial_n\phi$ and the Lipschitz regularity of $A^\pm$, yields 
    \[
        \|f^{i,t}_j\|_{C^{0,\tilde{s}}} \lesssim |t|^{\tilde{s}} \qquad \text{and} \qquad \|w^{0,t}\|_{C^{0,\tilde{s}}} \lesssim |t|^{\tilde{s}}\,.
    \]
    We therefore conclude that
    \[
        \|u^{i,t}\|_{C^{1,\tilde{s}}(\bar U)} \lesssim |t|^{\tilde{s}} + |t|^{s-\tilde{s}}\,.
    \]
    In other words,
    \begin{align*}
        |\nabla \psi(x+t) - \nabla \psi(x-t) - 2\nabla \psi(x)| &\lesssim |t|^{2\tilde{s}} + |t|^{s} \\
        |\nabla \phi(x+t) - \nabla \phi(x-t) - 2\nabla \phi(x)| &\lesssim |t|^{2\tilde{s}} + |t|^{s}\,,
    \end{align*}
    and thus $\psi|_{\partial U \cap \{y_n=0\}}\in C^{1,\kappa}$ and $\phi|_{\partial U \cap \{y_n=0\}}\in C^{1,\kappa}$ for $\kappa= \min\{2\tilde{s},s\}$. This regularity may then be propagated into the interior of $U$ via Remark \ref{r:from-bdry-to-int-reg}. Iterating until this minimum is realized by $s$, we reach the desired sharp $C^{1,s}$ regularity in the case $k=1$.

    Note that in the end, at this stage we are not using the second order difference quotients to get any gain of derivatives as is often done for ``classical" higher order Schauder theory; here we have merely used them to get the sharp gain in the H\"{o}lder exponent.
    \bigskip
    \textit{Step 2: $C^{2,\frac{s}{2+s}}$-regularity.}
    We now begin to treat the higher regularity cases of Theorem \ref{t:main}, namely when $k\geq 1$. Our first step is to upgrade $\psi,\phi \in C^{2,\frac{s}{2+s}}(\bar U)$ for some $s\in (0,1)$, by performing the same computations as above but for second order difference quotients. The conclusion is the following.

    \begin{lemma}\label{l:C^2,s/(2+s)}
        Suppose that the hypotheses of Theorem \ref{t:main} hold with $k\geq 1$, i.e. in particular we have $\log(h) \in C^{1,s}(\partial\Omega)$. Then $\partial \Omega$ is $C^{2,\frac{s}{2+s}}$.
    \end{lemma}

    \begin{proof}[Proof of Lemma \ref{l:C^2,s/(2+s)}]
        We will use the estimates established in Step 1 together with a higher order gain in the regularity for $h$ in order to upgrade the order. Recalling the hodograph-transformed boundary function $\tilde h$ from \eqref{e:higher-bdry-reg-transformed}, we consider the second order difference quotients
        \[
            \delta^2_y \tilde h(x):= \tilde h(x+y) + \tilde h(x-y) - 2\tilde h(x)\,, \qquad x, y \in \partial U \cap \{y_n=0\}\,.
        \]
        In addition, note that thanks to the regularity conclusion in \eqref{e:higher-bdry-reg-transformed} we have $\tilde{h} \in C^{1,s}(\partial U \cap \{y_n=0\})$. Thus, on one hand, via the fundamental theorem of calculus we have
        \begin{align*}
            |\delta^2_y \tilde h(x)| &\lesssim [\nabla \tilde h]_{C^{0,s}} |y|^{1+s}\,.
        \end{align*}
        On the other hand, 
        for $x,x+t, x\pm y, x+t\pm y \in \partial U \cap \{y_n=0\}$ we have
        \begin{align*}
            |\delta^2_y \tilde h(x+t) - \delta^2_y \tilde h(x)| &\leq |\tilde h(x+t+y) - \tilde h(x+y)| + |\tilde h(x+t-y) - \tilde h(x-y)| + 2|\tilde h(x+t) - \tilde h(x)| \\
            &\leq 4\|\nabla \tilde h\|_{L^\infty} |t|\,.
        \end{align*}
        For any choice of $\beta \in (0,s]$, we in turn obtain
        \begin{align*}
            |\delta^2_y \tilde h(x+t) - \delta^2_y \tilde h(x)| &\lesssim \|\tilde{h}\|_{C^{1,s}}\min \{|t|, |y|^{1+s}\} \lesssim \|\tilde{h}\|_{C^{1,s}} |y|^\beta |t|^{1- \frac{\beta}{1+s}}\,,
        \end{align*}
        and thus $\|\tilde h(\cdot) - \tilde h(\cdot + t)\|_{C^{0,\beta}} \leq C |t|^{1-\frac{\beta}{1+s}}$. Inserting this improved bound into the estimate \eqref{e:bootstrap} from Step 1 then yields
        \begin{align*}
            |\delta_t^2(D\psi)(x)| = |Du^{1,t}(x) - Du^{1,t}(x-t)| \leq \|u^{1,t}\|_{C^{1,\beta}} |t|^\beta \lesssim |t|^{2\beta} + |t|^{1+ \beta - \frac{\beta}{1+s}}\,,
        \end{align*}
        and similarly for $|\delta^2_t (D\phi)(x)|$. Choosing $\beta\in  (0,s]$ to satisfy the relation
        \[
            1+ \beta - \frac{\beta}{1+s} = 2\beta\,,
        \]
        i.e. $\beta = \frac{1+s}{2+s}$, so that $2\beta = 1+ \frac{s}{2+s}$. We therefore deduce that $\psi|_{\partial U \cap \{y_n=0\}} \in C^{2,\frac{s}{2+s}}$, as claimed.
    \end{proof}

    \bigskip
    \textit{Step 3: classical boundary Schauder estimates.}
    With the $C^{2,\frac{s}{2+s}}$-regularity of $\psi$ and $\phi$ at hand, both the bootstrapping to the sharp $C^{2,s}$-regularity in the case $\log(h) \in C^{1,s}$, and for all higher order regularity conclusions, we may invoke classical Schauder estimates that are available in the non-linear setting herein; see \cite{Engelstein-thesis}*{Theorem 2.8.8}, and also \cite{ADN64}*{Theorem 12.2}.
\qed

\section{On the one-sided regularity assumptions on $A_\pm$}\label{s:coeff-reg}
The reason that we impose Lipschitz regularity on each of the coefficients $A_\pm$ from either side is so that our interior PDE can be write (in non-divergence form) as
\[
    L_{A^\pm} u = -\diverg(A^\pm \nabla u) = -\tr[A^\pm D^2 u] -\diverg A^\pm \cdot \nabla u\,,
\]
thus ensuring that our operator in the interior has an $L^\infty$ drift term as in \cite{Ferrari-Salsa}, cf. Section \ref{s:impr-flat}. Note that it would suffice to simply ask that $A^\pm\in C^{0,s}$ with $\diverg A^\pm \in L^\infty$. It is natural to ask whether these regularity hypotheses on $A^\pm$ can be relaxed {in the context of Theorem \ref{t:main} when $k=0$}. Although we believe that the condition $\diverg A^\pm \in L^\infty$ is technical, we demonstrate via the following example that {one cannot relax the assumption $A^{\pm} \in C^{k,s}$ if we hope to characterize $C^{k+1,s}$-regularity of $\partial\Omega^\pm$ via $C^{k,s}$-regularity of $\frac{d\omega^+}{d\omega^-}$.}

\begin{example}\label{ex:transformation-lowreg}
    Let $\Gamma = \{(x', f(x')) \, : \, x' \in \R^{n-1}\} \subset \R^n$ be the graph of a function $f \in C^{k +1,\beta}(\R^{n-1})$ for $\beta \in (0,1)$ and $k \ge 0$ such that $\abs{\nabla f(x')} \le \epsilon \ll 1$ for all $x' \in \R^{n-1}$. We consider the global ``flattening" change of variables $\Psi:\R^n \rightarrow \R^n$ that maps the region $\Omega^+$ (respectively $\Omega^-$) above (respectively below) into the half-space $\R^n_+$ (respectively $\R^n_-$): 
    \begin{align*}
        \Psi(x',x_n)  \coloneqq ( x', x_n - f(x')), \qquad \Omega^{\pm}  \coloneqq \{ (x', x_n) \, : \, \pm( x_n - f(x')) > 0 \}.
    \end{align*}
    By a simple change of variables, it is easy to verify that $u$ solves
    \[
        \begin{cases}
            -\Delta u = 0  & \text{in $\R^n_{\pm}$} \\
            u = f & \text{on $\partial \R^{n}_{\pm}$} \\
        \end{cases}
    \]
    if and only if $v = u \circ \Psi$ is a weak solution of 
    \[
        \begin{cases}
            Lv = 0 & \text{in  $\Omega^{\pm}$} \\
            v = f \circ \Psi & \text{on $\partial \Omega^{\pm}$}
        \end{cases}
    \]
    for the operator $L = -\mathrm{div} (A \nabla \, \cdot  )$ with $A \coloneqq |\mathrm{\det D \Psi}| D\Psi^{-t} D\Psi^{-1}$. For $\epsilon$ small enough, $D \Psi$ is invertible everywhere, and the matrix $A$ is symmetric, uniformly bounded, elliptic, and continuous in the whole $\R^n$. Moreover, $A \in C^{k,\beta}(\R^n;\R^{n\times n})$, in light of the regularity of $f$.
    
    Because of this relationship between $u$ and $v$, elliptic measure in $\Omega^{\pm}$ is given by the push-forward of harmonic measure in $\R^n_{\pm}$ under $\Psi$: whenever $F \subset \Gamma$ and $X \in \Omega^{\pm}$, we have
    \begin{align}\label{eqn:pushforward}
        \omega^{X, L}_{\Omega^{\pm}}(F) = \omega^{\Psi(X), -\Delta}_{\R^n_{\pm}}(\Psi(F)).
    \end{align}
    If we take, for example, the two fixed poles $X_0^{\pm} = (0, \pm1) \in \R^{n-1}\times (0,\infty) \cong \R^{n}_{\pm}$, then as measures in $\partial \R^{n}_{\pm} = \R^{n-1}$ we have $\omega_{\R^{n}_{+}}^{X_0^{+}, -\Delta} \equiv \omega_{\R^{n}_-}^{X_0^-, -\Delta}$, which implies by \eqref{eqn:pushforward} that 
    \begin{align*}
        h = \dfrac{d \omega_{\Omega^+}^{ \Psi^{-1}(X_0^+), L  } }{d  \omega_{\Omega^-}^{ \Psi^{-1}(X_0^-), L  } } \equiv 1
    \end{align*}
    is constant. On the other hand, by construction $\partial \Omega^\pm = \Gamma$ is only of class $C^{k+1,\beta}$, while $A$ is of class $C^{k,\beta}$. In other words, if we take $\beta < s$, this class of examples shows that the lower $C^{k+1,\beta}$-regularity of the coefficient matrices can alone obstruct the regularity of $\Gamma$ from improving beyond $C^{k,\beta}$, regardless of how well-behaved $\frac{d\omega^+}{d\omega^-}$ is.
\end{example}

\begin{example}
    Another indication that we cannot expect to relax the regularity hypothesis are the constructions in \cite{perstneva2025good}. The author there shows that if $\Omega^+ \subset \R^2$ is the region on one side of a purely unrectifiable snowflake $\Gamma$ of Hausdorff dimension $s \in (1,\tfrac{\log 4}{\log 3})$, one may construct an \emph{isotropic matrix} $A^+ = a^+ I  \in C(\Omega^+)$ for which $\omega^+$ agrees with $\Hcal^s \mres \Gamma$. Repeating this construction on the other side $\Omega^-$ then gives two operators $A^{\pm} \in C(\Omega^{\pm})$ for which $h = d\omega^+/d\omega^-$ is constant. However, since $\Gamma = \partial \Omega^{\pm}$ is purely unrectifiable (and even of dimension $s > 1$), this demonstrates that one cannot possibly hope for regularity of $\tfrac{d\omega^+}{d\omega^-}$ to imply regularity of $\Gamma$ without asking for more regularity than continuity on each of the coefficients. See also the recent work \cite{DP26}, where the authors generalize this result to all sufficiently flat boundaries $\Gamma \subset \R^2$. Note that the continuity of the coefficient matrix degenerates as one approaches the boundary $\Gamma$ in these examples. Indeed, the work \cite{GS} of the second author with Goering shows that there is no 2-quasicontinuous extension to $\R^2$ of the coefficients in these examples.

    % , after replicating on either side of one of the purely unrectifiable snowflake boundaries $\Gamma$ of Hausdorff dimension $s \in (1,\tfrac{\log 4}{\log 3})$ in $\R^2$ defined therein, demonstrates that it is possible to construct a pair of divergence-form elliptic operators $L^\pm$ with merely continuous coefficients, whose elliptic measures $\omega^\pm$ agree with $\Hcal^s\mres \Gamma$ (and thus with each other) on a purely unrectifiable boundary. Thus, one cannot possibly hope for regularity of $\tfrac{d\omega^+}{d\omega^-}$ to imply regularity of $\Gamma$ without asking for more regularity than continuity on each of the coefficients.
\end{example}

We conclude with one final example to show that some quantitative regularity on $A^{\pm}$ is necessary even to obtain expansions of non-negative solutions at touching balls (Lemma \ref{l:boundary-behavior}). Without such expansions, we cannot even show that the difference of Greens functions $u = u^+ - h(0) u^-$ is a viscosity solution to our free boundary problem. 

Roughly speaking, the expansion given in Lemma \ref{l:boundary-behavior} says that $u$ has a well-defined non-degenerate gradient at regular points $x_0 \in \partial \Omega$ which are touched by balls contained in the domain $\Omega$ or its complement. On the other hand, solutions to elliptic equations with, for example, continuous coefficients $A \in C(\R^n;\R^{n\times n})$ are at best $C^{0,s}$ for each $s \in (0,1)$, but not necessary Lipschitz. Thus, we cannot expect to have such an expansion in the case of merely continuous coefficients. This is further justified by the fact that in a $C^1$ domain, the Poisson kernel for the Laplacian can vanish or blow up (although it is in VMO by Jerison-Kenig \cite{JK-VMO}). We elucidate this further with the following explicit example in which we produce a $C^1$ domain in which {non-negative} solutions to $-\diverg(A\nabla \cdot)=0$ vanishing at the boundary can have degenerate gradient behavior at a point with an interior tangent ball.

\begin{example}
First of all, we claim that there exists a domain $\Omega \subset \R^2$ so that $0 \in \partial \Omega \in C^1$, and yet each positive harmonic function $u$ in $\Omega \cap B_1 $ with zero trace on $\partial \Omega \cap B_1$ vanishes super-linearly, namely
\begin{align}\label{eqn:superlin}
	\sup_{\Omega \cap B_r} \frac{\abs{u}}{r} \longrightarrow 0 \qquad \text{as $r \rightarrow 0$\,.}
\end{align}
An example of this type can be found in \cite{AKN}*{Example 2.4}, where the justification is given via the Alt-Caffarelli-Friedman monotonicity formula, but we will instead justify this claimed behavior \eqref{eqn:superlin}  via estimates on the (boundary) Almgren frequency function $N_u(r)$ for harmonic functions $u$ vanishing at the boundary. In fact, the superlinear decay \eqref{eqn:superlin} can even happen on a boundary subset $F \subset \partial \Omega$ of full dimension (see \cite{CJPP}), but let us instead construct a domain for which this happens just at a single point; this will suffice for our purposes. 

Consider a harmonic function $u$ with $u(0) = 0$ in $\Omega\cap B_1$ as defined above. Recall that the Almgren frequency function $N_u(r)$ for such a function $u$, along with the height function $H_u(r)$, are defined at the origin by
\begin{align*}
    N_u(r) \coloneqq \frac{r \int_{B_r \cap \Omega } \abs{\nabla u}^2 \; dx }{ \int_{\partial B_r \cap \Omega } u^2 \; d\Hcal^1  }, \qquad H_u(r) \coloneqq r^{-n} \int_{\partial B_r \cap \Omega } u^2 \; d\Hcal^1.
\end{align*}
Recall in addition that for any such $u$, the quantities $H_u$ and $N_u$ are related by
\begin{align}\label{eqn:height}
    \dfrac{d}{dr}  \log( H_u(r)/r ) = 2N_u(r)/r\,.
\end{align}
We define
\[
    \Omega \coloneqq \{y > f(x) \; : \; x \in \R \}
\]
to be the region above the graph of an even function $f \in C^1(\R)$ satisfying 
\[
    f(0) = f'(0) = 0 \qquad \text{and} \qquad |f'(x)| \le 1/10\,,
\]
which we define on $[0,\infty)$ in the following way. For $j \in \N$, let $\theta_j \in (0, 1/200)$ be a decreasing sequence of parameters satisfying $\theta_{j+1} \ge \theta_j/2$ and $\theta_j \rightarrow 0$ as $j\to \infty$; these will determine the slope of the gradient of $f$. In addition, let $k_j \in \N$ be such that $k_{j+1} >  \gamma_j k_j$ for some choice of $\gamma_j \ge 2$, and set $k_0 = 0$. Define $f(x) =  \theta_1 x$ for $x \in [2^{-k_1}, 1]$, and then define inductively $f'(x)$ on the interval $I_j \coloneqq [  2^{-k_{j+1}}, 2^{-k_j}  ]$ by
\begin{align*}
	f'(x) = \begin{cases}
		\theta_{j+1} &  2^{-k_{j+1}} \le x  \le 2^{-k_{j+1} +1 } \\ 
		g_j(x) & 2^{-k_{j+1}+1} \le x  \le 2^{-k_{j+1} +2 } \\
		\theta_j 	& 2^{-k_{j+1} + 2} \le x \le 2^{-k_{j}}	
	\end{cases},
\end{align*}
where $ 0 \le g_j \le 20 \theta_j$ is chosen so that $g_j$ is continuous, and the following properties hold:
\begin{align*}
	&\int_{2^{-k_{j+1}  +1 }}^{2^{-k_{j+1} + 2 }} g(x) \, dx = \theta_j 2^{-k_{j+1} +2} - \theta_{j+1} 2^{-k_{j+1} + 1} = 2^{-k_{j+1} +1} (2 \theta_j - \theta_{j+1})\,, \\
	&g_j(2^{-k_{j+1} +1})  = \theta_{j+1},  \qquad  g(2^{-k_{j+1} + 2}) = \theta_j\,.
\end{align*}
This choice of $g_j$ gives us a function $f$ so that $f'(x)$ is continuous and
\begin{align*}
	0 \le f'(x) & \le 20 \theta_j \text{ on } I_j \\
	f(x) & \equiv \theta_j x \text{ on }  [  2^{-k_{j+1} +2 }, 2^{-k_j} ]
\end{align*}
In particular, extending $f$ in an even way gives us a function $f$ so that $f'$ is continuous with $ f(0) = f'(0) = 0$, since $\theta_j \rightarrow 0$. Moreover, $|f'(x)| \le 20 \theta_1 \le 1/10$.

Let $\epsilon_j \coloneqq \tfrac{2 \theta_j}{  \pi - 2\theta_j }$ so that $(\pi - 2\theta_j)(1 + \epsilon_j) = \pi$. This choice of $\epsilon_j$ is such that whenever $v$ is a harmonic function in the truncated cone $B_1 \cap \{\abs{  \theta - \pi/2 } < \pi/2 - \theta_j \} \subset \R^2$ with zero trace on the boundary, we have the sharp lower bound $N_v(0^+) \ge (1 + \epsilon_j)$. This can be easily verified from the fact that in this situation, the lowest possible frequency at scale 0 agrees with the slowest rate of growth of positive harmonic functions vanishing at the boundary of the cone, which is uniquely determined (up to rotation) by the homogeneous harmonic function given in polar coordinates as
\begin{align*}
	v(r,\theta) = r^{1+\epsilon_j} \sin( (1 + \epsilon_j) \theta  )\,.
\end{align*}

 Now let $u \ge 0$ be a nonnegative harmonic function in $B_1 \cap \Omega$, with zero trace on $\partial \Omega \cap B_1$, and fix $j \in \N$, to be determined. Let $r \in [  2^{- 2 k_j   }, 2^{-k_j} ]$, and let $v$ be the solution to the problem 
\begin{align*}
	\begin{cases}
		-\Delta v = 0  & \text{ in } B_r \cap \{  \abs{  \theta - \pi/2  } < \pi/2 - \theta_{j}  \} \\
	v = u & \text{ on } \partial B_r \cap \{  \abs{  \theta - \pi/2  } < \pi/2 - \theta_{j} \} \\
	v =  0 & \text{ on } B_r \cap \{  \abs{  \theta - \pi/2  } = \pi/2 - \theta_{j}  \}.
	\end{cases}
\end{align*}
It is not hard to see that if $\gamma_{j}$ is chosen sufficiently large depending on $\epsilon_{j}$, but independently of $u$, we have that 
\begin{align*}
	\int_{ B_r  } \abs{\nabla u }^2 \ge (1 - \epsilon_{j}/4) \int_{B_r} \abs{\nabla v}^2 ,
\end{align*}
where by convention we extend $u$ and $v$ by zero outside of their respective domains. The above inequality, along with the fact that $u|_{\partial B_r} = v|_{\partial B_r}$ implies that
\begin{align*}
	N_u(r) \ge (1 + \epsilon_j/2)\,, \qquad r \in [  2^{-2k_j }, 2^{-k_j}  ]\,,
\end{align*}
while a similar argument shows that $N_u(r) \ge 1$ for all $r > 0$. Combining this with \eqref{eqn:height}
we conclude that after integrating that for $r_j = 2^{-k_j}$ we have the doubling property
\begin{align*}
	\fint_{  \partial{B_{r_{j+1}}}}  u^2 \, d\Hcal^1  \le \left(  \frac{r_{j+1}}{r_{j}} \right)^2 2^{ - \epsilon_j k_j } \fint_{\partial B_{r_j}} u^2 \, d\Hcal^1\,.
\end{align*}
Iterating gives
\begin{align*}
	\fint_{\partial B_{ r  }} u^2 \, d\Hcal^1 \le r^2 \, 2^{ - \sum_{m=1}^{j-1}  \epsilon_m k_m  } \,  \fint_{\partial B_1} u^2 \, d\Hcal^1 \qquad \text{for $r \in I_j$\,.}
\end{align*}
Thus, choosing $\theta_j$ converging sufficiently slowly to ensure that $\sum_{j} \epsilon_j = \infty$ (for example, $\theta_j = 1/j$), we see that 
\begin{align*}
	\fint_{\partial B_r} \left(\frac{u}{r}\right)^2 \, d\Hcal^1 \longrightarrow 0 \qquad \text{as $r \rightarrow \infty$\,.}
\end{align*}
. After applying basic estimates (and boundary De-Giorgi-Nash-Moser) for the subharmonic function $u$, we conclude also that 
\begin{align*}
	\sup_{B_r} \frac{\abs{u}}{r} \longrightarrow 0 \qquad \text{as $r \rightarrow \infty$\,,}
\end{align*}
completing the proof of our claim \eqref{eqn:superlin}.

\vspace{1em}
Returning to our original question concerning the existence of expansions in Lemma \ref{l:boundary-behavior}, we now perform a simple change of variables as in Example \ref{ex:transformation-lowreg}, using this domain $\Omega \subset \R^2$ as constructed above. Notice that since $\partial \Omega$ is $C^1$, the change of variables 
\begin{align*}
	\Phi: B_1 \cap \Omega \rightarrow \R^2_+, \, \, \Phi(x,y) = (x, y - f(x))
\end{align*}
is $C^1$, satisfies $\Phi(0) =0$, maps $\partial \Omega $ to $ \partial \R^2_+$ in a neighborhood of the origin, and is bi-Lipschitz. The arguments within Example \ref{ex:transformation-lowreg} show that harmonic functions $u$ in $\Omega$ are in one-to-one correspondence with solutions of 
\begin{align}\label{eqn:superlin_conj}
	-\mathrm{div}(A \nabla v) = 0 \text{ in } B_1 \cap \R^2_+
\end{align}
where the matrix $A= |\mathrm{\det D \Phi}| D\Phi^{-t} D\Phi^{-1}$ is a uniformly elliptic, continuous, bounded symmetric matrix. In particular, using the super-linear decay \eqref{eqn:superlin} of non-negative harmonic functions in this domain $\Omega$, we then deduce the same for solutions in $\R^2_+$. Namely, each $v$ which solving \eqref{eqn:superlin_conj} with zero trace on $B_{1} \cap \partial \R^2_+$ satisfies
\begin{align*}
	\sup_{B_r} \frac{\abs{v}}{r} \longrightarrow 0 \qquad \text{as $r \rightarrow 0$\,.}
\end{align*}
Notice that $0$ is clearly regular from the right for $\R^2_+$, so then the conclusion of Lemma \ref{l:boundary-behavior} fails for this matrix $A$.
\end{example}

\newpage

\bibliographystyle{alpha}
% \bib, bibdiv, biblist are defined by the amsrefs package.

\end{document}